\documentclass[12pt]{elsarticle}
\usepackage{amsmath,mathtools,amssymb,amsthm}
\usepackage{mathrsfs}
\usepackage{graphicx}   %插入图片
\usepackage{multirow}  % 表格
\usepackage{epstopdf}
\usepackage{subcaption}
\usepackage{color}
\usepackage{verbatim}
\usepackage{booktabs}
\usepackage{bm}   %公式加粗

\usepackage[left=2cm,right=2cm,top=2.5cm,bottom=2.5cm]{geometry}  %设置页边距
\usepackage{lineno,hyperref}
\usepackage{appendix}
\usepackage[justification=centering]{caption}  % caption居中显示
\allowdisplaybreaks[4]  % 允许公式跨页

\newtheorem{thmm}{Theorem}[section]
\newtheorem{assu}[thmm]{Assumption}
\newtheorem{lemm}[thmm]{Lemma}

\newtheorem{prop}[thmm]{Proposition}
\newtheorem{rema}[thmm]{Remark}

\newcommand*{\expp}{\mathrm{e}}
\newcommand*{\dif}{\,\mathrm{d}}
\newcommand*{\dom}{\mathrm{Dom}}
\newcommand*{\tr}{\!\mathrm{Tr}}
\newcommand*{\EE}{\mathbb{E}}
\begin{document}

\begin{frontmatter}
	\title{Long-time weak convergence and invariant measure 
		approximation for the stochastic Cahn--Hilliard equation 
		in dimensions $d\le 3$}
	%long-time ...rates and ...approximation 头重脚轻
	\author{Shuhan Zhang}
	\ead{zhangshuhan@seu.edu.cn}
	\author{Nan Deng}
	\ead{deng\_nan@seu.edu.cn}
	\author{Wanrong Cao\corref{cor1}}
	\ead{wrcao@seu.edu.cn}
	\cortext[cor1]{Corresponding author}
	\address{School of Mathematics, Southeast University, Nanjing 210096, China}

	\begin{abstract}
		We study long-time weak convergence rates and invariant measure approximation for the stochastic Cahn--Hilliard equation driven by mass-conserving additive noise in dimensions $d \leq 3$, including space-time white noise in $d = 1$ and non-trace-class covariance operators. 
		Under a standard dissipativity condition, we establish long-time weak convergence rates that, up to an arbitrarily small loss, double both the spatial strong convergence rate and the temporal H\"older exponent of the solution. 
		The same explicit rates carry over to the approximation of invariant measures on each fixed-mass space via numerical time averages. 
		On the algorithmic side, we develop an explicit fully discrete scheme combining a spectral Galerkin spatial discretization with a strongly tamed accelerated exponential Euler method, 
		whose key innovation is a history-dependent strong taming factor that simultaneously suppresses the cubic nonlinearity and the growth of energy functional over time.
		On the analytical side, we establish exponentially weighted pathwise estimates, offering an effective route to deriving uniform-in-time moment bounds for both the semidiscrete and fully discrete schemes. 
		In addition, we use the semidiscrete approximation to analyze the invariant measures of the original equation, and we invoke Markov lifting and Harris's theorem to verify that the history-dependent taming factor does not compromise numerical ergodicity. 
		Numerical experiments are included to illustrate the theoretical results. 
	\end{abstract}

	\begin{keyword}
		stochastic Cahn--Hilliard equation; long-time weak convergence; invariant measure approximation; tamed exponential integrator;  uniform-in-time moment bound \\\vspace{0.5em}
		{\emph{\textbf{MSC 2020}:} 65C30; 60H35; 60H15; 65M70; 37M25}
	\end{keyword}

\end{frontmatter}

\section{Introduction}\label{sec_intro}
Stochastic phase-field models incorporate thermal fluctuations into deterministic gradient-flow dynamics, 
giving rise to nontrivial long-time statistical behavior beyond finite-time evolution \cite{Cook1970, AntonopoulouBlomkerKarali2012, BlomkerMaierPaapeWanner2001}.   
Long-time numerical algorithms serve as an indispensable tool for investigating these statistical phenomena. 
In recent years, considerable progress has been made in developing numerical schemes to capture the long-time behavior of stochastic phase-field models, particularly in approximating their invariant measures by establishing long-time weak convergence estimates (see, e.g., \cite{BrehierVilmart2016, CuiHongSun2021, Brehier2022iv} and references therein). 
Such algorithms are expected to maintain stability and solvability over long time horizons while still handling the nonlinearity and low regularity inherent in the models, which makes their design particularly challenging.

The stochastic Cahn--Hilliard equation (SCHE), a fourth-order nonlinear model, describes phase separation in binary alloys and polymer blends \cite{Cook1970, CahnHilliardJohn1958}, in contrast to the stochastic Allen--Cahn equation (SACE), which governs non-conserved order-parameter dynamics.  
Let $H=L^2(\mathcal{D})$, $\mathcal{D}=(0, L)^d \subset \mathbb{R}^d$, $d=1, 2, 3$ and $L>0$.
We write the SCHE as the following abstract evolution equation
\begin{equation}\label{SCHE_SEE}
	\dif u(t)+A(Au(t)+F(u(t)))\dif t=\dif W(t), 
	\quad u(0)=u_0\in H,
\end{equation}
where $A$ is the negative Neumann Laplacian, $F$ is the Nemytskii operator associated with the cubic polynomial $f(s)=a_0 s^3+a_1 s$ ($a_0>0$, $a_1\in\mathbb{R}$), and $W$ is an $\mathcal{F}_t$-adapted mass-conserving $Q$-Wiener process. 
Depending on the value of the noise regularity parameter $\beta\in(\frac{d}{2}, 2]$, the noise considered here includes space-time white noise for $d=1$ and non-trace-class covariance operators for $d\le 3$ (see \eqref{eq_AQ}). 
The well-posedness and spatio-temporal regularity of \eqref{SCHE_SEE} for $d\le 3$ are established under the existing results \cite{ElezovicMikelic1991, DaPratoDebussche1996, QiCaiWang2024}, laying the foundation for the subsequent analysis of its long-time dynamics. 

Over finite time horizons, numerical approximations of the SCHE have received considerable attention. 
Strong convergence of implicit and explicit schemes has been proved for $d\le 3$, including space-time white noise in $d=1$ and trace-class noise  \cite{LarssonMesforush2011, KovacsLarssonMesforush2011, FurihataKovacsLarssonLindgren2018, CuiHongSun2021CH, QiCaiWang2024, CaiQiWang2023}.
Turning to finite-time weak convergence, Cai, Gan, and Hu \cite{CaiGanHu2023} established weak convergence rates for a backward Euler scheme using Malliavin calculus, while Br{\'e}hier, Cui, and Wang \cite{BrehierCuiWang2026} used Kolmogorov equations to derive weak convergence rates for tamed exponential Euler schemes covering space-time white noise in $d=1$ and trace-class noise in $d\le 3$.
For the long-time numerical approximation of invariant measures, a natural question is whether the above weak convergence rates can be retained as the time horizon $T$ increases. 
In the case of the SACE, long-time weak error estimates whose upper bounds do not grow as the time horizon $T$ increases have been established for both implicit Galerkin backward Euler schemes \cite{CuiHongSun2021} and explicit strongly tamed exponential Euler schemes in dimensions $d\le 3$ \cite{WangCao2026, JiangWang2025}.
By contrast, long-time numerical results for the fourth-order, mass-conserving SCHE remain scarce. 
Recently, Deng et al.~\cite{DengWangCao2025} studied the long-time stability and uniform-in-time strong convergence of a strongly tamed exponential Euler scheme with a finite difference discretization in space for $d=1$ and space-time white noise. 
The stability argument of their scheme relies on one-dimensional Sobolev embeddings and the Gagliardo--Nirenberg inequality to balance solution regularity against the growth of the nonlinearity, which cannot be directly extended to $d=2,3$.

In this paper, we aim to construct a fully discrete scheme for \eqref{SCHE_SEE} in dimensions $d\le 3$ that maintains long-time stability, and analyze its long-time weak error to derive explicit approximation rates for its invariant measures. 
First, we adopt the spectral Galerkin method to discretize \eqref{SCHE_SEE} in space.
To obtain the stability of the Galerkin solution in dimensions $d = 2, 3$, we analyze the following energy functional:
\[
	J(v)=\frac12\|\nabla v\|^2+\int_{\mathcal{D}}\Big(\frac{a_0}{4}v^4+\frac{a_1}{2}v^2+\frac{a_1^2}{4a_0}\Big)\dif x+1
\]
to obtain higher-order spatial regularity of the solution. 
Under the decomposition $u^N(t)=v^N(t)+w^N(t)$ of Galerkin solution $u^N(t)$, where $w^N(t)$ denotes the discrete stochastic convolution, estimating $J(v^N)$ leads to a mixed integral with an exponential decay factor such as
\[
	\EE\left[\int_0^T\expp^{-c(T-t)}\|Av^N(t)\|^2\|w^N(t)\|_{L^{\infty}}\dif t\right], 
\]
where $c$ is a constant related to the first nonzero eigenvalue $\lambda_1$ of $A$. 
Since we may only have estimates up to $\int_0^T\expp^{-c(T-t)}\|Av^N(t)\|^2\dif t$, directly relying on pathwise uniform control of $\|w^N(t)\|_{L^{\infty}}$ yields a $T$-dependent error bound.
To overcome this difficulty, we establish an exponentially weighted pathwise estimate (Lemma~\ref{lem_convolution2})
\[
	\Big\|\sup_{s\in[0, t]} \mathrm{e}^{\eta s}\|w^N(s)\|_{L^{\infty}}^{\ell}\Big\|_{L^p(\Omega)}\le C\mathrm{e}^{\eta t}, \quad t\ge0,\ \ell\ge 2, \ \eta\in (0, \lambda_1^2), \  p\ge 1
\]
to control the exponentially weighted terms uniformly in time. 
Consequently, for the Galerkin solution $u^N(t)$, we obtain uniform-in-time $H^{\beta}$-moment bounds with polynomial growth in the initial data (Theorem~\ref{thm_u_H^beta_Galerkin}). 
Under a standard dissipativity condition $a_1>-\lambda_1/2$ in Assumption~\ref{assu_dissipative}, we further derive a uniform-in-time strong convergence estimate in $H$, likewise with polynomial growth in the initial data (Theorem~\ref{thm_semi_strong}). 
These uniform-in-time estimates serve as a useful reference for the subsequent analysis of the fully discrete scheme and also lay the foundation for the approximation of the invariant measure. 
%These uniform-in-time estimates lay the foundation for analyzing the fully discrete scheme, proving weak convergence over long time horizons, and establishing the existence of invariant measures for the continuous equation. 

Building on the spectral Galerkin discretization analyzed above, we apply an explicit accelerated tamed exponential Euler method in time to obtain the fully discrete scheme \eqref{eq_fully_discrete_scheme}--\eqref{eq_G}.
Compared with the standard tamed schemes in \cite{Wang2020, BrehierCuiWang2026}, the taming factor
\[
	G_m=\min\Big\{\big(1+\tau^{\sigma}\|u^N_m\|_{H^{\beta}}^K\big)^{-1},\ \mathrm{e}^{\vartheta\tau}G_{m-1}\Big\}, \quad m\ge 1
\]
is the minimum of two terms with different roles (see  \eqref{eq_G} for details).  
When $K \ge 3$, the first term incorporates a strong taming strategy (see \cite{WangCao2026, JiangWang2025} for related ideas) and yields the pathwise bound $G_m\|F(u^N_m)\|_{H^{\beta-\varepsilon}} \le C\tau^{-3\sigma/K}$ to control the cubic drift.
The second term ensures $G_m\le \mathrm{e}^{\vartheta\tau}G_{m-1}$. 
Compared with $J$ for the semidiscrete scheme, the corresponding energy functional $J_m$ in \eqref{eq_Jm} on $[t_m, t_{m+1})$ for the fully discrete scheme includes an additional taming factor $G_m$.
Crossing the grid points thus introduces the ratio $G_{m+1}/G_m$, so local decay within each subinterval alone cannot ensure uniform-in-time boundedness. 
By choosing $\vartheta < \lambda_1^2/4$, we control the growth of the energy functional $J_m$ in $d = 2, 3$ over long time horizons (Lemma~\ref{lem_Jm}) and, following the proof strategy for the Galerkin system, establish uniform-in-time $H^{\beta}$-moment bounds for the fully discrete scheme (Theorem~\ref{thm_u^Ntau_Hbeta}). 
Under the assumption of Theorem~\ref{thm_weak}, combining the uniform-in-time $H^{\beta}$-moment bounds for the semidiscrete and fully discrete schemes with a standard weak error analysis via Taylor's expansion, we obtain the long-time weak error estimate 
\[
	\big|\mathbb{E}[\Phi(u_M^N)]-\mathbb{E}[\Phi(u(M\tau))]\big|
	\le C\big((1+(M\tau)^{-\frac{\beta}{4}})\lambda_{N+1}^{-\beta+\varepsilon}+\tau^{\frac{\beta-\varepsilon}{2}}\big),
	\quad M\in\mathbb{N},
\]
for $\Phi\in\mathcal{C}_b^2(H)$ and sufficiently small $\varepsilon$, with $C$ independent of $N$, $M$, and $\tau$.

To apply the long-time weak error estimate above to invariant measure approximation, we first establish the existence and uniqueness for \eqref{SCHE_SEE}. 
Unlike the non-conserved SACE, the fourth-order SCHE with mass-conserving noise has a target invariant measure depending on the spatial mean, since its solution flow preserves the affine space 
\[
	\mathcal{H}_{\alpha}:=\left\{v\in H: \frac{1}{|\mathcal{D}|}\int_{\mathcal{D}}v(x)\dif x=\alpha\right\}.
\]
Consequently, uniqueness of the invariant measure for \eqref{SCHE_SEE} can only hold when restricted to each $\mathcal{H}_{\alpha}$ rather than on $H$. 
In this setting, Da Prato and Debussche \cite{DaPratoDebussche1996} proved the existence and uniqueness of an invariant measure on each fixed-mass space in the $H^{-1}$-topology for $d\le 3$, and discussed extensions to more regular spaces under additional noise assumptions. 
More recently, for space-time white noise in $d=1$, Deng et al.~\cite{DengWangCao2025} considered the existence and uniqueness of an invariant measure on $\mathcal{H}_{\alpha}$ endowed with the $H$-topology. 
In this paper, we construct $\mu^{\alpha}$ via a Feller approximation criterion (Theorem~\ref{thm_exist_iv}) applied to the Galerkin system, which is motivated by the classical ideas of constructing invariant measures by approximation \cite{EthierKurtz1986, FlandoliGatarek1995, GlattHoltzSverakVicol2015}. 
By using the exponential contraction in $H^{-1}$, we deduce the uniqueness of $\mu^{\alpha}$ and the property of exponential mixing (Theorem~\ref{thm_CH_invariant_measure}). 
Combining with the long-time weak error estimate yields an explicit approximation bound via numerical time averages (Theorem~\ref{thm_approx_mu_alpha}):
\[
\Big|\frac{1}{M}\sum_{m=0}^{M-1}\mathbb{E}[\Phi(u_m^N)]-\int_{\mathcal{H}_{\alpha}}\Phi(x)\,\mu^{\alpha}(\dif x)\Big|
\le C\big(M^{-1}+(1+(M\tau)^{-\frac{\beta}{4}})\lambda_{N+1}^{-\beta+\varepsilon}+\tau^{\frac{\beta-\varepsilon}{2}}\big)
+ C\min\{1,(M\tau)^{-1}\},
\]
for deterministic initial $u_0\in H^{\beta}\cap \mathcal{H}_{\alpha}$ and $\Phi\in\mathcal{C}_b^2(\mathcal{H}_{\alpha})$.

Furthermore, since the history dependence of $G_m$ prevents $\{u_m^N\}_{m\in\mathbb{N}_0}$ alone from forming a Markov chain, we verify that this taming construction does not compromise numerical ergodicity.
As in \cite{LambaMattinglyStuart2007, BrehierVilmart2016, Vilmart2015}, we analyze the lifted time-homogeneous Markov chain $\{(u^N_m, G_m)\}_{m\in\mathbb{N}_0}$ (Subsection~\ref{subsec_fully_discrete_iv}), and establish a unique invariant measure $\nu^{N,\tau,\alpha}$ and geometric ergodicity for this lifted chain via Harris's theorem.
Consequently, both the law of $u_m^N$ and its time-averaged distributions converge to the induced marginal $\pi^{N,\tau,\alpha}$ on $\mathcal{H}_{\alpha}$ (Theorem~\ref{thm_numerical_ergodicity}). 
We also establish the approximation order of the invariant measure $\mu^{\alpha}$ by the numerical marginal measure $\pi^{N ,\tau, \alpha}$ (see Theorem~\ref{thm_iv_approx}).

Finally, numerical experiments are presented to verify the temporal and spatial weak convergence rates, investigate the sensitivity of the weak error to the time horizon $T$, test the use of the taming function, and confirm the approximation of the invariant measure.

To the best of our knowledge, this work provides the first explicit long-time weak convergence rates and invariant measure approximation bounds for the SCHE driven by low-regularity mass-conserving additive noise in dimensions $d \le 3$, achieved via an explicit fully discrete scheme.

The paper is organized as follows.
Section~\ref{sec_pre} introduces the notation and assumptions.
Section~\ref{sec_Galerkin} establishes the long-time stability and strong convergence of the spectral Galerkin approximation.
Section~\ref{sec_fully_discrete_scheme} presents the fully discrete scheme and derives its uniform-in-time moment bounds and long-time weak error estimates.
Section~\ref{sec_iv} studies the existence, uniqueness and numerical approximation of invariant measures.
Numerical experiments are presented in Section~\ref{sec_numerical_experiments}.

\section{Preliminaries}\label{sec_pre}
Throughout this paper, $C$ denotes a generic positive constant that may change from line to line; a subscript indicates the dependence on parameters when needed (e.g., $C_{\gamma}$).

Let $\mathcal{D}:=(0, L)^d\subset \mathbb{R}^d$ with $L>0$. 
We write $H:=L^2$ with norm $\|\cdot\|$; for vector fields $\|\cdot\|$ also denotes the norm of $L^2(\mathcal{D};\mathbb{R}^d)$. 
We denote by $L^p$ the Lebesgue space and by $W^{\gamma, p}$ the Sobolev space on $\mathcal{D}$ with smoothness index $\gamma\in\mathbb{R}$ and integrability index $p\ge 1$.
The dependence on $\mathcal{D}$ is omitted when no confusion can arise.
We denote by $\mathbb{N}$ the set of positive integers and set $\mathbb{N}_0:=\{0\}\cup \mathbb{N}$.

Let $(\Omega, \mathcal{F}, \mathbb{P})$ be a complete probability space with a filtration $\{\mathcal{F}_t\}_{t\ge 0}$ satisfying the usual conditions. 
In the subsequent analysis, we allow  $\mathcal{F}_0$-measurable initial values, and write  $\EE_0[\cdot]:=\EE[\cdot |\mathcal{F}_0]$. 
For a Polish space $\mathcal{X}$, we denote by $\mathscr{B}(\mathcal{X})$ its Borel $\sigma$-algebra and by $\mathscr{P}(\mathcal{X})$ the set of probability measures on $(\mathcal{X}, \mathscr{B}(\mathcal{X}))$.
For a Banach space $(\mathcal{U}, \|\cdot\|_{\mathcal{U}})$, let $\mathcal{B}_b(\mathcal{U})$ be the space of bounded Borel functions from $\mathcal{U}$ to $\mathbb{R}$, $\mathcal{C}_b(\mathcal{U})$ the space of bounded continuous functions, and $\mathcal{C}_b^k(\mathcal{U})$ the space of bounded functions with $k$-times continuously Fr\'echet differentiable functions whose derivatives up to order $k$ are also bounded.
For $\Phi\in \mathcal{C}_b^2(\mathcal{U})$ and $v\in \mathcal{U}$, we denote by $D\Phi(v)h$ and $D^2\Phi(v)(h_1,h_2)$ the first and second Fr\'echet derivatives of $\Phi$ at $v$ in the directions $h, h_1,h_2\in \mathcal{U}$.
For $p\ge 1$, $L^p(\Omega; \mathcal{U})$ is the space of $\mathcal{U}$-valued random variables with $\|\cdot\|_{L^p(\Omega;  \mathcal{U})}:=(\EE\|\cdot \|_{\mathcal{U}}^p)^{1/p}<\infty$; for $\mathcal{U}=\mathbb{R}$ we write $L^p(\Omega)$.

Since the Cahn--Hilliard equation conserves mass, we introduce
\[
	\dot{H}:=\left\{v\in H : \int_{\mathcal{D}}v(x)\dif x=0\right\},
\]
with the norm of $H$, and the orthogonal projection $\mathcal{P}: H\rightarrow \mathcal{P}(H)=\dot{H}$,
\[
	(I-\mathcal{P})v=|\mathcal{D}|^{-1}\int_{\mathcal{D}}v(x)\dif x.
\]
For $u \in L^{\infty}$ and $v\in \dot{H}$ we have
\begin{equation}\label{eq_dotH_Pinifity}
	\|\mathcal{P}(uv)\|_{\dot{H}}\le \|uv\|\le \|u\|_{L^{\infty}}\|v\|_{\dot{H}}.
\end{equation}

The operator $-A:=\Delta: \dom(A)\subset W^{2, 2}\rightarrow \dot{H}$ is the Laplacian with homogeneous Neumann boundary conditions. Let $\mathbf{1}$ be the constant function equal to one. 
It is well-known that there exist an orthonormal basis $\{e_k\}_{k=0}^{\infty}$ of $H$ and eigenvalues $0<\lambda_1\le \lambda_2\le \ldots$ with $\lambda_k\sim k^{2/d}$ such that $Ae_k=\lambda_ke_k$ for $k\in\mathbb{N}$ and $e_0=|\mathcal{D}|^{-1/2}\mathbf{1}$.
For $\gamma \in\mathbb{R}\backslash\{0\}$ we define $A^{\gamma/2}v:=\sum_{k\ge1}\lambda_k^{\gamma/2}\langle v,e_k\rangle e_k$and
\[
	\dot H^\gamma
	:=\Big\{ v=\sum_{k=1}^{\infty}v_k e_k: \|v\|_{\dot{H}^{\gamma}}:=\Big(\sum_{k=1}^{\infty}\lambda_k^\gamma |v_k|^2\Big)^{\frac{1}{2}}<\infty \Big\},
\]
where, for $\gamma<0$, $\dot H^\gamma$ is understood as the dual of $\dot H^{-\gamma}$. 
To include the mean value, we set
\begin{equation}\label{eq_orthogonal_decomposition}
	H^{\gamma}:=(I-\mathcal{P})(H)\oplus \dot{H}^{\gamma},\quad
	\|v\|_{H^{\gamma}}:=\big(|\langle v, e_0\rangle |^2+\|\mathcal{P}v\|_{\dot{H}^{\gamma}}^2\big)^{\frac{1}{2}}, \quad \gamma\in\mathbb{R}.
\end{equation}
In particular, $H^{-1}$ is the usual phase space of the SCHE. 
For $\gamma\in[0,2]\backslash \{\frac{3}{2}\}$ the norms of $H^{\gamma}$ and $W^{\gamma, 2}$ are equivalent on $H^\gamma$ \cite[Chapter 16]{Yagi2010}, \cite[(29)]{BrehierCuiWang2026}, that is,
\begin{align*}
	C_{\gamma}^{-1}\|v\|_{W^{\gamma, 2}}\le \|v\|_{H^{\gamma}}\le C_{\gamma}\|v\|_{W^{\gamma, 2}}, \quad v\in H^\gamma,
\end{align*}
and $H^{\gamma}=W^{\gamma, 2}$ for $\gamma\in[0, \frac{3}{2})$. 
For $\gamma\in (\frac{d}{2}, 2]\backslash \{\frac{3}{2}\}$ the space $H^{\gamma}$ is an algebra:
\begin{equation}\label{eq_algebra}
	\|uv\|_{H^{\gamma}}\le C_{\gamma}\|u\|_{H^{\gamma}}\|v\|_{H^{\gamma}}, \quad u, v\in H^{\gamma}.
\end{equation}
For $0<\gamma< \frac{d}{2}$ and $\zeta\in(\frac{d}{2}, 2]\backslash\{\frac{3}{2}\}$, 
\begin{equation}\label{eq_Auv}
	\|A^{\frac{\gamma}{2}}(uv)\|_{\dot{H}}\le C_{\gamma, \zeta}\|u\|_{H^{\zeta}}\|v\|_{\dot{H}^{\gamma}}, \quad u\in H^{\zeta}, \ v\in \dot{H}^{\gamma};
\end{equation}
the proof is given in the Appendix.

Let $S(t):=\mathrm{e}^{-A^2t}$ be the analytic semigroup generated by $-A^2$. 
By the spectral decomposition of $A$, for $\gamma\ge 0$ (see \cite{CuiHongSun2021, BrehierCuiWang2026, CaiGanHu2023}), the following semigroup estimates hold for $v\in\dot{H}$:
\begin{align}
	\|A^{\gamma}S(t)v\|_{\dot{H}}
	&\le Ct^{-\frac{\gamma}{2}}\mathrm{e}^{-\frac{\lambda_1^2}{2}t}\|v\|_{\dot{H}}, \quad t>0, \ \gamma\ge 0, 
	\label{eq_AS}
	\\
	\|A^{-\gamma}(S(t)-S(s))v\|_{\dot{H}}
	&\le C(t-s)^{\frac{\gamma}{2}}\mathrm{e}^{-\frac{\lambda_1^2}{2}s}\|v\|_{\dot{H}},\quad t\ge s\ge 0, \ 0\le \gamma\le 2,
	\label{eq_ASS}
	\\
	\Big\|A^{\gamma}\int_s^t S(t-r)v \dif r\Big\|_{\dot{H}}
	&\le C(t-s)^{1-\frac{\gamma}{2}}\|v\|_{\dot{H}},\quad  t\ge s\ge 0, \ 0\le \gamma \le 2.
	\label{eq_AintS}
\end{align}

Let $W$ be an $\mathcal{F}_t$-adapted $Q$-Wiener process on $H$. The covariance operator $Q$ is self-adjoint, nonnegative and mass-conserving, i.e., $Q^{1/2}e_0=0$, 
and it is positive definite on $\dot H$. 
Let $\mathcal{L}_2(H)$ be the space of Hilbert--Schmidt operators on $H$ with norm $\|T\|_{\mathcal{L}_2(H)}:=(\sum_{k\in\mathbb{N}_0}\|T\phi_k\|^2)^{1/2}$, where $\{\phi_{k}\}$ is any orthonormal basis of $H$. 
We assume
\begin{equation}\label{eq_AQ}
	\|A^{\frac{\beta-2}{2}}Q^{\frac{1}{2}}\|_{\mathcal{L}_2(H)}<\infty
	\quad \text{for some } \beta\in\big(\tfrac{d}{2}, 2\big],
\end{equation}
where $\beta$ measures the spatial regularity of the noise. 
For example, if $Q=\mathcal{P}$ and $d=1$ (space-time white noise on $\dot{H}$), then \eqref{eq_AQ} is admissible for every $\frac{1}{2}<\beta<\frac{3}{2}$. 
If $Q = A^{-s}\mathcal{P}$, then the condition \eqref{eq_AQ} is equivalent to $\beta<-\frac{d}{2}+2+s$ and allows non-trace-class covariance. 

Let $F:L^6 \rightarrow H$ be the Nemytskii operator of $f(s)=a_0s^3+a_1s$,
\[
	F(v)(x)=f(v(x))=a_0(v(x))^3+a_1v(x),\quad v\in L^6, \ a_0>0, \ a_1\in\mathbb{R}.
\]
Then the following estimates hold:
\begin{align}
	-\langle F(u)-F(v), u-v\rangle &\le -a_1\|u-v\|^2, \quad u, v \in L^6,
	\label{eq_FF}
	\\
	\|F(v)\|
	&\le C_{a_0, a_1}\bigl(\|v\|_{L^6}^3+1\bigr),
	\quad v\in L^6,
	\label{eq_F}
	\\
	\|DF(v)h\|
	&\le C_{a_0, a_1}\bigl(\|v\|_{L^\infty}^2+1\bigr)\|h\|,
	\quad v\in L^\infty,\ h\in H.
	\label{eq_DF}
\end{align}

For the cubic term we use the following product estimates.
\begin{lemm}[{\cite[Lemma 3.3]{QiCaiWang2024}}]\label{lem_Auv_v1}
	For $d=1$ and $\gamma\in(\frac{1}{2}, 1)$,
	\begin{equation}\label{eq_Auv_v1}
		\|\phi^2\psi\|_{H^{\gamma}}\le C(\|\phi\|_{H^{\gamma}}^2+1)\|\psi\|_{H^{\gamma}}, \quad \phi\in H^{\gamma}, \ \psi\in H^1,
	\end{equation}
	and for $d=2, 3$ and $\gamma \in (\frac{d}{2}, 2)$,
	\begin{equation}\label{eq_Auv_v2}
		\|\phi^2\psi\|_{H^{1}}\le C(\|\phi\|_{H^{\gamma}}^2+1)\|\psi\|_{H^1}, \quad   \phi\in H^{\gamma}, \ \psi \in H^1.
	\end{equation}
\end{lemm}

We first state the well-posedness and regularity properties of
\eqref{SCHE_SEE}. The following result can be established by adapting the Galerkin arguments in \cite{DaPratoDebussche1996, QiCaiWang2024},
together with the uniform a priori estimates derived independently
in Section~\ref{sec_Galerkin} below. 
\begin{thmm}\label{thm_u_wellposedness}
	Let $p\ge 2$ and let $u_0$ be $\mathcal{F}_0$-measurable.
	\begin{enumerate}[(i)]
		\item If $u_0\in L^p(\Omega; H)$, then \eqref{SCHE_SEE} has a unique adapted mild solution with continuous paths in $H$. 
		\item If, in addition, $u_0\in L^q(\Omega; H^{\beta})$ with $\beta \in(\frac{d}{2}, 2]$ and $q$ large enough (depending on $p$), then for every $T>0$ there is $C_T>0$ such that
		\[
			\sup_{t\in[0, T]} \|u(t)\|_{L^p(\Omega; H^{\beta})}\le C_T
			\quad\text{and}\quad
			\|u(t)-u(s)\|_{L^p(\Omega; H^{\tilde{\beta}})}\le C_T(t-s)^{\frac{\beta-\tilde{\beta}}{4}},
		\]
		for $0\le s<t\le T$ and $\tilde{\beta}\in[0, \beta]$.
		\item The solution of \eqref{SCHE_SEE} preserves its spatial mean. For all $t\ge0$, one has
		\[
			(I-\mathcal{P})u(t)=(I-\mathcal{P})u_0. 
		\]
		In particular, under the solution flow,  $\mathcal{H}_\alpha$ is invariant for every $\alpha\in\mathbb{R}$. 
	\end{enumerate}
\end{thmm}
For the subsequent error analysis of the semidiscrete and fully discrete schemes, we impose the following dissipativity condition:
\begin{assu}\label{assu_dissipative}
	The coefficient $a_1$ in $F$ satisfies $a_1>-\frac{\lambda_1}{2}$, where $\lambda_1$ is the smallest positive eigenvalue of $A$.
\end{assu}

\begin{rema}\label{rem_assumption}
	Denote the free energy by $\mathcal{J}(u)=\frac12\|\nabla u\|^2+\int_{\mathcal D}\big(\frac{a_0}{4}u^4+\frac{a_1}{2}u^2\big)\dif x+\frac{a_1^2}{4a_0}|\mathcal{D}|+1$. 
	Under Assumption~\ref{assu_dissipative}, we can verify that the free energy $\mathcal{J}$ remains strictly convex, namely, 
	for $u\in\mathcal{H}_{\alpha}\cap H^1$ and $h\in \dot H^1$,
	\[
		\mathcal{J}''(u)(h,h)=\|\nabla h\|^2+\int_{\mathcal D}(3a_0u^2+a_1)h^2\dif x\ge (\lambda_1+a_1)\|h\|^2.
	\]
	At the same time, the solution flow satisfies a contraction property in the $H^{-1}$-topology (see Lemma~\ref{lem_contraction_H-1}). 
	This assumption is not essential for implementing the numerical scheme, serving mainly in the subsequent convergence analysis. 
	We rely on this condition to ensure that the solution of the Kolmogorov equation in the weak convergence analysis remains bounded over time, thereby securing long-time convergence. 
\end{rema}

\section{Spectral Galerkin approximation and long-time stability}\label{sec_Galerkin}
In this section, we primarily study the spectral Galerkin approximation and establish the corresponding a priori estimates over long time horizons. 
Let
\[
	H_N:= \mathrm{span}\{e_0, e_1, \ldots, e_N\}, \quad N\in\mathbb{N},
\]
and let $\mathcal{P}_N: H^{\gamma}\rightarrow H_N$, $\gamma\in\mathbb{R}$, be defined by $\mathcal{P}_Nv=\sum_{k=0}^N\langle v, e_k\rangle e_k$.
The Galerkin approximation of \eqref{SCHE_SEE} reads
\begin{equation}\label{eq_Galerkin}
	\dif u^N(t)+A_N(A_N u^N(t)+\mathcal{P}_NF(u^N(t)))\dif t=\mathcal{P}_N\dif W(t), \quad t\ge 0, \quad u^N(0)=u^N_0,
\end{equation}
where $A_N:=A\mathcal{P}_N$ and $u^N_0:=\mathcal{P}_Nu_0$.
For $\gamma\in\mathbb{R}$ we set $A_N^{\gamma}:=\mathcal{P}_NA^{\gamma}$, and $S_N(t)=\mathrm{e}^{-A_N^2t}$ denotes the semigroup generated by $-A_N^2$.
The mild form of \eqref{eq_Galerkin} is
\[
u^N(t)=S_N(t)u^N_0-\int_0^tS_N(t-s)A_N\mathcal{P}_NF(u^N(s))\dif s+\int_0^tS_N(t-s)\mathcal{P}_N\dif W(s), \quad t\ge 0.
\]
For $M>N$ and $\gamma \ge 0$,
\begin{align}
	\|(\mathcal{P}_N-I)\psi\|
	&\le \lambda_{N+1}^{-\frac{\gamma}{2}}\|\psi\|_{\dot{H}^{\gamma}},
	\quad \psi\in\dot H^{\gamma}, \label{eq_projection}
	\\
	\|A^{-\gamma}(\mathcal{P}_N-\mathcal{P}_{M})\psi\|
	&\le \lambda_{N+1}^{-\gamma}\|\psi\|,
	\quad \psi\in H. \label{eq_projection2}
\end{align}

Equation \eqref{eq_Galerkin} is equivalent to the system
\begin{align}
	&\dif w^N(t)+A_N^2w^N(t)\dif t=\mathcal{P}_N\dif W(t),  \quad w^N(0)=0, \label{eq_w}
	\\
	&\dif v^N(t)+A_N(A_Nv^N(t)+\mathcal{P}_NF(v^N(t)+w^N(t)))\dif t=0, \quad v^N(0)=u^N_0, \label{eq_v}
\end{align}
with $u^N=v^N+w^N$. 
Both $u^N$ and $v^N$ conserve the mean value:
\begin{equation}\label{eq_mass_conserving}
	(I-\mathcal{P})u^N(t)=(I-\mathcal{P})v^N(t)=(I-\mathcal{P})u_0,\quad t\ge0.
\end{equation}

The following estimates of the stochastic convolution are classical \cite{DaPratoDebussche1996, CaiGanHu2023, QiCaiWang2024, CuiHongSun2021}.
\begin{lemm}\label{lem_convolution}
	For $p\ge 2$ and $\tilde{\beta}\in[0,\beta]$ there is $C>0$ independent of $N$ such that
	\begin{align}
		\sup_{t\ge 0}\EE[\|w^N(t)\|_{\dot{H}^{\tilde{\beta}}}^p]+\sup_{t\ge 0}\EE[\|w^N(t)\|_{L^{\infty}}^p]&\le C, \label{eq_Oconvolution}
		\\
		\EE[\|w^N(t)-w^N(s)\|_{\dot{H}^{\tilde{\beta}}}^p]&\le C(t-s)^{\frac{p(\beta-\tilde{\beta})}{4}},\quad 0\le s<t. \label{eq_OOconvolution}
	\end{align}
\end{lemm}

For the long-time estimates we also need an exponentially weighted supremum of $w^N$.
\begin{lemm}\label{lem_convolution2}
	Let $p\ge 1$, $\ell\ge 2$, $\tilde{\beta}\in(\frac{d}{2}, \beta)$ and $\eta\in (0, \lambda_1^2)$. There is $C>0$ independent of $N$ and $t$ such that
	\begin{equation}\label{eq_Oconvolution2}
		\Big\|\sup_{s\in[0, t]}\mathrm{e}^{\eta s} \|w^N(s)\|_{\dot{H}^{\tilde{\beta}}}^{\ell}\Big\|_{L^p(\Omega)}\le C\mathrm{e}^{\eta t}, \quad t\ge0.
	\end{equation}
\end{lemm}
\begin{proof}
	By the factorization method \cite{DaPratoZabczyk1992},
	\begin{equation}\label{eq_w_factor}
		w^N(s)=\frac{\sin(\pi \theta)}{\pi}\int_0^s (s-\sigma)^{\theta-1}S_N(s-\sigma)Y^N(\sigma)\dif\sigma, \quad \theta\in(0, \tfrac{1}{2}),
	\end{equation}
	where
	\begin{align*}
		Y^N(\sigma)=\int_0^{\sigma}(\sigma-r)^{-\theta}S_N(\sigma-r)\mathcal{P}_N\dif W(r) \in \dot{H}.
	\end{align*}
	For $q\ge 1$, the Burkholder--Davis--Gundy inequality, the contractivity \eqref{eq_AS} with $\gamma=0$  and \eqref{eq_AQ} give
	\begin{equation}\label{eq_Y}
		\EE[\|A^{\frac{\beta-2}{2}}Y^N(\sigma)\|_{\dot{H}}^q]
		\le C\Big(\int_0^{\sigma}(\sigma-r)^{-2\theta}\|A^{\frac{\beta-2}{2}}S(\sigma-r)Q^{\frac{1}{2}}\|_{\mathcal{L}_2(H)}^2\dif r\Big)^{\frac{q}{2}}
		\le C.
	\end{equation}
	Choose $\varepsilon\in(0,\beta-\tilde\beta)$, $\theta=\frac{1}{2}-\frac{\varepsilon}{8}$ and $q>\max\{\frac{8}{\varepsilon}, p\ell\}$. By \eqref{eq_w_factor}, \eqref{eq_AS} with $\gamma=1-\frac{\varepsilon}{2}$, H\"older's inequality and $\frac{\lambda_1^2}{2}-\frac{\eta}{\ell}>0$,
	\begin{align*}
		\mathrm{e}^{\eta s}\|w^N(s)\|_{\dot{H}^{\tilde{\beta}}}^{\ell}
		&\le C\mathrm{e}^{\eta s} \Big(\int_0^s (s-\sigma)^{\theta-1}\|S_N(s-\sigma)Y^N(\sigma)\|_{\dot{H}^{\beta-\varepsilon}}\dif \sigma \Big)^{\ell}
		\\
		&\le C\Big(\int_0^s (s-\sigma)^{\theta-\frac{3}{2}+\frac{\varepsilon}{4}}\mathrm{e}^{-(\frac{\lambda_1^2}{2}-\frac{\eta}{\ell})(s-\sigma)}\mathrm{e}^{\frac{\eta}{\ell}\sigma}\|A^{\frac{\beta-2}{2}}Y^N(\sigma)\|_{\dot{H}}\dif \sigma \Big)^{\ell}
		\\
		&\le C\Big(\int_0^s\mathrm{e}^{\frac{\eta q}{\ell}\sigma}\|A^{\frac{\beta-2}{2}}Y^N(\sigma)\|_{\dot{H}}^{q}\dif \sigma \Big)^{\frac{\ell}{q}},
	\end{align*}
	since $\theta-\frac32+\frac\varepsilon4=-1+\frac{\varepsilon}{8}$ and $q>\frac8\varepsilon$.
	The right-hand side is nondecreasing in $s$. Taking the supremum over $s\in[0,t]$, then the $p$-th moment, and using Jensen's inequality ($p\ell/q<1$) and \eqref{eq_Y}, we obtain
	\[
	\EE\Big[\Big(\sup_{s\in[0, t]} \mathrm{e}^{\eta s} \|w^N(s)\|_{\dot{H}^{\tilde{\beta}}}^{\ell}\Big)^p\Big]
	\le C\Big(\int_0^t \mathrm{e}^{\frac{q\eta}{\ell}\sigma}\EE[\|A^{\frac{\beta-2}{2}}Y^N(\sigma)\|_{\dot{H}}^q]\dif \sigma\Big)^{\frac{p\ell}{q}}
	\le C\mathrm{e}^{\eta p t}.
	\]
\end{proof}

\subsection{Uniform-in-time moment bounds and space-time  regularity}\label{subsec_momentbound_Galerkin}
We first use an $H^{-1}$ estimate to derive moment bounds in $H$.
\begin{lemm}\label{lem_u_L^2}
	Let $p\ge 2$. 
	If $u_0$ is $\mathcal{F}_{0}$-measurable with $u_0\in L^{2p}(\Omega; H)$, then there is $C>0$ independent of $N$ such that
	\begin{equation}\label{eq_u_H_Galerkin}
		\sup_{t\ge 0}\|u^N(t)\|_{L^p(\Omega; H)}\le C(\|u^N_0\|_{L^{2p}(\Omega; H)}^2+1),
	\end{equation}
	\begin{equation}\label{eq_Av}
		\begin{aligned}
			&\sup_{t\ge 0}\EE\Big[\Big(\int_0^t\mathrm{e}^{-\lambda_1^2(t-s)}\|Av^N(s)\|_{\dot{H}}^2\dif s\Big)^{\frac{p}{2}}\Big]
			+\sup_{t\ge 0}\EE\Big[\Big(\int_0^t\mathrm{e}^{-\lambda_1^2(t-s)}\|\nabla (v^N(s))^2\|^2\dif s\Big)^{\frac{p}{2}}\Big]
			\\
			&\quad\le C(\|u^N_0\|_{L^{2p}(\Omega; H)}^{2p}+1).
		\end{aligned}
	\end{equation}
\end{lemm}
\begin{proof}
	Taking the inner product of \eqref{eq_v} with $A_N^{-1}\mathcal{P}v^N$ and using Young's inequality and the embedding $H^{\beta}\hookrightarrow L^4$, we get
	\begin{align*}
		&\frac{1}{2}\frac{\dif}{\dif t}\|\mathcal{P}v^N(t)\|_{\dot{H}^{-1}}^2
		\\
		&\quad\le
		-\|A^{\frac{1}{2}} v^N(t)\|_{\dot{H}}^2
		-(a_0-\varepsilon)\|v^N(t)\|_{L^4}^4
		+C_{\varepsilon}(\|w^N(t)\|_{L^4}^4+\|(I-\mathcal{P})v^N(t)\|^4+1)
		\\
		&\quad\le
		-\frac{\lambda_1^2}{4}\|\mathcal{P}v^N(t)\|_{\dot{H}^{-1}}^2
		-\frac{3}{4}\|A^{\frac{1}{2}} v^N(t)\|_{\dot{H}}^2
		-\frac{a_0}{2}\|v^N(t)\|_{L^4}^4
		+C(\|w^N(t)\|_{\dot{H}^{\beta}}^4+\|(I-\mathcal{P})u_0\|^4+1).
	\end{align*}
	Multiplying by $\mathrm{e}^{\frac{\lambda_1^2}{2}t}$, integrating over $[0, t]$ and using \eqref{eq_mass_conserving}, we obtain
	\begin{equation}\label{eq_v_intL4}
		\begin{aligned}
			&\|\mathcal{P}v^N(t)\|_{\dot{H}^{-1}}^2
			+\frac{3}{2}\int_0^t\mathrm{e}^{-\frac{\lambda_1^2}{2}(t-s)}\|A^{\frac{1}{2}} v^N(s)\|_{\dot{H}}^2\dif s
			+a_0\int_0^t\mathrm{e}^{-\frac{\lambda_1^2}{2}(t-s)}\|v^N(s)\|_{L^4}^4\dif s
			\\
			&\quad\le C\Big(\mathrm{e}^{-\frac{\lambda_1^2}{2}t}\|\mathcal{P}u_0^N\|_{\dot{H}^{-1}}^{2}
			+\|(I-\mathcal{P})u_0\|^{4}+\int_0^t\mathrm{e}^{-\frac{\lambda_1^2}{2}(t-s)}\|w^N(s)\|_{\dot{H}^{\beta}}^4\dif s+1\Big).
		\end{aligned}
	\end{equation}
	Next we take the inner product of \eqref{eq_v} with $v^N(t)$. 
	By the inequality \eqref{eq_dotH_Pinifity}, the fact $A(H_N)\subset H_N$, integration by parts, Young's inequality and the Sobolev embedding $H^{\beta}\hookrightarrow L^{\infty}$, we derive
	\begin{align*}
		\frac{1}{2}\frac{\dif }{\dif t}\|v^N(t)\|^2
		&\le
		-\frac{\lambda_1^2}{2}\|\mathcal{P}v^N(t)\|_{\dot{H}}^2
		-\frac{1}{2}\|Av^N(t)\|_{\dot{H}}^2
		+a_0\langle (v^N(t))^3, \Delta v^N(t)\rangle
		\\
		&\quad
		-\big\langle F(v^N(t)+w^N(t))-a_0(v^N(t))^3, A_Nv^N(t)\big\rangle
		\\
		&\le
		-\frac{\lambda_1^2}{2}\|v^N(t)\|^2
		-\frac{1}{4}\|Av^N(t)\|_{\dot{H}}^2
		-\frac{3a_0}{4}\|\nabla(v^N(t))^2\|^2
		\\
		&\quad
		+C\big(\|(I-\mathcal{P})v^N(0)\|^2+\|\mathcal{P}v^N(t)\|_{\dot{H}^{-1}}^2+\|w^N(t)\|_{L^{\infty}}^2\|v^N(t)\|_{L^4}^4+\|w^N(t)\|_{\dot{H}^{\beta}}^6+1\big).
	\end{align*}
	We multiply by $\mathrm{e}^{\lambda_1^2t}$, integrate over $[0, t]$, take the $\frac{p}{2}$-th power and the conditional expectation given $\mathcal{F}_0$. 
	By \eqref{eq_v_intL4},  H\"older's inequality and \eqref{eq_Oconvolution2} with $\ell=2$ and $\eta=\frac{\lambda_1^2}{2}$, we obtain
	\begin{equation}\label{eq_Av2}
		\begin{aligned}
			&\EE_0[\|v^N(t)\|^p]
			\\
			&\quad+\EE_0\Big[\Big(\frac14\int_0^t\mathrm{e}^{-\lambda_1^2(t-s)}\|Av^N(s)\|_{\dot{H}}^2\dif s\Big)^{\frac{p}{2}}\Big]
			+\EE_0\Big[\Big(\frac{3a_0}{2}\int_0^t\mathrm{e}^{-\lambda_1^2(t-s)}\|\nabla (v^N(s))^2\|^2\dif s\Big)^{\frac{p}{2}}\Big]
			\\
			&\le C\EE_0[\|v^N(0)\|^p]
			+C\Big(\EE_0\Big[\Big(\mathrm{e}^{-\frac{\lambda_1^2}{2}t}\sup_{0\le r\le t}\mathrm{e}^{\frac{\lambda_1^2}{2}r}\|w^N(r)\|_{L^{\infty}}^2\Big)^p\Big]
			\Big)^{\frac{1}{2}}
			\\
			&\quad\times\Big(\EE_0\Big[\Big(\int_0^t\mathrm{e}^{-\frac{\lambda_1^2}{2}(t-s)}\|v^N(s)\|_{L^4}^4\dif s\Big)^{p}\Big]\Big)^{\frac{1}{2}}
			\\
			&\quad
			+C\int_0^t\mathrm{e}^{-\lambda_1^2(t-s)}\big(\EE_0[\|w^N(s)\|_{\dot{H}^{\beta}}^{3p}+\|\mathcal{P}v^N(s)\|_{\dot{H}^{-1}}^p]+1\big)\dif s
			\\
			&\le C(\|u^N_0\|^{2p}+1).
		\end{aligned}
	\end{equation}
	Taking expectations and using $u^N=v^N+w^N$ and \eqref{eq_Oconvolution} completes the proof.
\end{proof}

\begin{lemm}\label{lem_J}
	Let $d\in\{2, 3\}$ and $p\ge 1$. 
	If $u_0$ is $\mathcal{F}_{0}$-measurable with $u_0\in L^{2p}(\Omega; H^1)$, then there is $C>0$ independent of $N$ such that
	\begin{equation}\label{eq_nabla_v}
		\sup_{t\ge 0} \|\mathcal{P} v^N(t)\|_{L^p(\Omega; \dot{H}^1)}\le C(\|u^N_0\|_{L^{2p}(\Omega; H^1)}^2+1).
	\end{equation}
\end{lemm}
\begin{proof}
	Consider the energy
	\begin{align*}
		J(v)=\frac{1}{2}\|\nabla v\|^2+\frac{a_0}{4}\|v\|_{L^4}^4+\frac{a_1}{2}\|v\|^2+\frac{a_1^2}{4a_0}|\mathcal{D}|+1 .
	\end{align*}
	By the conservation of mean value \eqref{eq_mass_conserving},  
	\begin{align*}
		&\|\mathcal{P}(Av^N(t)+\mathcal{P}_NF(v^N(t)))\|_{\dot{H}^{-1}}^2
		\\
		&\quad\ge
		\|A^{\frac{1}{2}}v^N(t)\|_{\dot{H}}^2
		+2a_0\|v^N(t)\|_{L^4}^4
		+2a_1\|\mathcal{P}v^N(t)\|^2
		-2a_0\langle (I-\mathcal{P})v^N(t), (v^N(t))^3\rangle
		\\
		&\quad\ge
		\|\nabla v^N(t)\|^2
		+a_0\|v^N(t)\|_{L^4}^4
		+2a_1\|v^N(t)\|^2
		-C(\|(I-\mathcal{P})v^N(t)\|^4
		+\|(I-\mathcal{P})v^N(t)\|^2)
		\\
		&\quad\ge 2J(v^N(t))-C(\|(I-\mathcal{P})u_0\|^4+1).
	\end{align*}
	By the above estimate, the definition of $v^N(t)$ in \eqref{eq_v}, and Young's inequality, choose an exponent $\tilde{\beta}\in(\frac{d}{2}, \beta)\backslash\{\frac{3}{2}\}$ such that
	\begin{align*}
		\frac{\dif }{\dif t}J(v^N(t))
		&\le
		-(1-\varepsilon)\|A^{\frac{1}{2}}(Av^N(t)+\mathcal{P}_NF(v^N(t)))\|_{\dot{H}}^2
		\\
		&\quad +C_{\varepsilon}\| \nabla(3a_0(v^N(t))^2w^N(t)+3a_0(v^N(t))(w^N(t))^2+a_0(w^N(t))^3+a_1w^N(t))\|^2
		\\
		&\le 
		-\frac{3}{2}\lambda_1^2(J(v^N(t)))+C\|(I-\mathcal{P})v^N(t)\|^4
		\\
		&\quad +C\big(\|(v^N(t))^2\|_{W^{1,2}}^2+\|Av^N(t)\|_{\dot{H}}^2+1\big)\big(\|w^N(t)\|_{\dot{H}^{\tilde{\beta}}}^6+1\big),
	\end{align*}
	where in the last inequality, by the Sobolev embedding $H^{\tilde{\beta}}\hookrightarrow L^{\infty}$, $\tilde{\beta}\in(\frac{d}{2}, \beta)\backslash\{\frac{3}{2}\}$, and H\"older's inequality,  we have invoked the following estimate, which has also been employed in \cite{QiCaiWang2024}:
	\begin{align*}
		&\|\nabla(3a_0(v^N)^2w^N+3a_0(v^N)(w^N)^2+a_0(w^N)^3+a_1w^N)\|
		\\
		&\, \le C
		\big(\|\nabla (v^N)^2\|\|w^N\|_{\dot{H}^{\tilde{\beta}}}
		+\|(v^N)^2\|_{W^{1, 2}}\|w^N\|_{\dot{H}^{\tilde{\beta}}}
		+\|\nabla v^N\|\|w^N\|_{\dot{H}^{\tilde{\beta}}}^2
		\\
		&\,\quad +\|Av^N\|_{\dot{H}}\|w^N\|_{\dot{H}^{\tilde{\beta}}}^2+\|w^N\|_{\dot{H}^{\tilde{\beta}}}^3+1\big)
		\\
		&\,\le C(\|(v^N)^2\|_{W^{1, 2}}+\|Av^N\|_{\dot{H}}+1)(\|w^N\|_{\dot{H}^{\tilde{\beta}}}^3+1). 
	\end{align*}
	Multiply by $\expp^{\frac{3}{2}\lambda_1^2t}$ and integrate over $[0, t]$.  
	Raise both sides to the power $\frac{p}{2}$ and take conditional expectations given $\mathcal{F}_0$. 
	Using the identity $\|(v^N)^2\|_{W^{1, 2}}^2= \|v^N\|_{L^4}^4+\|\nabla(v^N)^2\|^2$ and applying the regularity estimates \eqref{eq_Oconvolution}, \eqref{eq_Oconvolution2} with $\eta=\frac{\lambda_1^2}{2}$ and $\ell=6$, H\"older's inequality, the estimates \eqref{eq_v_intL4} and \eqref{eq_Av2} with exponent $2p$, we have
	\begin{align*}
		\EE_0[(J(v^N(t)))^\frac{p}{2}]
		&\le C\EE_0[(J(u^N_0))^{\frac{p}{2}}]
		+C
		\Big(\EE_0\Big[\Big(\expp^{-\frac{\lambda_1^2}{2}t}\sup_{s\in[0, t]}(1+\|w^N(s)\|_{\dot{H}^{\tilde{\beta}}}^6)\expp^{\frac{\lambda_1^2}{2}s}\Big)^{p}\Big]\Big)^{\frac{1}{2}}
		\\
		&\quad \times \Big(\EE_0\Big[\Big(\int_0^t (\|v^N(s)\|_{L^4}^4+\|\nabla (v^N(s))^2\|^2
		+\|Av^N(s)\|_{\dot{H}}^2+1)\expp^{-\lambda_1^2(t-s)}\dif s\Big)^{p}\Big]\Big)^{\frac{1}{2}}
		\\
		&\le C(\|u^N_0\|_{H^1}^{2p}+1).
	\end{align*}
	Taking the full expectation directly yields the desired estimate \eqref{eq_nabla_v}.  
\end{proof}

\begin{thmm}\label{thm_u_H^beta_Galerkin}
	Let $p\ge 2$. 
	If $u_0$ is $\mathcal{F}_{0}$-measurable with $u_0\in L^q(\Omega; H^{\beta})$, for $q$ large enough, $\beta \in (\frac{d}{2}, 2]$, then there is $C>0$ independent of $N$ such that
	\begin{equation}\label{eq_u_H^beta_Galerkin}
		\sup_{t\ge 0} \|u^N(t)\|_{L^p(\Omega; H^{\beta})}+\sup_{t\ge 0} \|u^N(t)\|_{L^p(\Omega; L^{\infty})}\le C(\|u^N_0\|_{L^{18p}(\Omega; H^{\beta})}^{18}+1).
	\end{equation}
	Moreover, for $\tilde{\beta}\in[0, \beta]$ and $0\le s<t$,  there is a constant $C$ independent of $N$, $s$ and $t$ such that
	\begin{equation}\label{eq_ut-us_regularity}
		\|u^N(t)-u^N(s)\|_{L^p(\Omega; H^{\tilde{\beta}})}\le C(\|u^N_0\|_{L^{18p}(\Omega; H^{\beta})}^{18}+1)(t-s)^{\frac{\beta-\tilde{\beta}}{4}}.
	\end{equation}
\end{thmm}
\begin{proof}
	Since the proof for $d = 1$ relies primarily on the Gagliardo--Nirenberg inequality
	\[
		\|v\|_{L^6} \le C\big(\|Av\|^{\frac{1}{6}}\|v\|^{\frac{5}{6}} + \|v\|\big), \quad v \in H^2,
	\]
	together with the estimates in Lemma~\ref{lem_u_L^2} (see \cite{CuiHongSun2021CH, DengWangCao2025} for detailed proofs), we omit the details and consider only the cases $d = 2, 3$ below.
	By \eqref{eq_nabla_v} and the Sobolev embedding $H^1\hookrightarrow L^6$,  for $p\ge 2$, we directly obtain
	\begin{align*}
		\sup_{t\ge 0}\|u^N(t)\|_{L^p(\Omega; L^6)}
		&\le C\sup_{t\ge 0} \|\mathcal{P} v^N(t)\|_{L^p(\Omega; \dot{H}^1)}+C\sup_{t\ge 0} \|w^N(t)\|_{L^p(\Omega; L^6)}+C\|(I-\mathcal{P})u_0\|_{L^p(\Omega; H)}
		\\
		&\le C(\|u^N_0\|_{L^{2p}(\Omega; H^1)}^2+1). 
	\end{align*}
	For a parameter $\tilde{\beta}\in(\frac{d}{2}, \beta)\backslash\{\frac{3}{2}\}$, by the mild solution of $u^N(t)$, the contraction of $S_N(t)$ on $H^{\tilde{\beta}}$, the estimate \eqref{eq_AS} with $\gamma=1+\frac{\tilde{\beta}}{2}$, the Sobolev embedding $H^{\beta}\hookrightarrow L^{6}$ and the bound \eqref{eq_Oconvolution}, we have
	\begin{equation}\label{eq_u_H^beta_Galerkin2}
		\begin{aligned}
			\|u^N(t)\|_{L^p(\Omega; H^{\tilde{\beta}})}
			&\le C\big(\|u^N_0\|_{L^p(\Omega; H^{\beta})}
			+\int_0^t
			(t-s)^{-\frac{1}{2}-\frac{\tilde{\beta}}{4}}\expp^{-\frac{\lambda_1^2}{2}(t-s)}\|u^N(s)\|_{L^{3p}(\Omega; L^6)}^3 \dif s+1\big)
			\\
			&\le C(\|u^N_0\|_{L^{6p}(\Omega; H^{\beta})}^6+1).
		\end{aligned}
	\end{equation}
	Using the Sobolev embedding $H^{\tilde{\beta}}\hookrightarrow L^{\infty}$ for $\tilde{\beta}\in(\frac{d}{2}, \beta)\backslash\{\frac{3}{2}\}$ yields
	\[
		\sup_{t\ge 0}\|u^N(t)\|_{L^p(\Omega; L^{\infty})}\le C(\|u^N_0\|_{L^{6p}(\Omega; H^{\beta})}^6+1).
	\]
	To estimate the $H^{\beta}$-norm, repeating the proof procedure above, by the estimate \eqref{eq_AS}, the moment bound of $H^{\tilde{\beta}}$-norm, $\tilde{\beta}\in(\frac{d}{2}, \beta)\backslash\{\frac{3}{2}\}$ and the algebra property \eqref{eq_algebra}, we can obtain
	\begin{align*}
		\|u^N(t)\|_{L^p(\Omega; H^{\beta})}
		&\le C\big(\|u^N_0\|_{L^p(\Omega; H^{\beta})}
		+\int_0^t
		(t-s)^{-\frac{2+\beta-\tilde{\beta}}{4}}\expp^{-\frac{\lambda_1^2}{2}(t-s)}\|F(u^N(s))\|_{L^{p}(\Omega; H^{\tilde{\beta}})} \dif s+1\big)
		\\
		&\le C(\|u^N_0\|_{L^{18p}(\Omega; H^{\beta})}^{18}+1).
	\end{align*}
	Finally, \eqref{eq_ut-us_regularity} follows from the mild formulation, the estimates \eqref{eq_ASS}, \eqref{eq_AQ}, \eqref{eq_OOconvolution} and \eqref{eq_u_H^beta_Galerkin2}. 
\end{proof}

\subsection{Uniform-in-time strong convergence}\label{subsec_strong}
At each fixed time, through the existing finite-time strong convergence of the Galerkin approximation in \cite{QiCaiWang2024}, the lower semi-continuity
and Fatou's lemma allow us to pass to the limit in
\eqref{eq_u_H_Galerkin} and \eqref{eq_u_H^beta_Galerkin},
with constants independent of time. 
\begin{prop}\label{prop_moment_bound_u}
	For $p\ge 2$, suppose $u_0$ is $\mathcal{F}_{0}$-measurable and $u_0\in L^q(\Omega; H)$ with $q$ large enough. Then there is a constant $C>0$ such that 
	\[
		\sup_{t\ge 0}\|u(t)\|_{L^p(\Omega; H)}\le C(1+\|u_0\|_{L^{q}(\Omega; H)}^{2}).
	\]
	Moreover, if $u_0\in L^q(\Omega; H^{\beta})$, $\beta\in(\frac{d}{2}, 2]$, then there are constants $C>0$ and $\ell_1\ge 2$ such that 
	\begin{equation}\label{eq_moment_bound2_u}
		\sup_{t\ge 0}\|u(t)\|_{L^p(\Omega; H^{\beta})}+\sup_{t\ge 0}\|u(t)\|_{L^p(\Omega; L^{\infty})}\le C(1+\|u_0\|_{L^{q}(\Omega; H^{\beta})}^{\ell_1}).
	\end{equation}
\end{prop}

Using the estimates already established, we can in fact also obtain the following exponentially weighted estimate of $u^N(t)$, whose proof is given in the Appendix.
\begin{thmm}\label{thm_eue_bound}
	Let $p\ge 1$, $\ell \ge 2$, $\tilde{\beta}\in(\frac{d}{2}, \beta)$, $\eta\in (0, \lambda_1^2)$ and $\tilde{p}\ge p\ell$. If $u_0$ is $\mathcal F_0$-measurable with $u_0\in L^{18\tilde{p}}(\Omega; H^\beta)$, then
	\begin{equation}\label{eq_eue_bound}
		\Big\|\sup_{s\in[0, t]} \mathrm{e}^{\eta s}\|u^N(s)\|_{H^{\tilde{\beta}}}^{\ell}\Big\|_{L^p(\Omega)}\le C\big(1+\|u_0\|_{L^{18\tilde{p}}(\Omega;H^\beta)}^{18\ell}\big)\mathrm{e}^{\eta t}, \quad t\ge0, 
	\end{equation}
	where $C$ is independent of $N$ and $t$.
\end{thmm}

\begin{thmm}\label{thm_semi_strong}
	Let Assumption~\ref{assu_dissipative} hold and $p\ge 2$. For $u_0\in H^{\beta}$ and $N\in\mathbb{N}$, let $u^N(t)$ and $u(t)$ be the solutions of \eqref{eq_Galerkin} and \eqref{SCHE_SEE} driven by the same Wiener process, with initial values $u^N(0)=\mathcal{P}_Nu_0$ and $u(0)=u_0$, respectively.
	Then there exist constants $C>0$ and $\ell\ge 2$, independent of $N$ and $u_0$, such that
	\begin{equation}\label{eq_strong}
		\sup_{t\ge 0}
		\|u^N(t)-u(t)\|_{L^p(\Omega; \dot{H})}
		\le C(1+\|u_0\|_{H^{\beta}}^{\ell})\lambda_{N+1}^{-\frac{\beta}{2}}.
	\end{equation}
\end{thmm}
\begin{proof}
	Since $(I-\mathcal{P})u(t)=(I-\mathcal{P})u^N(t)$ for $t\ge 0$, we have $u^N(t)-u(t)\in \dot{H}$.
	By the projection estimate \eqref{eq_projection} with $\gamma=\beta$, it is sufficient to estimate the term $E_N(t):=\mathcal{P}_Nu(t)-u^N(t)$, which satisfies the equation
	\begin{equation}\label{eq_error_E_N(t)_equation}
		\dif E_N(t)+A_N^2E_N(t)\dif t+A_N\mathcal{P}_N(F(u(t))-F(u^N(t))) \dif t=0, \quad E_N(0)=0.
	\end{equation}
	Taking the $H$-inner product with $A_N^{-1}\mathcal{P}E_N(t)$ on both sides of \eqref{eq_error_E_N(t)_equation}, we obtain
	\begin{align*}
		\frac{1}{2}\frac{\dif}{\dif t}\|E_N(t)\|_{\dot{H}^{-1}}^2
		&\le -\|E_N(t)\|_{\dot{H}^1}^2-(a_1-\delta)\|E_N(t)\|_{\dot{H}}^2
		\\
		&\quad
		+C_{\delta}(\|u(t)\|_{L^{\infty}}^4+\|\mathcal{P}_Nu(t)\|_{L^{\infty}}^4+1)\|(I-\mathcal{P}_N)u(t)\|_{\dot{H}}^2
		\\
		&\le 
		-(\frac{3}{4}\lambda_1^2+(a_1-\delta)\lambda_1)\|E_N(t)\|_{\dot{H}^{-1}}^2
		-\frac{1}{4}\|E_N(t)\|_{\dot{H}^{1}}^2
		\\
		&\quad +C_{\delta}\lambda_{N+1}^{-\beta}(\|u(t)\|_{H^{\beta}}^4+1)\|\mathcal{P}u(t)\|_{\dot{H}^{\beta}}^2. 
	\end{align*}
	By Assumption~\ref{assu_dissipative}, integrating and raising both sides to the $\frac{p}{2}$-th power and choosing $\delta<\frac{2a_1+\lambda_1}{4}$, we obtain
	\[
	\|E_N(t)\|_{\dot{H}^{-1}}^p
	+\Big(\frac{1}{2}\int_0^t \expp^{-\frac{\lambda_1^2}{2}(t-s)}\|E_N(s)\|_{\dot{H}^1}^2 \dif s\Big)^{\frac{p}{2}}
	\le  C\lambda_{N+1}^{-\frac{p\beta}{2}}
	\int_0^t\expp^{-\frac{\lambda_1^2}{2}(t-s)}
	\|\mathcal{P}u(s)\|_{\dot{H}^{\beta}}^p\big(\|u(s)\|_{H^{\beta}}^{2p}+1\big)\dif s. 
	\]
	Taking expectation on both sides and applying the time-uniform moment bound \eqref{eq_moment_bound2_u}, we obtain
	\begin{equation}\label{eq_EN1}
		\|E_N(t)\|_{L^p(\Omega; \dot{H}^{-1})}
		+\Big\|\int_0^t \expp^{-\frac{\lambda_1^2}{2}(t-s)}\|E_N(s)\|_{\dot{H}^1}^2 \dif s \Big\|_{L^{\frac{p}{2}}(\Omega)}^{\frac{1}{2}}\le C(1+\|u_0\|_{H^{\beta}}^{3\ell_1})\lambda_{N+1}^{-\frac{\beta}{2}}. 
	\end{equation}
	The mild form of \eqref{eq_error_E_N(t)_equation} gives
	\begin{align*}
		\|E_N(t)\|_{L^p(\Omega; \dot{H})}
		&
		\le\Big\|\int_0^tS_N(t-s)A_N(F(u(s))-F(\mathcal{P}_Nu(s)))\dif s\Big\|_{L^p(\Omega; \dot{H})} 
		\\
		&\quad +\Big\|\int_0^tS_N(t-s)A_N(F(\mathcal{P}_Nu(s))-F(u^N(s)))\dif s\Big\|_{L^p(\Omega; \dot{H})}
		\\
		&=:\mathcal{E}_1+\mathcal{E}_2.
	\end{align*}
	By the estimates \eqref{eq_AS}, \eqref{eq_DF}, \eqref{eq_projection} and the bounds \eqref{eq_moment_bound2_u}, we have
	\begin{align*}
		\mathcal{E}_1&\le C\int_0^t\expp^{-\frac{\lambda_1^2}{2}(t-s)}(t-s)^{-\frac{1}{2}}
		\big(\|u(s)\|_{L^{4p}(\Omega; H^{\beta})}^2+1\big)\big\|(I-\mathcal{P}_N)u(s)\big\|_{L^{2p}(\Omega; \dot{H})}\dif s
		\\
		&\le C(1+\|u_0\|_{H^{\beta}}^{3\ell_1})\lambda_{N+1}^{-\frac{\beta}{2}}.
	\end{align*}
	Choose $\zeta=\gamma\in (\frac{1}{2}, \min\{\beta, 1\})$ ($d=1$) and $\zeta=1$, $\gamma\in(\frac{d}{2}, \beta)$ ($d=2, 3$). 
	Applying  \eqref{eq_AS} and H\"older's inequality together with \eqref{eq_EN1}, the moment bounds \eqref{eq_u_H^beta_Galerkin}, \eqref{eq_moment_bound2_u}, \eqref{eq_Auv_v1} and \eqref{eq_Auv_v2} give
	\begin{align*} 
		\mathcal{E}_2
		&\le 
		C\Big\|\int_0^t(t-s)^{-\frac{1}{2}+\frac{\zeta}{4}}\expp^{-\frac{\lambda_1^2}{2}(t-s)}\|A^{\frac{\zeta}{2}}\mathcal{P}_N(F(\mathcal{P}_Nu(s))-F(u^N(s)))\| \dif s\Big\|_{L^p(\Omega)}
		\\
		&\le C\Big\|\int_0^t\expp^{-\frac{\lambda_1^2}{2}(t-s)}\|E_N(s)\|_{\dot{H}^1}^2\dif s\Big\|_{L^{p}(\Omega)}^{\frac{1}{2}}
		\\
		&\quad \times\Big\|\int_0^t(t-s)^{-1+\frac{\zeta}{2}}\expp^{-\frac{\lambda_1^2}{2}(t-s)}(\|u(s)\|_{H^{\beta}}^4+\|u^N(s)\|_{H^{\beta}}^4+1)\dif s\Big\|_{L^{p}(\Omega)}^{\frac{1}{2}}
		\\
		&\le C(1+\|u_0\|_{H^{\beta}}^{5\ell_1})\lambda_{N+1}^{-\frac{\beta}{2}}.
	\end{align*}
\end{proof}

\section{The fully discrete scheme and long-time weak error analysis}\label{sec_fully_discrete_scheme}
Let $\tau\in(0, 1)$ be the time step and $t_m=m\tau$, $m\in\mathbb{N}_0$.
Based on the Galerkin approximation \eqref{eq_Galerkin}, we consider the strongly tamed accelerated exponential Euler scheme
\begin{equation}\label{eq_fully_discrete_scheme}
	u^N_{m+1}
	=S_N(\tau)u^N_m
	-G_mA_N^{-1}(I-S_N(\tau))\mathcal{P}\mathcal{P}_NF(u^N_m)+\int_{t_m}^{t_{m+1}}S_N(t_{m+1}-s)\mathcal{P}_N \dif W(s), \quad u^N_0=\mathcal{P}_Nu_0,
\end{equation}
where $A_N^{-1}$ is the inverse of $A_N$ on $\mathcal{P}(H_N)$ and the taming factor is
\begin{equation}\label{eq_G}
	G_m:=\min \Big\{\big(1+\tau^{\sigma}\|u^N_m\|_{H^{\beta}}^{K}\big)^{-1},\ \expp^{\vartheta\tau}G_{m-1}\Big\}, \quad m\ge1, \quad
	G_0:=\big(1+\tau^{\sigma}\|u^N_0\|_{H^{\beta}}^{K}\big)^{-1},
\end{equation}
with parameters $\sigma, K, \vartheta>0$. For the analysis we use the continuous interpolation
\begin{equation}\label{eq_fully_discretization_continuous}
	u^{N, \tau}(t)
	= S_N(t)u_0^N
	- \int_0^t G_{\lfloor s/\tau\rfloor}S_N(t-s)A_N \mathcal{P}_NF(u^{N, \tau}(\kappa(s)))\dif s
	+ w^N(t),
\end{equation}
where $\kappa(s):=\lfloor s/\tau\rfloor\tau$. Then $u^{N,\tau}(t_m)=u^N_m$, and on $[t_m,t_{m+1})$
\begin{equation}\label{eq_interp_SDE}
	\dif u^{N,\tau}(t)=\big(-A_N^2u^{N,\tau}(t)-G_mA_N\mathcal{P}_NF(u^N_m)\big)\dif t+\mathcal{P}_N\dif W(t).
\end{equation}

\begin{rema}\label{rem_parameters}
	\begin{enumerate}[(i)]
		\item 
		If $\sigma \ge 1$ and $K \ge 3$, this scheme actually imposes more restrictive conditions than the standard tamed scheme used in \cite{HutzenthalerJentzenKloeden2012, Wang2020, BrehierCuiWang2026}. 
		In the subsequent numerical analysis, we will impose explicit restrictions on $(\sigma, K, \vartheta)$, which may become increasingly stringent as the proof progresses. 
		Determining the optimal selection of such parameters may demand more delicate analytical techniques, and we do not address the necessity of these bounds. 
		\item 
		Since the restriction on the choice of  $\vartheta$ is primarily used in the energy argument of Lemma~\ref{lem_Jm}, it suffices to choose an arbitrary $\vartheta>0$ in practical computations when $d = 1$. 
	\end{enumerate}
\end{rema}

\subsection{Uniform-in-time moment bounds and space-time regularity}\label{subsec_fully_discrete_bound}
Define the processes
\begin{equation}\label{eq_vN}
	\begin{aligned}
		v^{N, \tau}(t)&:=S_N(t)u^N_0-\int_0^tG_{\lfloor s/\tau\rfloor}S_N(t-s)A_N\mathcal{P}_NF(u^{N, \tau}(\kappa(s)))\dif s,
		\\
		r^{N, \tau}(t)&:=w^N(\kappa(t))+v^{N, \tau}(\kappa(t))-v^{N, \tau}(t).
	\end{aligned}
\end{equation}
Then $u^{N, \tau}(t)=v^{N, \tau}(t)+w^N(t)$, $u^{N,\tau}(\kappa(t))=v^{N,\tau}(t)+r^{N,\tau}(t)$, and for almost every $t$
\begin{equation}\label{eq_vNtau_equation}
	\frac{\dif}{\dif t} v^{N, \tau}(t)=-A_N^2v^{N, \tau}(t)-G_{\lfloor t/\tau\rfloor}A_N\mathcal{P}_NF\big(v^{N, \tau}(t)+r^{N, \tau}(t)\big), \quad v^{N, \tau}(0)=u^N_0.
\end{equation}

In \eqref{eq_vNtau_equation}, the process $r^{N,\tau}$ plays the role of $w^N$ in \eqref{eq_v}. 
We first bound $v^{N, \tau}(t)-v^{N, \tau}(\kappa(t))$ pathwise; the proof is given in the Appendix.
\begin{lemm}\label{lem_rN_Hbeta}
	Let $N\in\mathbb{N}$, $\tau\in(0, 1)$, $\sigma/K\le \frac{1}{8}$ and $K\ge 3$. There is $C>0$ independent of $N$ and $\tau$ such that, almost surely,
	\begin{equation}\label{eq_v-v_Hbeta}
		\sup_{t\ge 0}\|v^{N, \tau}(t)-v^{N, \tau}(\kappa(t))\|_{H^{\beta}}\le C(\|u^N_0\|_{H^{\beta}}+1).
	\end{equation}
\end{lemm}
Combining \eqref{eq_v-v_Hbeta} with Lemmas~\ref{lem_convolution} and \ref{lem_convolution2} gives the following bounds for $r^{N,\tau}$.
\begin{lemm}\label{lem_r_regularity}
	Let $p, \ell\ge 2$, $\sigma/K\le \frac{1}{8}$, $K\ge 3$, and let $u_0$ be $\mathcal{F}_{0}$-measurable with $u_0\in L^q(\Omega; H^{\beta})$ for $q$ large enough. For $\tilde{\beta}\in[0,\beta]$ there is $C>0$ independent of $N$ and $\tau$ such that
	\begin{equation}\label{eq_r_bound}
		\sup_{t\ge 0}\EE[\|r^{N, \tau}(t)\|_{H^{\tilde{\beta}}}^p]+\sup_{t\ge 0}\EE[\|r^{N, \tau}(t)\|_{L^{\infty}}^p]\le C.
	\end{equation}
	Moreover, for $\tilde{\beta}\in(\frac{d}{2}, \beta)$ and $\eta\in(0, \lambda_1^2)$ there is $C>0$ independent of $N$, $\tau$ and $t$ such that
	\begin{equation}\label{eq_r_bound2}
		\Big\|\sup_{s\in[0, t]}\expp^{\eta s} \|r^{N, \tau}(s)\|_{H^{\tilde{\beta}}}^{\ell}\Big\|_{L^p(\Omega)}\le C\expp^{\eta t}, \quad t\ge0.
	\end{equation}
\end{lemm}
We continue the argument from Section~\ref{sec_Galerkin} to establish moment bounds uniform in time for the fully discrete scheme. Repeating the proof of Lemma~\ref{lem_u_L^2}, we obtain the following estimate for $d\le 3$:
\begin{equation}\label{eq_priori_full_discrete_estimate}
	\begin{aligned}
		&\sup_{t\ge 0}\|\mathcal{P}v^{N, \tau}(t)\|_{L^p(\Omega; \dot{H}^{-1})}
		+\sup_{t\ge 0}\Big\|\int_0^t\expp^{-\frac{\lambda_1^2}{4}(t-s)}\big(\|A^{\frac{1}{2}}v^{N, \tau}(s)\|^2+G_{\lfloor s/\tau \rfloor}\|v^{N, \tau}(s)\|_{L^4}^4\big)\dif s\Big\|_{L^{\frac{p}{2}}(\Omega)}\le C, 
		\\
		&\sup_{t\ge 0}\|v^{N, \tau}(t)\|_{L^p(\Omega; H)}+\sup_{t\ge 0}\Big\|\int_0^t\expp^{-\frac{\lambda_1^2}{2}(t-s)}\big(\|Av^{N, \tau}(s)\|^2+G_{\lfloor s/\tau \rfloor}\|\nabla (v^{N, \tau}(s))^2\|^2\big)\dif s\Big\|_{L^{\frac{p}{2}}(\Omega)}\le C.
	\end{aligned}
\end{equation}
Next, we seek an $H^1$ bound for $v^{N, \tau}$. 
To handle the taming term $G_m$, define the discrete energy
\begin{equation}\label{eq_Jm}
	J_m(v):=\frac{1}{2}\|\nabla v\|^2+G_m\int_{\mathcal{D}}\Big(\frac{a_0}{4}v^4+\frac{a_1}{2}v^2+\frac{a_1^2}{4a_0}\Big)\dif x+1, \quad m\in\mathbb{N}_0. 
\end{equation}
For $G_m=1$ this is the energy $J$ of Lemma~\ref{lem_J}. 
On $[t_m,t_{m+1})$ the drift in \eqref{eq_vNtau_equation} is $-A_N\mathcal{P}_N(Av+G_mF(v))$ up to the perturbation by $r^{N,\tau}$, and $Av+G_mF(v)$ is the derivative of $J_m$. 
Thus $J_m$ is the natural energy on this interval, and the only new difficulty is the change from $J_m$ to $J_{m+1}$ at the grid point $t_{m+1}$. 
Consider the energy
\[
\tilde{J}(t):=J_{\lfloor t/\tau\rfloor}(v^{N, \tau}(t)), \quad t\ge 0. 
\]
The following lemma provides the key treatment of the growth at the grid points. 

\begin{lemm}\label{lem_Jm}
	Let $p\ge 2$, $d\in\{2, 3\}$, $\sigma/K\le\frac18$, $K\ge3$ and $\vartheta\in(0,\frac{\lambda_1^2}{4})$, and let $u_0$ be $\mathcal F_0$-measurable with $u_0\in L^q(\Omega;H^\beta)$ for $q$ large enough. 
	Then there is $C>0$ independent of $N$ and $\tau$ such that
	\begin{equation}\label{eq_Jm_bound}
		\sup_{t\ge0}\EE[(\tilde{J}(t))^p]\le C.
	\end{equation}
\end{lemm}
\begin{proof}
	Arguing as in the proof of Lemma~\ref{lem_J}, by Young's inequality and $G_m\le 1$, we obtain that for $t\in[t_m, t_{m+1})$ and $m\in\mathbb{N}_0$
	\[
		\|\mathcal{P}(Av^{N, \tau}(t)+G_m\mathcal{P}_NF(v^{N, \tau}(t)))\|_{\dot{H}^{-1}}^2\ge 2J_m(v^{N, \tau}(t))-C(1+\|(I-\mathcal{P})u_0\|^4).
	\]
	For $\tilde{\beta}\in(\frac{d}{2}, \beta)$, since $G_m^2\le G_m\le 1$, we can still obtain
	\begin{align*}
		&\frac{\dif }{\dif t}J_m(v^{N, \tau}(t))
		\\
		&\,=-\|A^{\frac{1}{2}}(Av^{N, \tau}(t)+G_m\mathcal{P}_NF(v^{N, \tau}(t)))\|^2
		\\
		&\,\quad -G_m\langle A^{\frac{1}{2}}(Av^{N, \tau}(t)+G_m\mathcal{P}_NF(v^{N, \tau}(t))), A^{\frac{1}{2}}\mathcal{P}_N(F(v^{N, \tau}(t)+r^{N, \tau}(t))-F(v^{N, \tau}(t)))\rangle 
		\\
		&\,\le -\frac{3}{2}\lambda_1^2J_m(v^{N, \tau}(t))+C(\mathcal{R}(t)+\|(I-\mathcal{P})u_0\|^4),
	\end{align*}
	where $\mathcal{R}(t)=(1+\|Av^{N, \tau}(t)\|^2
	+G_{\lfloor t/\tau \rfloor}\|\nabla (v^{N, \tau}(t))^2\|^2
	+G_{\lfloor t/\tau \rfloor}\|v^{N, \tau}(t)\|_{L^4}^4)(1+\|r^{N, \tau}(t)\|_{H^{\tilde{\beta}}}^6)$.
	
	Multiplying by $\expp^{\frac{3}{2}\lambda_1^2t}$ and integrating over the interval $[t_m, t_{m+1}]$ gives
	\begin{equation}\label{eq_Jm_decay}
		J_m(v^{N, \tau}(t_{m+1}))\le \expp^{-\lambda_1^2\tau}J_m(v^{N, \tau}(t_{m}))+C\int_{t_{m}}^{t_{m+1}}(\mathcal{R}(s)+\|(I-\mathcal{P})u_0\|^4)\expp^{-\lambda_1^2(t_{m+1}-s)} \dif s.
	\end{equation}
	By the definition \eqref{eq_G} of $G_m$ and the condition $\vartheta < \frac{\lambda_1^2}{4}$, we obtain the following estimate at the grid points:
	\begin{align*}
		J_{m+1}(v^{N, \tau}(t_{m+1}))&=
		J_{m}(v^{N, \tau}(t_{m+1}))+
		(G_{m+1}-G_{m})\Big(\frac{a_0}{4}\|v^{N, \tau}(t_{m+1})\|_{L^4}^4
		+\frac{a_1}{2}\|v^{N, \tau}(t_{m+1})\|^2
		+\frac{a_1^2}{4a_0}|\mathcal{D}|\Big)
		\\
		&\le \expp^{\vartheta \tau}J_{m}(v^{N, \tau}(t_{m+1})). 
	\end{align*}
	Combining this with the decay \eqref{eq_Jm_decay} within each interval $[t_m, t_{m+1})$ for $m\in\mathbb{N}_0$, we obtain
	\begin{equation}\label{eq_Jm_iter}
		\tilde{J}(t)\le\expp^{-(\lambda_1^2-\vartheta)t}J_0(u^N_0)+C\expp^{\vartheta\tau}\int_0^t\expp^{-(\lambda_1^2-\vartheta)(t-s)}(\mathcal{R}(s)+\|(I-\mathcal{P})u_0\|^4)\dif s,\quad t\ge0.
	\end{equation}
	Finally, taking the $L^p(\Omega)$-norm on both sides and combining this with the established moment bounds \eqref{eq_priori_full_discrete_estimate}, \eqref{eq_r_bound} and \eqref{eq_r_bound2} immediately yields the desired conclusion. 
\end{proof}

By Lemmas~\ref{lem_r_regularity} and \ref{lem_Jm}, the fully discrete scheme $u^{N, \tau}(t)$ satisfies the following uniform-in-time moment bounds. 
Since the proof follows by \eqref{eq_priori_full_discrete_estimate} and repeating the arguments of Theorem~\ref{thm_u_H^beta_Galerkin} for $d=1$ and $d=2, 3$ in the mild formulation, we omit the details here. 
\begin{thmm}\label{thm_u^Ntau_Hbeta}
	Let $p\ge 2$, and let $u_0$ be $\mathcal{F}_{0}$-measurable with $u_0\in L^q(\Omega; H^{\beta})$, $\beta \in (\frac{d}{2}, 2]$, for $q$ large enough. If $\sigma/ K\le \frac{1}{8}$, $K\ge 3$ and $\vartheta\in (0, \frac{\lambda_1^2}{4})$, then there is $C>0$ independent of $N$ and $\tau$ such that
	\begin{equation}\label{eq_u^Ntau_Hbeta}
		\sup_{t\ge 0}\|u^{N, \tau}(t)\|_{L^p(\Omega; H^{\beta})}+\sup_{t\ge 0}\|u^{N, \tau}(t)\|_{L^p(\Omega; L^{\infty})}\le C.
	\end{equation}
\end{thmm}

The following increment bounds are proved in the Appendix.
\begin{lemm}\label{lem_rN_Hgamma}
	Let $p\ge 2$, and let $u_0$ be $\mathcal{F}_{0}$-measurable with $u_0\in L^q(\Omega; H^{\beta})$, $\beta \in (\frac{d}{2}, 2]$, for $q$ large enough. If $\sigma/ K\le \frac{1}{8}$, $K\ge 3$ and $\vartheta\in (0, \frac{\lambda_1^2}{4})$, then there is $C>0$ independent of $N$ and $\tau$ such that for $\gamma\in[0, \beta]$
	\begin{align}
		\sup_{t\ge 0}\|v^{N, \tau}(t)-v^{N,\tau}(\kappa(t))\|_{L^p(\Omega; H^{\gamma})}&\le C\tau^{\frac{\beta-\gamma}{4}},\label{eq_v-v_Hgamma}
		\\
		\sup_{m\in\mathbb{N}_0}\sup_{t\in[t_m, t_{m+1})}\|u^{N, \tau}(t)-u^N_m\|_{L^p(\Omega; H^{\gamma})}&\le C\tau^{\frac{\beta-\gamma}{4}}.\label{eq_u-u_Hgamma}
	\end{align}
\end{lemm}

\subsection{Kolmogorov equation and long-time weak error analysis}\label{subsec_weak}
In this section, we analyze the weak error of the fully discrete solution using the Kolmogorov equation for the Galerkin approximation and regularity estimates for its solution, following the approaches in \cite{DebusschePrintems2009, CuiHongSun2021, BrehierCuiWang2026, Brehier2022iv, NauroisJentzenWelti2021}. 
For $\Phi\in \mathcal{C}_b^2(H)$, we define
\[
U^N(t,x):=\EE\big[\Phi(u^N(t))\big], \quad u^N(0)=x\in H_N, \ t\ge 0, 
\]
which satisfies the Kolmogorov equation
\begin{equation}\label{eq_Kolmogorov_UN}
	\left\{
	\begin{aligned}
		\frac{\partial}{\partial t}U^N(t,x)
		&=DU^N(t,x)\bigl(-A_N^2x-A_N\mathcal{P}_NF(x)\bigr)
		+\frac{1}{2}\tr \Big[\mathcal{P}_NQ^{\frac{1}{2}}(\mathcal{P}_NQ^{\frac{1}{2}})^{\ast}
		D^2U^N(t,x)\Big],
		\\
		U^N(0,x)&=\Phi(x).
	\end{aligned}
	\right.
\end{equation}
The next lemma gives smoothing and decay estimates for $DU^N$ and $D^2U^N$. 
\begin{lemm}\label{lem_U}
	Let Assumption~\ref{assu_dissipative} hold, $\alpha\in\mathbb R$, $\Phi\in \mathcal{C}_b^2(H)$, $\rho\in[0, 2)$ and $\rho_1, \rho_2\in[0, 2)$ with $\rho_1+\rho_2<2$. There are constants $\tilde{q}\ge 2$ and $C>0$, independent of $N$, $t$ and $\alpha$, such that for all $t>0$, $x\in  H_N\cap\mathcal H_\alpha$ and $h, h_1, h_2\in \mathcal{P}(H_N)$
	\begin{align}
		|DU^N(t, x)h|&\le
		C
		(1+\|x\|_{H^{\beta}}^{\tilde{q}})
		(1+t^{-\frac{\rho}{2}})\expp^{-\frac{\lambda_1^2}{4}t}
		\|A^{-\rho}h\|_{\dot{H}},\label{eq_DU}
		\\
		|D^2U^N(t, x)(h_1, h_2)|
		&\le C(1+\|x\|_{H^{\beta}}^{\tilde{q}})
		(1+t^{-\frac{\rho_1+\rho_2}{2}})\expp^{-\frac{\lambda_1^2}{8}t}
		\|A^{-\rho_1}h_1\|_{\dot{H}}\|A^{-\rho_2}h_2\|_{\dot{H}}.\label{eq_D2U}
	\end{align}
\end{lemm}
\begin{proof}
	Fix $t>0$ and write
	\begin{align*}
		DU^N(t,x)h
		&=\EE\big[D\Phi(u^N(t))\,\eta^h(t,x)\big],
		\\
		D^2U^N(t,x)(h_1,h_2)
		&=\EE\big[D\Phi(u^N(t))\,\eta^{h_1,h_2}(t,x)\big]
		+\EE\big[D^2\Phi(u^N(t))
		\bigl(\eta^{h_1}(t,x),\eta^{h_2}(t,x)\bigr)\big],
	\end{align*}
	where $\eta^h$ and $\eta^{h_1,h_2}$ are the first and second variation processes. 
	For $h\in\mathcal{P}(H_N)$ and $t\ge s\ge0$, 
	let $K_N(t, s)h$ be the solution of
	\begin{equation}\label{eq_K_N(t, s)}
		\frac{\partial}{\partial t}K_N(t, s)h=-A_N^2K_N(t, s)h-A_N\mathcal P_NDF(u^N(t))K_N(t, s)h, \quad
		K_N(s, s)h=h,
	\end{equation}
	so that $\eta^h(t,x)=K_N(t,0)h$, and let $\tilde{K}_N(t, s):=K_N(t, s)-S_N(t-s)$, which solves
	\begin{equation}\label{eq_tilde_K}
		\frac{\partial}{\partial t}\tilde{K}_N(t, s)h=-A_N^2\tilde{K}_N(t, s)h-A_N\mathcal P_NDF(u^N(t))\big(\tilde{K}_N(t, s)h+S_N(t-s)h\big),
		\quad
		\tilde{K}_N(s, s)h=0.
	\end{equation}
	Using the two operators introduced above, the regularity of $\eta^{h}$ and $\eta^{h_1, h_2}$ can be directly characterized; for their relevant properties and applications, we refer the reader to \cite{DebusschePrintems2009, CuiHongSun2021, BrehierCuiWang2026}. 
	
	For $h\in\mathcal{P}(H_N)$, both $K_N(t, s)h$ and $\tilde{K}_N(t, s)h$ have zero mean. 
	Taking the $H$-inner product with $A^{-1}\tilde{K}_N(t, s)h$ on both sides of \eqref{eq_tilde_K}, by Young's inequality and  Assumption~\ref{assu_dissipative}, we obtain
	\begin{align*}
		\frac{1}{2}\frac{\dif }{\dif t}\|\tilde{K}_N(t, s)h\|_{\dot{H}^{-1}}^2
		&\le
		-\frac{3}{8}\lambda_1^2\|A^{-\frac{1}{2}}\tilde{K}_N(t, s)h\|_{\dot{H}}^2
		-((\frac{5}{8}-\delta)\lambda_1+a_1)\|\tilde{K}_N(t, s)h\|_{\dot{H}}^2
		\\
		&\quad -\frac{3a_0}{2}\|u^N(t)\tilde{K}_N(t, s)h\|^2+C_{\delta}(\|u^N(t)\|_{L^{\infty}}^4+1)
		\|S_N(t-s)h\|_{\dot{H}}^2
		\\
		&\le
		-\frac{3}{8}\lambda_1^2\|A^{-\frac{1}{2}}\tilde{K}_N(t, s)h\|_{\dot{H}}^2
		-\frac{3a_0}{2}\|u^N(t)\tilde{K}_N(t, s)h\|^2
		\\
		&\quad +C(\|u^N(t)\|_{L^{\infty}}^4+1)
		\|S_N(t-s)h\|_{\dot{H}}^2.
	\end{align*}
	For $\rho\in[0, 1)$, multiplying by $\expp^{\frac{3}{4}\lambda_1^2t}$, integrating over $[s, t]$ and using the estimate \eqref{eq_AS}, we have
	\begin{align*}
		&\|\tilde{K}_N(t, s)h\|_{\dot{H}^{-1}}^2
		+3a_0\int_s^t\expp^{-\frac{3}{4}\lambda_1^2(t-r)}\|u^N(r)\tilde{K}_N(r, s)h\|^2\dif r
		\\
		&\quad \le C\int_s^t\expp^{-\frac{3}{4}\lambda_1^2(t-r)}(\|u^N(r)\|_{L^{\infty}}^4+1)\|S_N(r-s)h\|_{\dot{H}}^2\dif r
		\\
		&\quad \le C\Big[\int_s^t(r-s)^{-\rho}\expp^{-\frac{\lambda_1^2}{8}(t-r)}\expp^{-\frac{3\lambda_1^2}{8}(r-s)}(\|u^N(r)\|_{L^{\infty}}^4+1)\dif r\Big]
		\expp^{-\frac{5}{8}\lambda_1^2(t-s)}\|A^{-\rho}h\|_{\dot{H}}^2 .
	\end{align*}
	Define 
	\[
	\Lambda_{\tilde{\beta}}(t):=\Big[\expp^{-\frac{\lambda_1^2}{16}t}\Big(\sup_{r\in[0, t]}\expp^{\frac{\lambda_1^2}{16}r}\|u^N(r)\|_{H^{\tilde{\beta}}}^4\Big)+1\Big]^\frac{1}{2}, \quad \tilde{\beta}\in(\frac{d}{2}, \beta).
	\]
	For $r\le t$, we have $\|u^N(r)\|_{L^\infty}^4\le C\|u^N(r)\|_{H^{\tilde\beta}}^4\le C\expp^{\frac{\lambda_1^2}{16}(t-r)}\Lambda_{\tilde\beta}(t)^2$. This yields
	\begin{equation}\label{eq_intK}
		\|\tilde{K}_N(t, s)h\|_{\dot{H}^{-1}}^2+\int_s^t\expp^{-\frac{3}{4}\lambda_1^2(t-r)}\|u^N(r)\tilde{K}_N(r, s)h\|^2\dif r
		\le C(\Lambda_{\tilde{\beta}}(t))^2\expp^{-\frac{5}{8}\lambda_1^2(t-s)}\|A^{-\rho}h\|_{\dot{H}}^2.
	\end{equation}
	By \eqref{eq_eue_bound} with $\eta=\frac{\lambda_1^2}{16}$ and $\ell=4$, for $p\ge 1$,
	\begin{equation}\label{eq_ELambda}
		\sup_{t\ge 0}\EE[|\Lambda_{\tilde{\beta}}(t)|^p]\le C(1+\|x\|_{H^{\beta}}^{72p}).
	\end{equation}
	
	Next, the inner product of \eqref{eq_tilde_K} with $\tilde{K}_N(t, s)h$, Young's inequality and \eqref{eq_dotH_Pinifity} give
	\begin{align*}
		\frac{1}{2}\frac{\dif }{\dif t}\|\tilde{K}_N(t, s)h\|_{\dot{H}}^2
		&\le -(1-\varepsilon)\|A\tilde{K}_N(t, s)h\|_{\dot{H}}^2
		-a_1\|A^{\frac{1}{2}}\tilde{K}_N(t, s)h\|_{\dot{H}}^2
		\\
		&\quad + C_{\varepsilon}\|(u^N(t))^2\tilde{K}_N(t, s)h\|^2
		+C_{\varepsilon}\|\mathcal{P}(((u^N(t))^2+1)S_N(t-s)h)\|_{\dot{H}}^2
		\\
		&\le -\frac{\lambda_1^2}{2}\|\tilde{K}_N(t, s)h\|_{\dot{H}}^2
		-\Big(\frac{\lambda_1}{2}-\delta+a_1\Big)\|A^{\frac{1}{2}}\tilde{K}_N(t, s)h\|_{\dot{H}}^2
		\\
		&\quad +C_{\delta}(\|u^N(t)\|_{L^{\infty}}^4+1)\big(\|u^N(t)\tilde{K}_N(t, s)h\|^2+\|S_N(t-s)h\|_{\dot{H}}^2\big).
	\end{align*}
	Multiplying by $\expp^{\lambda_1^2t}$, integrating over $[s, t]$, using \eqref{eq_AS}, \eqref{eq_intK}, and Assumption~\ref{assu_dissipative}, we obtain
	\begin{align*}
		\|\tilde{K}_N(t, s)h\|_{\dot{H}}^2
		&\le C\int_s^t\expp^{-\lambda_1^2(t-r)}(\|u^N(r)\|_{L^{\infty}}^4+1)\Big(\|u^N(r)\tilde{K}_N(r, s)h\|^2+\|S_N(r-s)h\|_{\dot{H}}^2\Big) \dif r
		\\
		&\le C(\Lambda_{\tilde{\beta}}(t))^2
		\Big[\int_s^t\expp^{-\frac{3}{4}\lambda_1^2(t-r)}\|u^N(r)\tilde{K}_N(r, s)h\|^2\dif r
		\\
		&\quad+
		\Big(\int_s^t(r-s)^{-\rho}\expp^{-\frac{3}{8}\lambda_1^2(r-s)}\dif r\Big)
		\expp^{-\frac{5}{8}\lambda_1^2(t-s)}\|A^{-\rho}h\|_{\dot{H}}^2\Big]
		\\
		&\le C
		(\Lambda_{\tilde{\beta}}(t))^4\expp^{-\frac{5}{8}\lambda_1^2(t-s)}\|A^{-\rho}h\|_{\dot{H}}^2.
	\end{align*}
	Hence, for $\rho \in [0, 1)$ and $t>s\ge0$, combining the definition of $\tilde{K}_N(t, s)$ with \eqref{eq_AS}, we have
	\begin{equation}\label{eq_K1}
		\|K_N(t, s)h\|_{\dot{H}}
		\le C\expp^{-\frac{5}{16}\lambda_1^2(t-s)}\big((\Lambda_{\tilde{\beta}}(t))^2+(t-s)^{-\frac{\rho}{2}}\big)
		\|A^{-\rho}h\|_{\dot{H}}.
	\end{equation}
	To treat the case $\rho\in[1, 2)$, 
	choose $\delta\in(0, \min\{4-2\rho, \frac{d}{2}\})$. 
	By the variation of constants formula 
	\[
		\tilde K_N(t,s)h=-\int_s^tK_N(t,r)A_N\mathcal P_NDF(u^N(r))S_N(r-s)h\dif r,
	\] 
	we use \eqref{eq_K1} with $\rho=1-\frac{\delta}{2}$ and \eqref{eq_Auv} with $\gamma=\delta$, and obtain
	\begin{align*}
		\|\tilde{K}_N(t, s)h\|_{\dot{H}}
		&\le C\int_s^t\big((\Lambda_{\tilde{\beta}}(t))^2+(t-r)^{-\frac{1}{2}+\frac{\delta}{4}}\big)
		\expp^{-\frac{5}{16}\lambda_1^2(t-r)}\|A^{\frac{\delta}{2}}\mathcal P(DF(u^N(r))S_N(r-s)h)\|_{\dot{H}}\dif r
		\\
		&\le C\int_s^t\big((\Lambda_{\tilde{\beta}}(t))^2+(t-r)^{-\frac{1}{2}+\frac{\delta}{4}}\big)
		\expp^{-\frac{5}{16}\lambda_1^2(t-r)}(\|u^N(r)\|_{H^{\tilde{\beta}}}^2+1)
		\|A^{\frac{\delta}{2}}S_N(r-s)h\|_{\dot{H}}\dif r
		\\
		&\le C\expp^{-\frac{\lambda_1^2}{4}(t-s)}
		\big((\Lambda_{\tilde{\beta}}(t))^3+1\big)\big(1+(t-s)^{-\frac{\rho}{2}}\big)
		\|A^{-\rho}h\|_{\dot{H}}.
	\end{align*}
	Together with \eqref{eq_AS} this gives, for $\rho\in[0, 2)$,
	\begin{equation}\label{eq_K2}
		\|K_N(t, s)h\|
		\le C\expp^{-\frac{\lambda_1^2}{4}(t-s)}
		\big((\Lambda_{\tilde{\beta}}(t))^3+1\big)
		\big(1+(t-s)^{-\frac{\rho}{2}}\big)
		\|A^{-\rho}h\|_{\dot{H}},
	\end{equation}
	and in particular
	\[
	\|\eta^h(t, x)\|\le C\expp^{-\frac{\lambda_1^2}{4}t}\big((\Lambda_{\tilde{\beta}}(t))^3+1\big)\big(1+t^{-\frac{\rho}{2}}\big)\|A^{-\rho}h\|_{\dot{H}} .
	\]
	
	For the second variation,
	\[
	\eta^{h_1, h_2}(t, x)=-\int_0^tK_N(t,r)A_N\mathcal P_ND^2F(u^N(r))\big(\eta^{h_1}(r,x),\eta^{h_2}(r,x)\big)\dif r\in\dot H .
	\]
	For $\rho_1, \rho_2\in[0, 2)$ and $\rho_1+\rho_2<2$, apply  \eqref{eq_K2} with $\rho=\frac{15}{8}$ and use the embedding $L^1\hookrightarrow H^{-\frac{7}{4}}$. 
	Since at least one of $\rho_1, \rho_2$ is less than $1$, we apply \eqref{eq_K1} in that direction and \eqref{eq_K2} in the other. 
	This gives
	\begin{align*}
		&\|\eta^{h_1, h_2}(t, x)\|_{\dot{H}}
		\\
		&\,\le C\int_0^t\big((\Lambda_{\tilde{\beta}}(t))^3+1\big)\big(1+(t-r)^{-\frac{15}{16}}\big)\expp^{-\frac{\lambda_1^2}{4}(t-r)}(\|u^N(r)\|_{L^{\infty}}+1)\|\eta^{h_1}(r, x)\|\|\eta^{h_2}(r, x)\| \dif r
		\\
		&\,\le C\big((\Lambda_{\tilde{\beta}}(t))^{4}+1\big) \expp^{-\frac{\lambda_1^2}{8}t}
		\|A^{-\rho_1}h_1\|_{\dot{H}} \|A^{-\rho_2}h_2\|_{\dot{H}}
		\\
		&\,\quad \times\int_0^t		\expp^{-\frac{\lambda_1^2}{16}t-\frac{3\lambda_1^2}{8}r} \big(1+(t-r)^{-\frac{15}{16}}\big)\big(1+r^{-\frac{\rho_1+\rho_2}{2}}\big)\big((\Lambda_{\tilde{\beta}}(r))^6+1\big) \dif r.
	\end{align*}
	Using these bounds, the boundedness of $D\Phi$ and $D^2\Phi$, H\"older's inequality and \eqref{eq_ELambda}, we obtain \eqref{eq_DU} and \eqref{eq_D2U}.
\end{proof}

We next give a product estimate in negative Sobolev spaces.
\begin{lemm}\label{lem_uv_H-gamma}
	Let $\gamma\in(\frac{d}{2}, 2)\backslash\{\frac{3}{2}\}$ and $\xi\in(0, \gamma]$. 
	There is a constant  $C>0$ such that for $\phi\in H^{\gamma}$ and $\psi\in \dot{H}^{-\xi}$
	\begin{equation}\label{eq_uv-H-gamma}
		\|\mathcal{P}(\phi\psi)\|_{\dot{H}^{-\gamma}}\le C\|\phi\|_{H^{\gamma}}\|\psi\|_{\dot{H}^{-\xi}}. 
	\end{equation}
\end{lemm}
\begin{proof}
	For $\gamma\in(\frac{d}{2}, 2)\backslash\{\frac{3}{2}\}$ and $\xi\in(0, \gamma]$, using H\"older's inequality, the algebra property of $H^{\gamma}$ and the Sobolev embedding $H^{\gamma}\hookrightarrow L^{\infty}$, we derive
	\begin{align*}
		\|\mathcal{P}(\phi\psi)\|_{\dot{H}^{-\gamma}}
		=\sup_{\|h\|_{\dot{H}^{\gamma}}=1}|\langle \mathcal{P}(\phi\psi), h\rangle|
		\le \|\psi\|_{\dot{H}^{-\xi}}\sup_{\|h\|_{\dot{H}}=1}\|A^{\frac{\xi}{2}}(\phi A^{-\frac{\gamma}{2}}h)\|
		\le C\|\psi\|_{\dot{H}^{-\xi}}\|\phi\|_{H^{\gamma}}.
	\end{align*}
\end{proof}
The long-time weak convergence theorem for the fully discrete scheme is stated as follows:
\begin{thmm}\label{thm_weak}
	Let Assumption~\ref{assu_dissipative} hold and let $u_0$ be $\mathcal{F}_{0}$-measurable with $u_0\in L^q(\Omega; H^{\beta})$, $\beta \in (\frac{d}{2}, 2]$, for $q$ large enough. 
	Let $\sigma/K\le \frac{1}{8}$, $\sigma>\frac{\beta}{2}$, $K\ge 3$, $\vartheta\in(0, \frac{\lambda_1^2}{4})$ and $\Phi\in \mathcal{C}_b^2(H)$. 
	For a sufficiently small constant $\varepsilon>0$, there is $C>0$, independent of $N$, $M$ and $\tau$, such that
	\begin{equation}\label{eq_weak}
		\Big|\EE [\Phi(u^{N}_M)]  -\EE[\Phi(u(M\tau))]\Big|\le C\Big(\big(1+(M\tau)^{-\frac{\beta}{4}}\big)\lambda_{N+1}^{-\beta+\varepsilon}+\tau^{\frac{\beta-\varepsilon}{2}}\Big),\quad M\in\mathbb{N}.
	\end{equation}
\end{thmm}
\begin{proof}%[Proof of Theorem~\ref{thm_weak}]
	For $M\in\mathbb{N}$, let $T:=M\tau$. 
	Splitting the weak error bound by the triangle inequality yields
	\[
	\big|\EE[\Phi(u(T))]-\EE[\Phi(u^N_M)]\big|
	\le \big|\EE[\Phi(u(T))-\Phi(u^N(T))]\big|
	+\big|\EE[\Phi(u^N(T))-\Phi(u^N_M)]\big|=:\mathcal{E}_1+\mathcal{E}_2.
	\]
	Fix $\bar{N}>N\in\mathbb{N}$. 
	For the spatial part $\mathcal{E}_1$, by the strong convergence  \eqref{eq_strong}, 
	it is sufficient to estimate $|\EE[\Phi(u^{\bar{N}}(T))]-\EE[\Phi(u^N(T))]|$ by the dominated convergence theorem. 
	By It\^o's formula for $U^{\bar{N}}(T-t, u^N(t))$, we decompose it as follows:
	\begin{align*}
		&\EE[\Phi(u^{N}(T))-\Phi(u^{\bar{N}}(T))]
		\\
		&\,=\EE[U^{\bar{N}}(0, u^N(T))-U^{\bar{N}}(T, u^{\bar{N}}(0))]
		\\
		&\,=\EE[U^{\bar{N}}(T, u^N_0)]-\EE[U^{\bar{N}}(T, u^{\bar{N}}_0)]
		\\
		&\,\quad +\int_0^T \EE[DU^{\bar{N}}(T-t, u^N(t))A(\mathcal{P}_{\bar{N}}-\mathcal{P}_N)F(u^N(t))]\dif t
		\\
		&\,\quad +\frac{1}{2}\EE\Big[\int_0^T\sum_{k\ge 0}D^2U^{\bar{N}}(T-t, u^N(t))((\mathcal{P}_N-\mathcal{P}_{\bar{N}})Q^{\frac{1}{2}}e_k, (\mathcal{P}_N+\mathcal{P}_{\bar{N}})Q^{\frac{1}{2}}e_k)\dif t\Big] 
		\\
		&\,=: \mathcal{E}_{11}+\mathcal{E}_{12}+\mathcal{E}_{13}.
	\end{align*}
	By the estimates \eqref{eq_DU} with $\rho=\frac{\beta}{2}$ and \eqref{eq_projection2} with $\gamma=\beta$, we obtain 
	\begin{align*}
		|\mathcal{E}_{11}|&\le C(1+\|u_0\|_{L^{2\tilde{q}}(\Omega; H^{\beta})}^{\tilde{q}})(1+T^{-\frac{\beta}{4}})\expp^{-\frac{\lambda_1^2}{4}T}\|A^{-\frac{\beta}{2}}(\mathcal{P}_N-\mathcal{P}_{\bar{N}})u_0\|_{L^2(\Omega; \dot{H})}
		\\
		&\le C(1+\|u_0\|_{L^{2\tilde{q}}(\Omega; H^{\beta})}
		^{2\tilde{q}+1})(1+T^{-\frac{\beta}{4}})\expp^{-\frac{\lambda_1^2}{4}T}\lambda_{N+1}^{-\beta}.
	\end{align*}
	By the estimate \eqref{eq_DU} with $\rho=1+\frac{\beta-\varepsilon}{2}$, \eqref{eq_F}, the algebra property of $H^{\beta-\varepsilon}$ \eqref{eq_algebra} and the estimate \eqref{eq_projection2} with $\gamma=\beta-\varepsilon$, we obtain
	\begin{align*}
		|\mathcal{E}_{12}|&\le C\int_0^T(1+(T-t)^{-\frac{1}{2}-\frac{\beta}{4}+\frac{\varepsilon}{4}})
		\expp^{-\frac{\lambda_1^2}{4}(T-t)}\EE \Big[\Big(1+\|u^N(t)\|_{H^{\beta}}^{\tilde{q}}\Big)\|A^{-\frac{\beta-\varepsilon}{2}}(\mathcal{P}_N-\mathcal{P}_{\bar{N}})F(u^N(t))\|\Big]\dif t
		\\
		&\le C\lambda_{N+1}^{-\beta+\varepsilon}\int_0^T (1+(T-t)^{-\frac{1}{2}-\frac{\beta}{4}+\frac{\varepsilon}{4}})
		\expp^{-\frac{\lambda_1^2}{4}(T-t)}(1+\|u^N(t)\|_{L^{\tilde{q}+3}(\Omega; H^{\beta})}^{\tilde{q}+3}) \dif t
		\\
		&\le C\lambda_{N+1}^{-\beta+\varepsilon}.
	\end{align*}
	By the estimate \eqref{eq_D2U} with $\rho_1=\frac{2+\beta}{2}-\varepsilon$ and $\rho_2=\frac{2-\beta}{2}$, and the estimate \eqref{eq_projection2} with $\gamma=\beta-\varepsilon$, we obtain
	\begin{align*}
		|\mathcal{E}_{13}|&\le C\int_0^T\big(1+(T-t)^{-1+\frac{\varepsilon}{2}}\big)\expp^{-\frac{\lambda_1^2}{8}(T-t)}(1+\|u^N(t)\|_{L^{\tilde{q}}(\Omega; H^{\beta})}^{\tilde{q}})\dif t
		\\
		&\quad \times \sum_{k\ge 0}\|A^{-\frac{2+\beta}{2}+\varepsilon}(\mathcal{P}_N-\mathcal{P}_{\bar{N}})Q^{\frac{1}{2}}e_k\|\|A^{-\frac{2-\beta}{2}}(\mathcal{P}_{\bar{N}}+\mathcal{P}_N)Q^{\frac{1}{2}}e_k\|
		\\
		&\le C\lambda_{N+1}^{-\beta+\varepsilon}\|A^{\frac{\beta-2}{2}}Q^{\frac{1}{2}}\|_{\mathcal{L}_2(H)}^2
		\\
		&\le C\lambda_{N+1}^{-\beta+\varepsilon}.
	\end{align*}
	All time kernels are integrable on $(0, \infty)$. 
	Letting $\bar{N}\to \infty$ proves the bound of $\mathcal{E}_1$. 
	
	For $\mathcal{E}_2$, applying It\^o's formula to the process
	$U^N(T-t, u^{N, \tau}(t))$ for $t\in[t_m, t_{m+1})$, $m\le M-1$, 
	we have 
	\begin{align*}
		&\EE[\Phi(u^N_M)-\Phi(u^N(T))]
		\\
		&\,=\EE[U^N(0,u^N_M)-U^N(T, u^N_0)]
		\\
		&\,
		=\sum_{m=0}^{M-1}
		\EE\Big[
		\int_{t_m}^{t_{m+1}}
		DU^N(T-t, u^{N, \tau}(t))
		\Big(A_N\mathcal{P}_NF\big(u^{N, \tau}(t)\big)-A_N\mathcal{P}_NF(u^N_m)\Big) \dif t
		\Big]
		\\
		&\,\quad +\sum_{m=0}^{M-1}
		\EE\Big[
		\int_{t_m}^{t_{m+1}}
		DU^N(T-t, u^{N, \tau}(t))
		\Big((1-G_m)A_N\mathcal{P}_NF(u^N_m)\Big) \dif t
		\Big]
		\\
		&\,=:\mathcal{E}_{21}+\mathcal{E}_{22}.
	\end{align*}
	Fix $m$ and decompose the contribution to $\mathcal{E}_{21}$ by Taylor expansion over $[t_m, t_{m+1}]$ into five terms:
	\begin{align*}
		&\EE \Big[\int_{t_m}^{t_{m+1}}DU^N(T-t, u^{N , \tau}(t))A_N\mathcal{P}_N\big(F(u^{N, \tau}(t))-F(u^N_m)\big)\dif t\Big]
		\\
		&\,=\int_{t_m}^{t_{m+1}}\EE\big[DU^N(T-t, u^N_m)A_N\mathcal{P}_NDF(u^N_m)\big(S(t-t_m)-I\big)u^N_m\big]\dif t
		\\
		&\,\quad-\int_{t_m}^{t_{m+1}}\EE\big[DU^N(T-t, u^N_m)A_N\mathcal{P}_NDF(u^N_m)\int_{t_m}^tS_N(t-s)G_mA_N\mathcal{P}_NF(u^N_m)\dif s\big]\dif t
		\\
		&\,\quad+\int_{t_m}^{t_{m+1}}\EE\big[DU^N(T-t, u^N_m)A_N\mathcal{P}_NDF(u^N_m)\int_{t_m}^tS_N(t-s)\mathcal{P}_N\dif W(s)\big]\dif t
		\\
		&\,\quad +\int_{t_m}^{t_{m+1}}\EE\Big[\big(DU^N(T-t,u^{N, \tau}(t))-DU^N(T-t, u^N_m)\big)A_N\mathcal{P}_NDF(u^N_m)(u^{N, \tau}(t)-u^N_m)\Big]\dif t
		\\
		&\, \quad +\int_{t_m}^{t_{m+1}}\EE\Big[DU^N(T-t, u^{N, \tau}(t))
		\\
		&\,\quad\quad \times \int_0^1(1-\theta)A_N\mathcal{P}_ND^2
		F\big(\theta u^{N, \tau}(t)+(1-\theta)u^N_m\big)(u^{N, \tau}(t)-u^N_m, u^{N, \tau}(t)-u^N_m)\dif \theta\Big]\dif t
		\\
		&\, =:\mathcal{E}_{211}-\mathcal{E}_{212}+\mathcal{E}_{213}+\mathcal{E}_{214}+\mathcal{E}_{215}.
	\end{align*}
	For $\mathcal{E}_{211}$, using the regularity estimate \eqref{eq_DU} of $DU^N(T-t, u^N_m)$ with $\rho=1+\frac{\beta-\varepsilon}{2}$, the inequality \eqref{eq_uv-H-gamma}, \eqref{eq_ASS} and the moment bound of $u^N_m$, we obtain 
	\begin{align*}
		|\mathcal{E}_{211}|&\le C\int_{t_m}^{t_{m+1}}(1+(T-t)^{-\frac{1}{2}-\frac{\beta-\varepsilon}{4}})\expp^{-\frac{\lambda_1^2}{4}(T-t)}
		\\
		&\quad \times\EE\Big[(1+\|u^N_m\|_{H^{\beta}}^{\tilde{q}})\big\|A^{-\frac{\beta-\varepsilon}{2}}\mathcal{P}DF(u^N_m)\big(S(t-t_m)-I\big)u^N_m\big\|\Big]\dif t
		\\
		&\le
		C\int_{t_m}^{t_{m+1}}(1+(T-t)^{-\frac{1}{2}-\frac{\beta-\varepsilon}{4}})\expp^{-\frac{\lambda_1^2}{4}(T-t)}\EE\Big[(1+\|u^N_m\|_{H^{\beta}}^{\tilde{q}+2})\big\|A^{-\frac{\beta-\varepsilon}{2}}\big(S(t-t_m)-I\big)u^N_m\big\|\Big] \dif t
		\\
		&\le C\tau^{\frac{\beta-\varepsilon}{2}}(1+\|u^N_m\|_{L^{\tilde{q}+3}(\Omega; H^{\beta})}^{\tilde{q}+3})\int_{t_m}^{t_{m+1}}(1+(T-t)^{-\frac{1}{2}-\frac{\beta-\varepsilon}{4}})\expp^{-\frac{\lambda_1^2}{4}(T-t)}\dif t.
	\end{align*}
	For $\mathcal{E}_{212}$, using the regularity estimate \eqref{eq_DU} of $DU^N(T-t, u^N_m)$ with $\rho=1+\frac{\beta-\varepsilon}{2}$, the inequality \eqref{eq_uv-H-gamma}, and \eqref{eq_AS}, we have 
	\begin{align*}
		|\mathcal{E}_{212}|
		&\le 
		C\int_{t_m}^{t_{m+1}}(1+(T-t)^{-\frac{1}{2}-\frac{\beta-\varepsilon}{4}})\expp^{-\frac{\lambda_1^2}{4}(T-t)}
		\\
		&\quad \times 	\EE\Big[(1+\|u^N_m\|_{H^{\beta}}^{\tilde{q}})\big\|A^{-\frac{\beta-\varepsilon}{2}}\mathcal{P}DF(u^N_m)\int_{t_m}^tS_N(t-s)G_mA_N\mathcal{P}_NF(u^N_m)\dif s\big\|\Big]\dif t
		\\
		&\le 
		C\int_{t_m}^{t_{m+1}}
		(1+(T-t)^{-\frac{1}{2}-\frac{\beta-\varepsilon}{4}})\expp^{-\frac{\lambda_1^2}{4}(T-t)}
		\\
		&\quad \times \EE\Big[(1+\|u^N_m\|_{H^{\beta}}^{\tilde{q}+2})\big\|A^{-\frac{\beta-\varepsilon}{2}}\mathcal{P}\int_{t_m}^tS_N(t-s)A_NF(u^N_m)\dif s\big\|\Big]\dif t
		\\
		&\le C\tau^{\frac{1}{2}+\frac{\beta-\varepsilon}{4}}(1+\|u^N_m\|_{L^{\tilde{q}+5}(\Omega; H^{\beta})}^{\tilde{q}+5})\int_{t_m}^{t_{m+1}}
		(1+(T-t)^{-\frac{1}{2}-\frac{\beta-\varepsilon}{4}})\expp^{-\frac{\lambda_1^2}{4}(T-t)}\dif t.
	\end{align*}
	Since $DU^N(T-t, u^N_m)A_N\mathcal{P}_NDF(u^N_m)$ is $\mathcal{F}_{t_m}$-measurable, the term $\mathcal{E}_{213}$ vanishes upon taking the expectation. 
	For the term $\mathcal{E}_{214}$, using the mean value theorem, the regularity estimate \eqref{eq_D2U} between $DU^N(T-t, u^N_m)$ and $DU^N(T-t, u^{N, \tau}(t))$ with $\rho_1=0$ and $\rho_2=1$,  the estimate \eqref{eq_u-u_Hgamma} with $\gamma=0$, \eqref{eq_DF} and the moment bound of $u^N_m$ and $u^{N, \tau}(t)$, we obtain
	\begin{align*}
		|\mathcal{E}_{214}|
		&\le C\int_{t_m}^{t_{m+1}}(1+(T-t)^{-\frac{1}{2}})\expp^{-\frac{\lambda_1^2}{8}(T-t)}
		\EE \Big[(1+\|u^{N, \tau}(t)\|_{H^{\beta}}^{\tilde{q}}+\|u^N_m\|_{H^{\beta}}^{\tilde{q}})
		\\
		&\quad \times\|u^{N, \tau}(t)-u^N_m\|\big\|DF(u^N_m)(u^{N, \tau}(t)-u^N_m)\big\|\Big]\dif t
		\\
		&\le C\int_{t_m}^{t_{m+1}}(1+(T-t)^{-\frac{1}{2}})\expp^{-\frac{\lambda_1^2}{8}(T-t)}\|u^{N, \tau}(t)-u^N_m\|_{L^{4}(\Omega;H)}^2\dif t
		\\
		&\le C\tau^{\frac{\beta}{2}}\int_{t_m}^{t_{m+1}}(1+(T-t)^{-\frac{1}{2}})\expp^{-\frac{\lambda_1^2}{8}(T-t)}\dif t.
	\end{align*}
	For  $\mathcal{E}_{215}$, using the regularity estimate \eqref{eq_DU} of $DU^N(T-t, u^{N, \tau}(t))$ with $\rho=1+\frac{\beta-\varepsilon}{2}$, the Sobolev embedding $L^1\hookrightarrow H^{-\beta+\varepsilon}$, the inequality \eqref{eq_u-u_Hgamma} with $\gamma=0$, and the moment bounds \eqref{eq_u^Ntau_Hbeta} of $u^{N, \tau}(t)$ and $u^N_m$, we obtain
	\begin{align*}
		|\mathcal{E}_{215}|
		&\le C\int_{t_m}^{t_{m+1}}(1+(T-t)^{-\frac{1}{2}-\frac{\beta-\varepsilon}{4}})\expp^{-\frac{\lambda_1^2}{4}(T-t)}\EE\Big[(1+\|u^{N, \tau}(t)\|_{H^{\beta}}^{\tilde{q}}+\|u^N_m\|_{H^{\beta}}^{\tilde{q}})
		\\
		& \quad \times \int_0^1(1-\theta)\big\|A^{-\frac{\beta-\varepsilon}{2}}\mathcal{P}D^2F(\theta u^{N, \tau}(t)+(1-\theta)u^N_m)(u^{N, \tau}(t)-u^N_m, u^{N, \tau}(t)-u^N_m)\big\|\dif \theta\Big]\dif t
		\\
		&\le C\int_{t_m}^{t_{m+1}}
		(1+(T-t)^{-\frac{1}{2}-\frac{\beta-\varepsilon}{4}})\expp^{-\frac{\lambda_1^2}{8}(T-t)}
		\EE\Big[(1+\|u^{N, \tau}(t)\|_{H^{\beta}}^{\tilde{q}+1}+\|u^N_m\|_{H^{\beta}}^{\tilde{q}+1})\|u^{N, \tau}(t)-u^N_m\|^2\Big]\dif t
		\\
		&\le C\tau^{\frac{\beta}{2}}\int_{t_m}^{t_{m+1}}(1+(T-t)^{-\frac{1}{2}-\frac{\beta-\varepsilon}{4}})\expp^{-\frac{\lambda_1^2}{8}(T-t)}\dif t.
	\end{align*}
	Summing the above estimates over $0 \le m \le M-1$, we arrive at
	\[
	|\mathcal{E}_{21}|\le C\tau^{\frac{\beta-\varepsilon}{2}}. 
	\]
	For $\mathcal{E}_{22}$, iteration of \eqref{eq_G} gives
	\[
	1-G_m= \max\left\{\max_{0\le j\le m}\left(1-\frac{\expp^{\vartheta(t_m-t_j)}}{1+\tau^{\sigma}\|u^N_j\|_{H^{\beta}}^K}\right), 0\right\}\le \tau^{\sigma}\max_{0\le j\le m}\expp^{-\vartheta(t_m-t_j)}\|u^N_j\|_{H^{\beta}}^K.
	\] 
	Choose $q_{\ast}> \max\{\frac{1}{\sigma-\frac{\beta}{2}}, 1\}$. 
	Utilizing the regularity estimate \eqref{eq_DU} of $DU^N(T-t, u^{N, \tau}(t))$ with $\rho=1$ and the time-uniform boundedness \eqref{eq_u^Ntau_Hbeta} yields
	\begin{align*}
		|\mathcal{E}_{22}|
		&\le 
		C
		\EE\Big[
		\int_{0}^{T}
		(1-G_{\lfloor t/\tau\rfloor})(1+(T-t)^{-\frac{1}{2}})\mathrm{e}^{-\frac{\lambda_1^2}{4}(T-t)}(1+\|u^{N, \tau}(t)\|_{H^{\beta}}^{\tilde{q}})
		\|\mathcal{P}_NF(u^{N, \tau}(\kappa(t)))\| \dif t\Big]
		\\
		&\le
		C
		\tau^{\sigma}
		\int_0^T\Big(\sum_{0\le j\le \lfloor t/\tau\rfloor}\expp^{-q_{\ast}\vartheta(\kappa(t)-t_j)}\|u^N_j\|_{L^{q_{\ast}K}(\Omega; H^{\beta})}^{q_{\ast}K}
		\Big)^{\frac{1}{q_{\ast}}}(1+(T-t)^{-\frac{1}{2}})\expp^{-\frac{\lambda_1^2}{4}(T-t)}\dif t
		\\
		&\le C\tau^{\sigma-\frac{1}{q_{\ast}}}, 
	\end{align*}
	where the last inequality is obtained by $\sum_{j\ge 0}\expp^{-jq_{\ast}\vartheta\tau}\le C\tau^{-1}$.
	Combining this with the aforementioned estimates, the proof of \eqref{eq_weak} is complete.
\end{proof}

\section{Invariant measures and their numerical approximation of the SCHE}\label{sec_iv}
In this section we study the long-time behavior of \eqref{SCHE_SEE} in $H$. 
Recall that $\mathcal{H}_{\alpha}=\alpha \mathbf{1}+ \dot{H}$ is a closed affine subspace of $H$, invariant under the flow of \eqref{SCHE_SEE} by Theorem~\ref{thm_u_wellposedness}(iii). 
For $x\in\mathcal H_\alpha$ let $u(t)$ be the solution of \eqref{SCHE_SEE} with $u(0)=x$, and let
\[
	P_t\Phi(x):=\EE\big[\Phi(u(t))\big], \quad \Phi\in\mathcal B_b(\mathcal H_\alpha),\ t\ge0.
\]
A probability measure $\mu\in\mathscr P(\mathcal H_\alpha)$ is called invariant if $\int_{\mathcal H_\alpha}P_t\Phi(y)\mu(\dif y)=\int_{\mathcal H_\alpha}\Phi(y)\mu(\dif y)$ for all $\Phi\in\mathcal B_b(\mathcal H_\alpha)$ and $t\ge0$.

\subsection{Existence and uniqueness of the invariant measure}\label{subsec_CH_iv}
Since the Galerkin scheme admits estimates in $H^\beta$ that are uniform in time, the tightness required for the original problem is to some extent already secured. 
This subsection is devoted to proving the following result on the existence and uniqueness of the invariant measure, together with exponential mixing:
\begin{thmm}\label{thm_CH_invariant_measure}
	Let Assumption~\ref{assu_dissipative} hold and let $\alpha\in\mathbb{R}$. Then:
	\begin{enumerate}[(i)]
		\item equation \eqref{SCHE_SEE} has a unique invariant measure $\mu^{\alpha}$ on $\mathcal{H}_{\alpha}$;
		\item for every bounded Lipschitz function $\Phi:\mathcal{H}_{\alpha}\to\mathbb R$, 
		there exist constants $c$, $\ell$ and $C>0$ such that for all $x\in H^\beta\cap\mathcal H_\alpha$ and $t\ge 0$, 
		\begin{equation}\label{eq_mix}
			\Big|\EE\big[\Phi(u(t))\big]-\int_{\mathcal H_\alpha}\Phi(y)\mu^\alpha(\dif y)\Big|
			\le C \big(1+\|x\|_{H^\beta}^{\ell}\big)\mathrm{e}^{-ct}. 
		\end{equation}
	\end{enumerate}
\end{thmm}

For Theorem~\ref{thm_CH_invariant_measure}, instead of invoking the classical Krylov--Bogoliubov theorem \cite{DaPratoZabczyk1992} directly and verifying its hypotheses sequentially starting from the Feller property on $\mathcal{H}_\alpha$, we pursue an approach based on an approximating sequence of measures. 
Accordingly, we establish the existence of an invariant measure for the original problem via the following criterion, with the detailed proof deferred to the Appendix. 
\begin{thmm}\label{thm_exist_iv}
	Let $X(t;x)$ be a time-homogeneous Markov family on a separable Hilbert space $\mathbb H$ with $X(0;x)=x$, and let $\mathbb V$ be a reflexive Banach space that is continuously and compactly embedded in $\mathbb H$.
	Assume that there are time-homogeneous Feller Markov families $\{X^N(t; x)\}_{N\in\mathbb{N}}$ on $\mathbb H$ and constants $p\ge 2$, $q_1\ge 1$, $C>0$ such that, for every $x\in\mathbb V$,
	\begin{equation}\label{eq_iv_bound}
		\sup_{t\ge 0}\sup_{N\in\mathbb{N}}\|X^N(t;x)\|_{L^p(\Omega;\mathbb V)}
		\le C(1+\|x\|_{\mathbb V}^{q_1}).
	\end{equation}
	Assume also that there are constants $1\le q_2 \le p$, $\gamma >0$ and $C>0$ such that for every $x\in \mathbb{V}$ and $N\in\mathbb{N}$,
	\begin{equation}\label{eq_iv_convergence}
		\sup_{t\ge 0}\EE\big[\|X(t;x)-X^N(t;x)\|_{\mathbb H}\big]
		\le C(1+\|x\|_{\mathbb V}^{q_2})N^{-\gamma}.
	\end{equation}
	Then $X$ has an invariant probability measure $\mu^\ast$ on $\mathbb H$. 
	Moreover, $\mu^\ast(\mathbb V)=1$ and
	\begin{equation}\label{eq_moment_measure}
		\int_{\mathbb H}\|y\|_{\mathbb V}^p\,\mu^\ast(\dif y)<\infty. 
	\end{equation}
\end{thmm}

For $x\in \dot{H}$ let $u(t)$ be the solution of \eqref{SCHE_SEE} with $u(0)=x+\alpha \mathbf{1}\in\mathcal{H}_{\alpha}$, and let $u^N(t)$ be the solution of \eqref{eq_Galerkin} with $u^N(0)=\mathcal{P}_Nx+\alpha\mathbf{1} \in H_N\cap \mathcal{H}_{\alpha}$. 
Define
\begin{equation}\label{eq_X+XN_def}
	X(t; x):=u(t)-\alpha\mathbf{1}, \quad
	X^N(t; x):=u^N(t)-\alpha\mathbf{1}+S(t)(I-\mathcal{P}_N)x.
\end{equation}
The component of $X^N$ in $\mathcal{P}(H_N)$ solves the Galerkin system, and the component in $(I-\mathcal{P}_N)\dot H$ evolves by the continuous contraction semigroup $S(t)$. 
Building on the Galerkin estimates established above, 
the solution maps for $X$ and $X^N$ are measurable. 
Together with pathwise uniqueness of solutions and the independent stationary increments of the driving noise, this implies that both $X$ and $X^N$ are time-homogeneous Markov processes. 
Define the transition semigroup of $X^N(t; x)$ by
\begin{equation}\label{eq_PNt_transition_semigroup}
	P_t^N\Phi(x):=\EE\bigl[\Phi(X^N(t; x))\bigr],\quad \Phi\in \mathcal{B}_b(\dot{H}).
\end{equation}

\begin{lemm}\label{lem_Galerkin_Feller}
	Let Assumption~\ref{assu_dissipative} hold. For every $N\in\mathbb{N}$, the semigroup $P^N_t$ in \eqref{eq_PNt_transition_semigroup} is Feller on $\dot{H}$.
\end{lemm}
\begin{proof}
	Let $u^N(t)$ and $\tilde{u}^N(t)$ be the solutions of \eqref{eq_Galerkin} with initial values $\mathcal{P}_Nx+\alpha\mathbf{1}$ and $\mathcal{P}_Ny+\alpha\mathbf{1}$, driven by the same Wiener process. 
	Then $R_N(t) :=  X^N(t; x) - X^N(t; y)-S(t)(I-\mathcal{P}_N)(x-y)=u^N(t)-\tilde u^N(t)\in \mathcal{P}(H_N)$ satisfies
	\begin{equation}\label{eq_E(t)}
		\frac{\dif}{\dif t}R_N(t)=-A_N^2R_N(t)-A_N\mathcal{P}_N(F(u^N(t))-F(\tilde{u}^N(t))),\quad R_N(0)=\mathcal{P}_N(x-y).
	\end{equation}
	Taking the inner product with $A^{-1}R_N(t)$ and using \eqref{eq_FF} and Assumption~\ref{assu_dissipative}, we obtain
	\begin{align*}
		\frac{1}{2}\frac{\dif}{\dif t}\|A^{-\frac{1}{2}}R_N(t)\|_{\dot{H}}^2
		\le -\|A^{\frac{1}{2}}R_N(t)\|_{\dot{H}}^2-a_1\|R_N(t)\|_{\dot{H}}^2
		\le -\frac{1}{4}\lambda_1^2\|A^{-\frac{1}{2}}R_N(t)\|_{\dot{H}}^2
		-\frac{1}{4}\|A^{\frac{1}{2}}R_N(t)\|_{\dot{H}}^2 .
	\end{align*}
	Multiplying by $\mathrm{e}^{\frac{\lambda_1^2}{2}t}$ and integrating over $[0, t]$ gives
	\begin{equation}\label{eq_R_N1}
		\|A^{-\frac{1}{2}}R_N(t)\|_{\dot{H}}^2+\frac{1}{2}\int_0^t\mathrm{e}^{-\frac{\lambda_1^2}{2}(t-s)}\|A^{\frac{1}{2}}R_N(s)\|_{\dot{H}}^2\dif s
		\le \mathrm{e}^{-\frac{\lambda_1^2}{2}t}\|A^{-\frac{1}{2}}R_N(0)\|_{\dot{H}}^2.
	\end{equation}
	Since $\|\cdot\|_{\dot{H}^{-1}}$ and $\|\cdot\|$ are equivalent on the finite-dimensional space $\mathcal{P}(H_N)$, \eqref{eq_R_N1} yields $\|R_N(t)\|\le C_N\mathrm{e}^{-\frac{\lambda_1^2}{4}t}\|x-y\|$ almost surely. 
	Together with $\|S(t)(I-\mathcal{P}_N)(x-y)\|\le \|x-y\|$, this gives $\|X^N(t;x)-X^N(t;y)\|\le (C_N+1)\|x-y\|$ almost surely, and the dominated convergence theorem shows that $P^N_t \Phi$ is continuous for every $\Phi \in \mathcal{C}_b(\dot{H})$.
\end{proof}

We now apply Theorem~\ref{thm_exist_iv} with $\mathbb{H}=\dot{H}$ and $\mathbb{V}=\dot{H}^{\beta}$. 
The uniform-in-time moment bound \eqref{eq_iv_bound} follows from Theorem~\ref{thm_u_H^beta_Galerkin} and from $\|S(t)(I-\mathcal{P}_N)x\|_{\dot H^\beta}\le\|x\|_{\dot H^\beta}$. 
Apply \eqref{eq_strong} with $p=2$ and fix $\ell$. 
By $\lambda_{N+1}\ge cN^{2/d}$, \eqref{eq_iv_convergence} holds with $q_2=\ell$.
Combined with the Feller property in Lemma~\ref{lem_Galerkin_Feller}, $X$ has an invariant measure $\mu^\ast$ on $\dot H$ with $\int\|x\|_{\dot H^\beta}^p\mu^\ast(\dif x)<\infty$, where $p\ge\ell$ is arbitrary. 
The image $\mu^\alpha$ of $\mu^\ast$ under $x\mapsto x+\alpha\mathbf 1$ is an invariant measure of \eqref{SCHE_SEE} on $\mathcal{H}_{\alpha}$.

Uniqueness of the invariant measure is primarily a consequence of the $H^{-1}$-contractivity of the solution flow, as stated in the following lemma. 
\begin{lemm}\label{lem_contraction_H-1}
	Let Assumption~\ref{assu_dissipative} hold. 
	Suppose $u$ and $\tilde u$ are the solutions of \eqref{SCHE_SEE}, driven by the same Wiener process, with initial values $u_0,\tilde u_0\in H$ and $(I-\mathcal{P})u_0=(I-\mathcal{P})\tilde u_0$. 
	Then 
	\begin{equation}\label{eq_contraction_H-1}
		\|u(t)-\tilde u(t)\|_{\dot H^{-1}}\le \mathrm{e}^{-\lambda_1(\lambda_1+a_1)t}\|u_0-\tilde u_0\|_{\dot H^{-1}},\quad\text{a.e.} t\ge 0.
	\end{equation}
\end{lemm}
\begin{proof}
	As in the proof of Lemma~\ref{lem_Galerkin_Feller}, the difference $R(t)
	:=u(t)-\tilde{u}(t)$ takes values in $\dot{H}$ and solves $\frac{\dif}{\dif t}R(t)=-A^2R(t)-A(F(u(t))-F(\tilde{u}(t)))$. 
	By Theorem~\ref{thm_u_wellposedness} and the proof in \cite[Lemma~2.1]{DaPratoDebussche1996}, taking the inner product with $A^{-1}R(t)$ and using \eqref{eq_FF}, we obtain
	\[
		\frac{1}{2}\frac{\dif}{\dif t}\|R(t)\|_{\dot H^{-1}}^2\le-\|A^{\frac12}R(t)\|^2-a_1\|R(t)\|^2,\quad \text{for a.e.} t\ge 0.
	\]
	Using the spectral bounds $\|A^{\frac12}R\|^2 \ge \lambda_1\|R\|^2 \ge \lambda_1^2\|R\|_{\dot H^{-1}}^2$,  the above inequality yields \eqref{eq_contraction_H-1} directly. 
\end{proof}

Let $\mu$ and $\nu$ be invariant measures on $\mathcal H_\alpha$, and let $\Phi:\mathcal H_\alpha\to\mathbb R$ be bounded and Lipschitz with respect to the $H^{-1}$-norm. 
For $x,y\in\mathcal H_\alpha$, Lemma~\ref{lem_contraction_H-1}  gives
\[
	|P_t\Phi(x)-P_t\Phi(y)|\le  C_{\Phi}\mathrm{e}^{-\lambda_1(\lambda_1+a_1)t}\|x-y\|_{H^{-1}}.
\]
By invariance and the dominated convergence theorem,
\[
	\Big|\int_{\mathcal{H}_{\alpha}}\Phi\dif\mu-\int_{\mathcal{H}_{\alpha}}\Phi\dif\nu\Big|
	\le
	\int_{\mathcal{H}_{\alpha}}\int_{\mathcal{H}_{\alpha}}\big|P_t\Phi(x)-P_t\Phi(y)\big|\,\mu(\dif x)\nu(\dif y)\longrightarrow0,\quad t\to\infty .
\]
Hence $\mu$ and $\nu$ coincide on all bounded functions that are Lipschitz with respect to $\|\cdot\|_{H^{-1}}$. 
Since $H$ is separable and $H^1$ is dense in $H$, the Borel $\sigma$-algebra of $(\mathcal{H}_{\alpha}, \|\cdot\|_{H^{-1}})$ coincides with the Borel $\sigma$-algebra of $(\mathcal{H}_{\alpha}, \|\cdot\|)$.
Therefore $\mu=\nu$ on $\mathcal{H}_{\alpha}$ and this gives Theorem~\ref{thm_CH_invariant_measure}(i).

Let $x \in H^\beta \cap \mathcal{H}_\alpha$, and let $y$ be a random variable in $\mathcal{H}_\alpha$ with distribution $\mu^\alpha$. 
%Without loss of generality, we may assume that $y$ is measurable with respect to $\mathcal{F}_0$ and independent of $W$. 
%Otherwise, we simply pass to the product of the original probability space with $(\mathcal{H}_\alpha, \mathscr{B}(\mathcal{H}_\alpha), \mu^\alpha)$ and augment the filtration accordingly. 
Suppose $u$ and $\tilde u$ are the solutions of \eqref{SCHE_SEE}, driven by the same Wiener process, with initial values $x$ and $y$, respectively. 
By invariance, $\tilde{u}(t)$ has law $\mu^\alpha$ for every $t\ge 0$, i.e., $\EE[\Phi(\tilde{u}(t))]=\int_{\mathcal{H}_{\alpha}}\Phi(z) \mu^{\alpha}(\dif z)$  
and $u(t)-\tilde{u}(t)\in\dot H$. 
By the Lipschitz continuity of $\Phi$, the interpolation $\|u-\tilde{u}\|\le \|u-\tilde{u}\|_{\dot{H}^{-1}}^{\frac{\beta}{1+\beta}}\|u-\tilde{u}\|_{\dot{H}^{\beta}}^{\frac{1}{1+\beta}}$, and H\"older's inequality, the estimates \eqref{eq_contraction_H-1}, \eqref{eq_moment_bound2_u} and \eqref{eq_moment_measure} give \eqref{eq_mix}.

Combining \eqref{eq_mix} with the weak convergence result \eqref{eq_weak}, we obtain the approximation for $\mu^{\alpha}$:
\begin{thmm}\label{thm_approx_mu_alpha}
	Let Assumption~\ref{assu_dissipative} hold and let $u_0\in H^{\beta}\cap \mathcal{H}_{\alpha}$, $\beta \in (\frac{d}{2}, 2]$. 
	Let $\sigma/K\le \frac{1}{8}$, $\sigma>\frac{\beta}{2}$, $K\ge 3$, $\vartheta\in(0, \frac{\lambda_1^2}{4})$ and $\Phi\in \mathcal{C}_b^2(\mathcal{H}_{\alpha})$. 
	For a sufficiently small constant  $\varepsilon>0$, there is $C>0$, independent of $N$, $M$ and $\tau$, such that for $M\in\mathbb{N}$, 
	\begin{equation}\label{eq_approx_mu_alpha}
		\left|\frac{1}{M}\sum_{m=0}^{M-1}\EE [\Phi(u^{N}_m)]  -\int_{\mathcal{H}_{\alpha}}\Phi(x)\mu^{\alpha}(\dif x)\right|\le C\Big(M^{-1}+\big(1+(M\tau)^{-\frac{\beta}{4}}\big)\lambda_{N+1}^{-\beta+\varepsilon}+\tau^{\frac{\beta-\varepsilon}{2}}\Big)+C\min\{1, (M\tau)^{-1}\}.
	\end{equation}
\end{thmm}
\begin{proof}
	Summing \eqref{eq_mix} over $m=0,\ldots,M-1$ and dividing by $M$ gives
	\[
	\left|\frac{1}{M}\sum_{m=0}^{M-1}\EE[\Phi(u(m\tau))]-\int_{\mathcal{H}_{\alpha}}\Phi(x)\mu^{\alpha}(\dif x)\right|\le C\min\{1, \frac{1}{(1-\expp^{-c})M\tau}\}. 
	\]
	Since $|\EE[\Phi(u^N_0)]-\EE[\Phi(u(0))]|\le 2\sup_{x\in \mathcal{H}_{\alpha}}|\Phi(x)|\le C$, using the triangle inequality together with \eqref{eq_weak}, the above estimate yields 
	\begin{align*}
		&\left|\frac{1}{M}\sum_{m=0}^{M-1}\EE [\Phi(u^{N}_m)]  -\int_{\mathcal{H}_{\alpha}}\Phi(x)\mu^{\alpha}(\dif x)\right|
		\\
		&\,\le \frac{1}{M}\sum_{m=0}^{M-1}\left|\EE[\Phi(u^N_m)]-\EE[\Phi(u(m\tau))]\right|+\Big|\frac{1}{M}\sum_{m=0}^{M-1}\EE[\Phi(u(m\tau))]-\int_{\mathcal{H}_{\alpha}}\Phi(x)\mu^{\alpha}(\dif x)\Big|
		\\
		&\,\le C\Big(M^{-1}+\big(1+(M\tau)^{-\frac{\beta}{4}}\big)\lambda_{N+1}^{-\beta+\varepsilon}+\tau^{\frac{\beta-\varepsilon}{2}}\Big)+C\min\{1, (M\tau)^{-1}\}.
	\end{align*}
\end{proof}

\subsection{Ergodicity of the fully discrete scheme}\label{subsec_fully_discrete_iv}
In this section, we primarily investigate the effect of the taming term $G_m$ on the ergodicity of the numerical scheme. 
Throughout the subsequent proofs, the constants $N\in\mathbb{N}$, $\tau\in(0,1)$ and $\alpha\in\mathbb{R}$ are fixed, 
and the initial value is deterministic with $u_0\in\mathcal H_\alpha$, i.e., $\langle u_0, e_0\rangle=\alpha |\mathcal{D}|^{1/2}$. 
Since $\dim H_N=N+1$ and the mean value is conserved, the numerical solution stays in the $N$-dimensional affine space $H_N\cap \mathcal{H}_{\alpha}$. 
We use the coordinates
\[
\mathcal{S}^{N,\alpha}v
:=
\bigl(
\langle v, e_1\rangle,\ldots,\langle v, e_N\rangle
\bigr)^{T}\in\mathbb R^N, \quad v\in H_N\cap \mathcal{H}_{\alpha},
\]
with inverse $(\mathcal{S}^{N,\alpha})^{-1}(x^{(1)}, \ldots, x^{(N)})=\alpha\mathbf 1+\sum_{k=1}^Nx^{(k)}e_k$. The map $\mathcal{S}^{N,\alpha}$ is an affine isometry from $(H_N\cap \mathcal{H}_{\alpha},\|\cdot\|)$ onto $\mathbb{R}^N$ with the Euclidean norm, which we also denote by $\|\cdot\|$; note that $\|x\|=\|\mathcal P(\mathcal{S}^{N,\alpha})^{-1}x\|$.

Since $G_m$ depends on $u^N_m$ and on $G_{m-1}$, we introduce the function 
\[
	G^{N, \tau, \alpha}(x):=\big(1+\tau^{\sigma}\|(\mathcal{S}^{N, \alpha})^{-1}x\|_{H^{\beta}}^K\big)^{-1}, \quad x\in \mathbb{R}^N,
\]
and the state space
\[
	D_{N, \tau, \alpha}:=\{(x, g)\in \mathbb{R}^N\times (0, 1] : g\le G^{N, \tau, \alpha}(x)\},
\]
with the Borel $\sigma$-algebra $\mathscr{B}(D_{N, \tau, \alpha})=\{D_{N, \tau, \alpha}\cap B : B\in\mathscr{B}(\mathbb{R}^{N+1})\}$.
The scheme \eqref{eq_fully_discrete_scheme}--\eqref{eq_G} can be written as a stochastic process $X_m:=(x_m, g_m)=(\mathcal S^{N,\alpha}u^N_m,G_m)$ on $D_{N, \tau, \alpha}$ with the update:
\begin{equation}\label{eq_Markov_update}
	\left\{
	\begin{aligned}
		&x_{m+1}=\Psi^{N, \tau}(x_m, g_m, \xi_{m+1}),\quad
		g_{m+1}=\min\{G^{N, \tau, \alpha}(x_{m+1}), \expp^{\vartheta\tau}g_m\},
		\\
		&x_0=\mathcal{S}^{N, \alpha}u^N_0,\quad
		g_0=G^{N, \tau, \alpha}(x_0).
	\end{aligned}
	\right.
\end{equation}
Here the vectors $\xi_{m+1}:=\mathcal S^{N,0}\int_{t_m}^{t_{m+1}}S_N(t_{m+1}-s)\mathcal P_N\dif W(s)$, $m\in\mathbb{N}_0$, are independent and identically distributed  centered Gaussian vectors in $\mathbb{R}^N$. 
Each $\xi_{m+1}$ is independent of $\mathcal F_{t_m}$, with covariance matrix
\begin{equation}\label{eq_covariance_matrix}
	\int_0^{\tau}\mathcal{S}^{N, 0}S_N(r)\mathcal{P}_NQ\mathcal{P}_NS_N(r)\big(\mathcal{S}^{N, 0}\big)^{\ast}\dif r .
\end{equation}
Since $Q$ is positive definite on $\dot{H}$, the covariance matrix is positive definite. 
For $x=\{x^{(k)}\}_{k=1}^N$, $g\in(0,1]$ and $\xi=\{\xi^{(k)}\}_{k=1}^{N}$,
\[
	\Psi^{N, \tau}(x, g, \xi)=\Big\{\expp^{-\lambda_k^2\tau}x^{(k)}-g\lambda_k^{-1}(1-\expp^{-\lambda_k^2\tau})\big\langle F\big((\mathcal{S}^{N, \alpha})^{-1}x\big), e_k\big\rangle+\xi^{(k)}\Big\}_{k=1}^N .
\]
By construction, $\{X_m\}_{m\in\mathbb{N}_0}$ is a time-homogeneous Markov chain on $D_{N,\tau,\alpha}$ with transition kernel
\[
	P^{N, \tau}(X, B)=\mathbb{P}(X_1\in B\,|\, X_0=X), 
	\quad  B\in \mathscr{B}(D_{N, \tau, \alpha}), \
	X\in D_{N, \tau, \alpha}.
\]
For $\Phi\in \mathcal{C}_b(D_{N, \tau, \alpha})$,
\[
	P^{N, \tau}\Phi(x, g)=\EE\Big[\Phi\Big(\Psi^{N, \tau}(x, g,\xi_1), \min\big\{G^{N, \tau, \alpha}(\Psi^{N, \tau}(x, g,\xi_1)), \expp^{\vartheta\tau}g\big\}\Big)\Big].
\]
Since $\Psi^{N, \tau}$ and $G^{N, \tau, \alpha}$ are continuous, the dominated convergence theorem shows that $P^{N, \tau}\Phi$ is continuous, so the chain is Feller. 
The original scheme starts with $g_0=G^{N, \tau, \alpha}(x_0)$. For the Markov chain $\{X_m\}_{m\in\mathbb{N}_0}$, we allow any $X_0\in D_{N, \tau, \alpha}$ and use the same update. 

For $X=(x, g)\in D_{N, \tau, \alpha}$, let
\[
	V(X):=(M_0+1)\|x\|^2+g^{-2/K}+M_0\ge 1,
\]
where
\[
	M_0:=\frac{2\tau^{2\sigma/K}\tilde{\eta}\max \{|\alpha|^2|\mathcal{D}|, \lambda_N^{\beta}\}}{1-\tilde{\eta}}>0, \quad \tilde{\eta}:=(1+2\lambda_1^2\tau)\expp^{-2\lambda_1^2\tau}\in (0, 1).
\]
\begin{lemm}[Lyapunov condition]
	\label{lem_Lyapunov_condition}
	Let $\sigma/K\le \frac{\beta}{12}$ and $K\ge 3$. There exist constants $\eta_0\in(0, 1)$ and $C>0$, depending on $N$ and $\tau$, such that
	\begin{equation}\label{eq_Lyapunov_Foster}
			\EE [V(X_{m+1})\,|\,\mathcal{F}_{t_{m}}]\le \eta_0 V(X_m)+C,\quad m\in\mathbb{N}_0.
	\end{equation}
\end{lemm}
\begin{proof}
	By the mild form \eqref{eq_fully_discrete_scheme} of the fully discrete scheme, 
	the contractivity of $S_N(t)$ on $H_N$,
	H\"older's inequality, Young's inequality,
	\eqref{eq_AintS} with $\gamma=1-\frac{\beta}{2}$,
	the Burkholder--Davis--Gundy inequality, 
	and the noise condition \eqref{eq_AQ}, 
	we obtain
	\begin{align*}
		\EE[\|x_{m+1}\|^2 \mid \mathcal{F}_{t_m}]
		&\le \|S_N(\tau)\mathcal{P}u^N_m\|^2
		+ \Big\|g_m\int_{t_m}^{t_{m+1}} S_N(t_{m+1}-s)A_N\mathcal{P}_NF(u^N_m)\dif s\Big\|^2
		\\
		&\quad - 2\big\langle S_N(\tau)\mathcal{P}u^N_m, \,
		g_m\int_{t_m}^{t_{m+1}} S_N(t_{m+1}-s)A_N\mathcal{P}_NF(u^N_m)\dif s \big\rangle
		\\
		&\quad + \int_{t_m}^{t_{m+1}}
		\|S_N(t_{m+1}-s)\mathcal{P}_NQ^{\frac{1}{2}}\|_{\mathcal{L}_2(H)}^2\dif s 
		\\
		&\le \expp^{-2\lambda_1^2\tau}\|\mathcal{P}u^N_m\|^2
		+ C_N(\frac{1}{2\lambda_1^2\tau} +1)\tau^{1+\frac{\beta}{2}}g_m^2(\|u^N_m\|_{H^{\beta}}^6+1)
		\\
		&\quad + 2\lambda_1^2\tau \expp^{-2\lambda_1^2\tau}\|\mathcal{P}u^N_m\|^2
		+ \int_{t_m}^{t_{m+1}}\|S_N(t_{m+1}-s)\mathcal{P}_NQ^{\frac{1}{2}}\|_{\mathcal{L}_2(H)}^2\dif s
		\\
		&\le \tilde{\eta}\|x_m\|^2 + C_N.
	\end{align*}
	Since $X_m=(x_m, g_m)\in D_{N, \tau, \alpha}$,
	by the inequality $\|(\mathcal{S}^{N, \alpha})^{-1}x\|_{H^{\beta}}^2\le \max\{ |\alpha|^2|\mathcal{D}|, \lambda_N^{\beta}\}(\|x\|^2+1)$, 
	we have 
	\begin{align*}
		\EE [g_{m+1}^{-2/K}\mid \mathcal{F}_{t_m}]
		&\le \expp^{-2\vartheta\frac{\tau}{K}}g_m^{-2/K}+\EE\Big[\Big(G^{N ,\tau, \alpha}(x_{m+1})\Big)^{-2/K}\mid \mathcal{F}_{t_{m}}\Big]
		\\
		&\le  \expp^{-2\vartheta\frac{\tau}{K}}g_m^{-2/K}
		+\EE\Big[(1+\tau^{\sigma}\|(\mathcal{S}^{N, \alpha})^{-1}x_{m+1}\|_{H^{\beta}}^K)^{2/K}\mid \mathcal{F}_{t_m}\Big]
		\\
		&\le \expp^{-2\vartheta\frac{\tau}{K}}g_m^{-2/K}
		+\frac{(1-\tilde{\eta})M_0}{2}\|x_m\|^2+C_N. 
	\end{align*}
	Therefore, taking $\eta_0:=\max\{\expp^{-2\vartheta\frac{\tau}{K}}, \frac{1+\tilde{\eta}}{2}\}$, we obtain
	\[
	\EE[ V(X_{m+1})\mid \mathcal{F}_{t_m}]
	\le (M_0+1)\tilde{\eta}\|x_m\|^2+\expp^{-2\vartheta\frac{\tau}{K}}g_m^{-2/K}
	+\frac{(1-\tilde{\eta})M_0}{2}\|x_m\|^2+C_N
	\le \eta_0 V(X_m)+C_N.
	\]
\end{proof}

\begin{lemm}[Minorization condition]
	\label{lem_minorization_condition}
	For any nonempty compact set $E_0\subset D_{N, \tau, \alpha}$, there exist $\varepsilon>0$ and $R>0$, and a compact set 
	\[
	E_1:=\{(x, g)\in D_{N, \tau, \alpha}: \|x\|\le R, \ g\ge \varepsilon\}, 
	\]
	such that $E_0\subset E_1$. 
	Moreover, there exist a constant $\eta_1>0$ and a probability measure $\nu$ on $D_{N, \tau, \alpha}$, with $\nu(E_1)=1$, such that 
	\begin{equation}\label{eq_minorization}
		P^{N, \tau}(X, A)\ge \eta_1 \nu(A), \quad \forall A\in\mathscr{B}(D_{N, \tau, \alpha}), \ X\in E_1. 
	\end{equation}
\end{lemm}
\begin{proof}
	Since $E_0$ is a compact subset of $D_{N, \tau, \alpha}\subset \mathbb{R}^N\times (0, 1]$ and $G^{N, \tau, \alpha}(y) \to 0$ as $\|y\| \to \infty$ for $y \in \mathbb{R}^N$, there exists $y_{\ast} \in \mathbb{R}^N$ such that 
	\[
	G^{N, \tau, \alpha}(y_{\ast}) < \expp^{\frac{\vartheta\tau}{2}}\min_{(x, g)\in E_0} g.
	\]
	Setting $\varepsilon := \expp^{-\frac{\vartheta\tau}{2}} G^{N, \tau, \alpha}(y_{\ast})$, we obtain 
	\[
	G^{N, \tau, \alpha}(y_{\ast}) \in (\varepsilon, \expp^{\vartheta\tau}\varepsilon).
	\]
	By the continuity of $G^{N, \tau, \alpha}$, we can select a closed ball
	\[
	B \subset (G^{N, \tau, \alpha})^{-1}\bigl((\varepsilon, \expp^{\vartheta\tau}\varepsilon)\bigr),
	\]
	which ensures that
	\begin{equation}\label{eq_B_Gy}
		\min\{G^{N, \tau, \alpha}(y), \expp^{\vartheta\tau}g\} = G^{N, \tau, \alpha}(y), \quad y \in B,\ g \ge \varepsilon.
	\end{equation}
	Finally, take $R > 0$ sufficiently large such that $E_0 \subset E_1$ and 
	\[
		B \subset \{y \in \mathbb{R}^N : \|y\| \le R\}.
	\]
	For fixed $X=(x, g)\in D_{N, \tau, \alpha}$, since the covariance matrix \eqref{eq_covariance_matrix} is positive definite, the random vector $\Psi^{N, \tau}(x, g, \xi_1)$ is nondegenerate Gaussian in $\mathbb{R}^N$. 
	Let $p^{N, \tau}(X, \cdot)$ be the conditional density of $x_1$ given $X_0=X$. 
	The transition kernel takes the form:
	\begin{equation}\label{eq_P_kernel}
		P^{N ,\tau}(X, A)=\int_{\mathbb{R}^N}\mathbf{1}_A(y, \min\{G^{N, \tau, \alpha}(y), \expp^{\vartheta\tau}g\}) p^{N, \tau}(X, y)\dif y. 
	\end{equation}
	We define the probability measure $\nu$ on $D_{N, \tau, \alpha}$ by
	\[
	\nu(A):=\frac{1}{|B|}\int_B \mathbf{1}_A(y, G^{N, \tau, \alpha}(y))\dif y, \quad A\in \mathscr{B}(D_{N, \tau, \alpha}).
	\]
	Since $\{(y, G^{N, \tau, \alpha}(y)): y\in B\}\subset E_1$, we have  $\nu(E_1)=1$. 
	By the positive definiteness of covariance matrix in \eqref{eq_covariance_matrix} and the compactness of $E_1\times B$, taking
	\[
	\eta_1:=|B|\min_{X\in E_1, y\in B} p^{N, \tau}(X, y)>0
	\]
	together with the estimate \eqref{eq_B_Gy} and \eqref{eq_P_kernel} immediately yields \eqref{eq_minorization}. 
\end{proof}

We now derive convergence of the solution marginal.
\begin{thmm}\label{thm_numerical_ergodicity}
	Let $N\in\mathbb{N}$, $\tau\in(0, 1)$, $\sigma/K\le \frac{\beta}{12}$ and $K\ge 3$. The chain $\{X_m\}_{m\in\mathbb{N}_0}=\{(x_m, g_m)\}_{m\in\mathbb{N}_0}$ has a unique invariant measure $\nu^{N, \tau, \alpha}$ on $D_{N,\tau,\alpha}$. 
	Define the marginal distribution
	\begin{equation}\label{eq_numerical_invariant_measure}
		\pi^{N, \tau, \alpha}(B):=\nu^{N, \tau, \alpha}\big(\big\{(x, g)\in D_{N,\tau,\alpha}: (\mathcal{S}^{N, \alpha})^{-1}x\in B\big\}\big),\quad B\in\mathscr{B}(\mathcal{H}_{\alpha}).
	\end{equation}
	There exist constants $\eta_3\in(0,1)$ and $C>0$, depending on $N$ and $\tau$, such that for every measurable $\Phi: \mathcal{H}_{\alpha}\to \mathbb{R}$ with $|\Phi(u)|\le 1+\|u\|^2$ and every $X_0\in D_{N, \tau, \alpha}$,
	\begin{equation}\label{eq_geom_ergodicity}
		\Big|\EE[\Phi(u^N_m)]-\int_{\mathcal{H}_{\alpha}}\Phi\dif\pi^{N, \tau, \alpha}\Big|\le C\eta_3^m\big(1+V(X_0)\big), \quad m\in\mathbb{N}_0 .
	\end{equation}
	In particular,
	\begin{equation}\label{eq_ergodicity}
		\lim_{M\to\infty}\frac{1}{M}\sum_{m=0}^{M-1} \EE[\Phi(u^N_m)]=\int_{\mathcal{H}_{\alpha}}\Phi(x)\,\pi^{N, \tau, \alpha}(\dif x).
	\end{equation}
\end{thmm}
\begin{proof}
	For $R>0$ the set $E_R:=\{X\in D_{N, \tau, \alpha}: V(X)\le R\}$ is compact:  we have $\|x\|^2\le R$ and $g\ge R^{-K/2}$ on $E_R$, and $E_R$ is closed since $V$ is continuous. 
	Let $R>\frac{2C}{1-\eta_0}$ with $C$ and $\eta_0$ from \eqref{eq_Lyapunov_Foster}. By Lemma~\ref{lem_minorization_condition} with $E_0=E_R$, the minorization condition holds on $E_R$. Together with \eqref{eq_Lyapunov_Foster}, Harris's theorem in the form of \cite[Theorem~1.2]{HairerMattingly2011} gives a unique invariant measure $\nu^{N, \tau, \alpha}$ and constants $C>0$, $\eta_3\in(0,1)$ such that
	\[
		\big|\EE[\tilde\Phi(X_m)]-\nu^{N, \tau, \alpha}(\tilde\Phi)\big|\le C\eta_3^m(1+V(X_0))
	\]
	for all measurable $\tilde\Phi$ with $|\tilde\Phi|\le V$. For $\Phi$ as in the statement, $\tilde\Phi(x,g):=\Phi((\mathcal{S}^{N, \alpha})^{-1}x)$ satisfies $|\tilde\Phi|\le 1+|\alpha|^2|\mathcal D|+\|x\|^2\le C V$, which gives \eqref{eq_geom_ergodicity}. Summing over $m$ gives
	\[
		\Big|\frac{1}{M}\sum_{m=0}^{M-1}\EE[\Phi(u^N_m)]-\int_{\mathcal{H}_{\alpha}}\Phi(y)\pi^{N, \tau, \alpha}(\dif y)\Big|\le C\,\frac{1+V(X_0)}{M(1-\eta_3)}\to 0 .
	\]
\end{proof}

Combining Theorems~\ref{thm_approx_mu_alpha} and \ref{thm_numerical_ergodicity}, we directly obtain the following approximation theorem.
\begin{thmm}\label{thm_iv_approx}
	Let Assumption~\ref{assu_dissipative} hold, $\beta\in(\frac{d}{2}, 2]$, $\sigma/K\le \min\{\frac{1}{8}, \frac{\beta}{12}\}$, $\sigma>\frac{\beta}{2}$, $K\ge 3$ and $\vartheta\in(0, \frac{\lambda_1^2}{4})$. 
	For a sufficiently small $\varepsilon\in(0, \beta -\frac{d}{2})$ and $\Phi\in\mathcal{C}_b^2(\mathcal{H}_{\alpha})$, there exists $C>0$, independent of $N$ and $\tau$, 
	such that the marginal measure $\pi^{N, \tau, \alpha}$ satisfies
	\[
		\Big|\int_{\mathcal{H}_{\alpha}}\Phi(x)\pi^{N, \tau, \alpha}(\dif x)-\int_{\mathcal{H}_{\alpha}}\Phi(x)\mu^{\alpha}(\dif x)\Big|\le C\big(\lambda_{N+1}^{-\beta+\varepsilon}+\tau^{\frac{\beta-\varepsilon}{2}}\big), 
	\]
	where $\mu^{\alpha}$ is the invariant measure in Theorem~\ref{thm_CH_invariant_measure}.
\end{thmm}

\section{Numerical experiments}\label{sec_numerical_experiments}
In this section we illustrate the weak convergence orders, the behavior of the taming factor $G_m$ and the long-time behavior of the scheme.
We take $L=1$, $\mathcal{D} = (0, 1)^d$, $a_0 = 1$ and $a_1 = -1$. The equation then reads 
\begin{equation*}
		\left\{
		\begin{aligned}
			&\dif u(t, x)-\Delta v(t, x)\dif t=\dif W(t, x), \quad t\ge 0, \ x\in \mathcal{D}=(0, 1)^d,\\
			&v(t, x)=-\Delta u(t, x)+ (u(t, x))^3-u(t, x), \\
			&\left.\frac{\partial u}{\partial n}\right|_{\partial \mathcal{D}}
			=
			\left.\frac{\partial v}{\partial n}\right|_{\partial \mathcal{D}}=0, \\
			&u(0, x)=u_0(x).
		\end{aligned}
		\right.
\end{equation*}
In this case $\lambda_1=\pi^2$, so Assumption~\ref{assu_dissipative} holds.
For computational convenience, in all subsequent experiments we consider only covariance operators $Q$ commuting with $A$ and set  $Qe_k=q_ke_k$, $q_k>0$,  $k\in\mathbb{N}$. 
Expectations are approximated by Monte Carlo averages over $M_s$ independent samples. 
Since the exact solution cannot be computed explicitly, we take the numerical solution on a finer grid with time step size $\tau_{\text{ref}}$ or spatial truncation parameter $N_{\text{ref}}$ as the reference solution.

\subsection{Weak convergence rates for $d=3$}\label{subsec_exp1}
\begin{figure}[!h]
	\centering
	\includegraphics[width=0.35\linewidth]{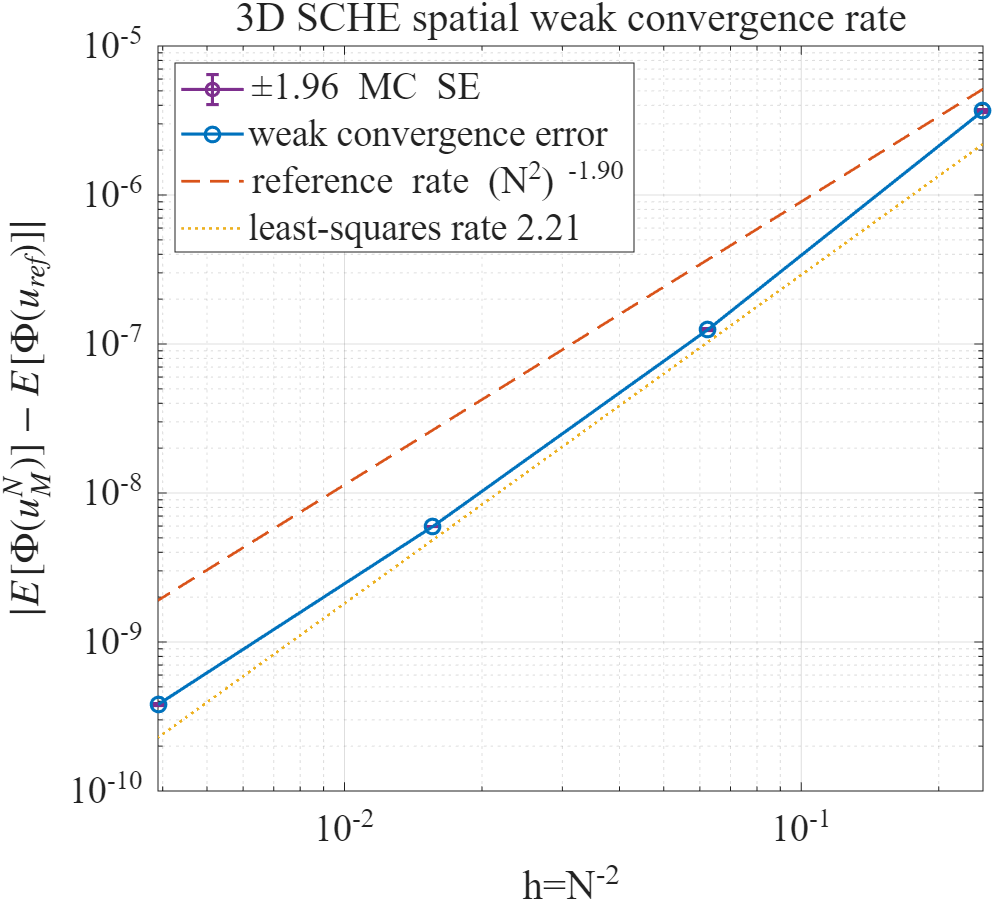}
	\includegraphics[width=0.35\linewidth]{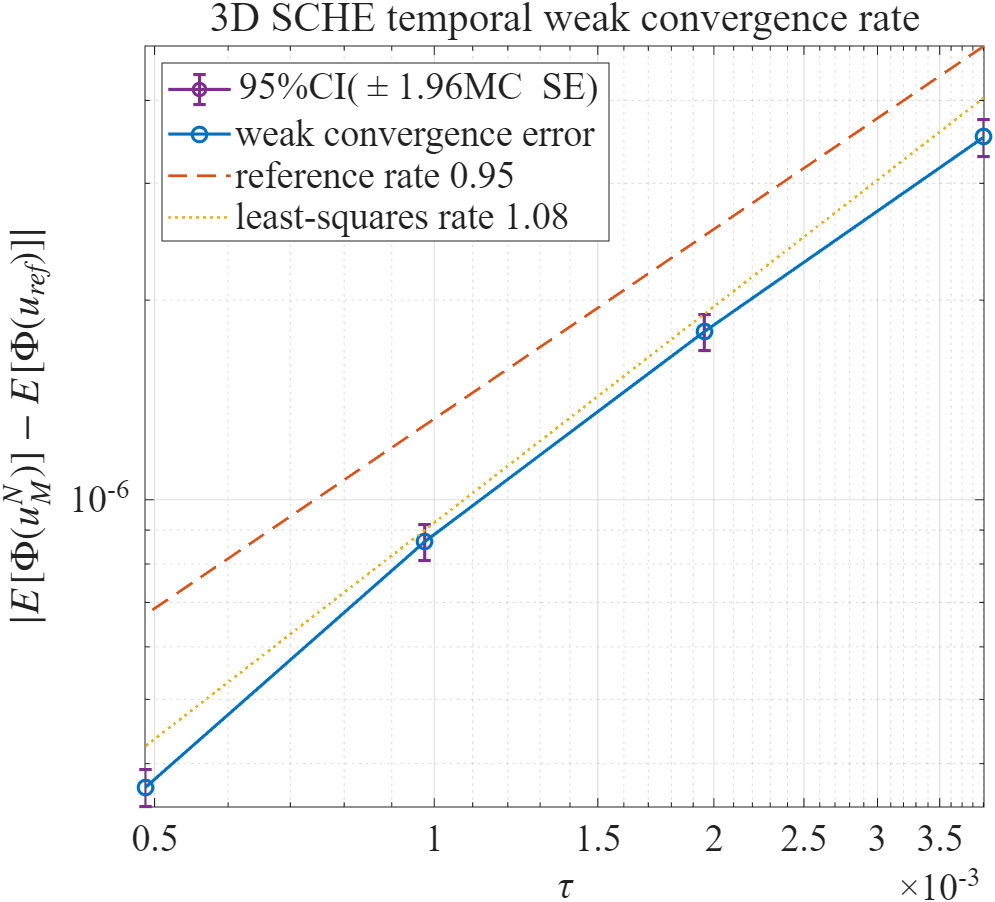}
	\caption{
		Spatial (left) and temporal (right) weak errors for non-trace-class noise in $d=3$. 
		The error bars indicate approximate pointwise Monte Carlo standard error (MC SE) with $95\%$ confidence intervals (CI).}
	\label{fig_1}
\end{figure}

We first consider the weak convergence order in the case $d=3$. 
We consider the case of non-trace-class noise as $q_k = 0.25\lambda_k^{-1.41}$ for $k\ge1$ and $q_0=0$, which satisfies \eqref{eq_AQ} with $\beta = 1.9$.
Set the time horizon $T=1$. 
The parameters of the taming factor are $\sigma = 1.1$, $K = 9$ and $\vartheta=\frac{\pi^4}{8}$, satisfying the conditions $\sigma/K \le \frac18$, $\sigma > \frac\beta2$ and $\vartheta<\frac{\lambda_1^2}4$ of Theorem~\ref{thm_weak}.
For the temporal errors, we fix $N = 8$ and use the time steps $\tau=\tau_j= 2^{-j}$, $j\in\{8, 9, 10, 11\}$, and the reference time step $\tau_{\text{ref}} = 2^{-13}$.
For the spatial errors, we fix $\tau =  2^{-8}$ and use $N=N_j=2^j$, $j\in\{1, 2,3, 4\}$, and the reference spatial truncation number $N_{\text{ref}} = 32$.
The initial value is 
\begin{align*}
	u_0&=0.1+0.02\cos(\pi x_2)\cos(\pi x_3)+0.02\sqrt{2}\cos(\pi x_1)\cos(\pi x_2)\cos(\pi x_3)
	\\
	&\quad +0.02\sqrt{2}\cos(2\pi x_1)\cos(2\pi x_2)\cos(2\pi x_3). 
\end{align*}
The test function is $\Phi(u)=\expp^{-\|u\|^2}$. 
To reduce the impact of Monte Carlo variance on the weak error estimate, we simulate the coarse numerical solution and the reference solution using $M_s =256$ common random numbers and compute the weak error via the following estimator:
\[
	\text{Error}_{\text{weak}}:=\Big|\frac1{M_s}\sum_{k=1}^{M_s}\big[\Phi(u_{T/\tau}^{N}(\omega_k))-\Phi(u_{T/\tau_{\text{ref}}}^{N_{\text{ref}}}(\omega_k))
	\big]\Big|\approx \left|\EE[\Phi(u^N_{T/\tau})]-\EE[\Phi(u(T))]\right|. 
\]
The predicted orders are $\tau^{(\beta-\varepsilon)/2} \approx \tau^{0.95}$ in time and $\lambda_{N+1}^{-\beta+\varepsilon} \approx \lambda_{N+1}^{-1.9}$ in space. 
As shown in Figure~\ref{fig_1} and Table~\ref{table_1}, both the spatial and temporal weak convergence rates are consistent with the theoretical predictions of Theorem~\ref{thm_weak}.

\begin{table*}[!h]
	\caption{Spatial and temporal weak errors for non-trace-class noise in $d=3$. \label{table_1}}
	\tabcolsep=0pt
	\begin{tabular*}{\textwidth}{@{\extracolsep{\fill}} lccclccc @{\extracolsep{\fill}}}
		\toprule
		     & \multicolumn{3}{@{}c@{}}{Spatial rate}&  & \multicolumn{3}{@{}c@{}}{Temporal rate} \\
		\cline{2-4}\cline{6-8}
		$N^2$    & weak error & MC SE & rate & $\tau/T$  & weak error & MC SE &  rate \\
		\midrule
		$2^{2}$  & 3.675e-06 & 4.354e-08 & 2.438 &   $2^{-8}$  & 3.524e-06 & 1.154e-07 & 0.975 \\
		$4^{2}$  & 1.251e-07 & 6.378e-10 & 2.194 & $2^{-9}$  & 1.793e-06 & 5.710e-08 & 1.052 \\
		$8^{2}$  & 5.972e-09 & 1.105e-11 & 1.986 &  $2^{-10}$  & 8.643e-07 & 2.787e-08 & 1.232 \\
		$16^{2}$ & 3.805e-10 & 2.721e-12 &  $\backslash$  & $2^{-11}$  & 3.678e-07 & 1.213e-08 & $\backslash$ \\
		\midrule
	\end{tabular*}
\end{table*}

\subsection{Behavior of the taming factor $G_m$}\label{subsec_exp2}
\begin{figure}[!h]
	\centering
	\includegraphics[width=0.53\linewidth]{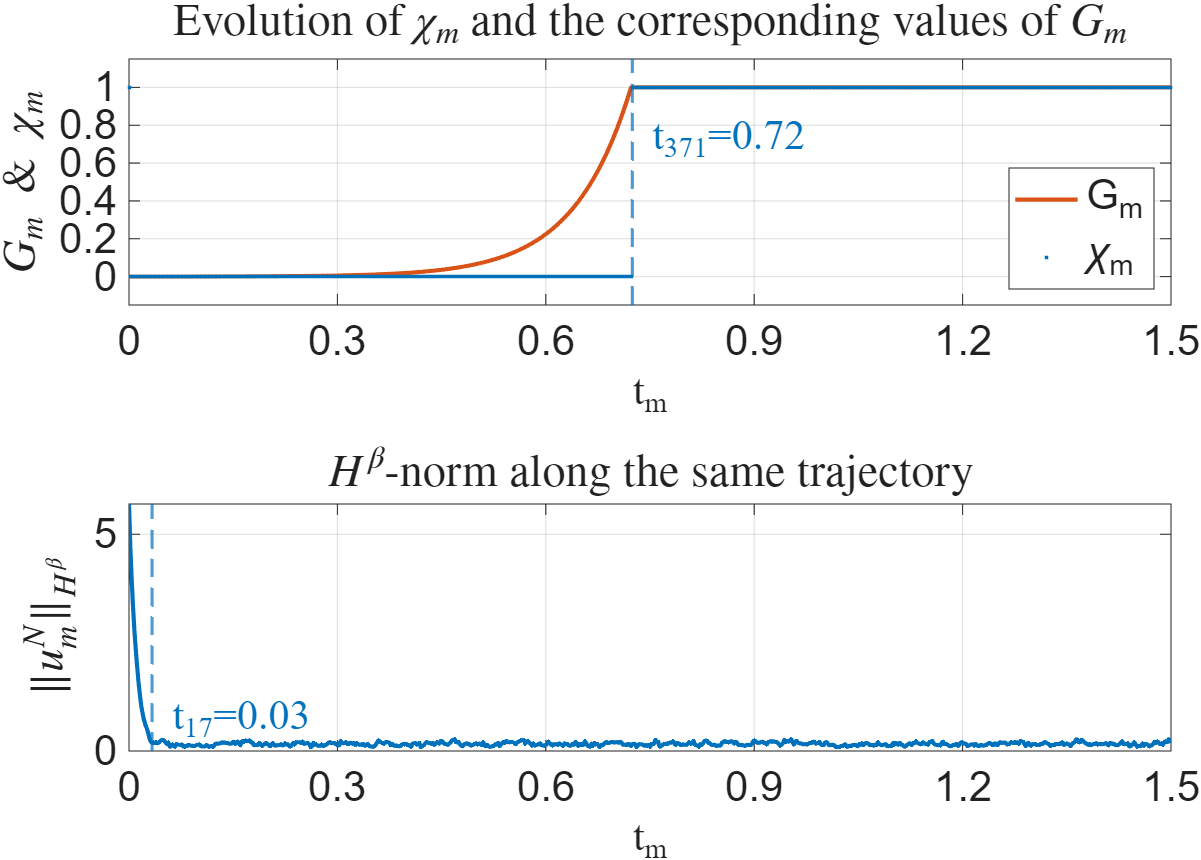}
	\caption{Indicator $\chi_m$ and taming factor $G_m$ (top);  the corresponding norm $\|u^N_m\|_{H^\beta}$ (bottom), along one trajectory in $d=3$.}
	\label{fig_G}
\end{figure}

This experiment investigates whether the taming factor $G_m$ genuinely exhibits history-dependent behavior throughout the simulation of a single trajectory.
We follow $G_m$ along one sample path for $d=3$, with initial value
\[
    u_0(x)=\frac{\sqrt{2}}{3}\big(\cos(\pi x_1)+\cos(\pi x_2)+\cos(\pi x_3)\big).
\]
The noise is of trace class, with $\beta= 2$ and $q_k= \lambda_k^{-2}$ for $k\ge1$.
For $m\ge 1$ we set $\chi_m=1$ if $G_m=(1+\tau^{\sigma}\|u^N_m\|_{H^{\beta}}^{K}\big)^{-1}$, and $\chi_m=0$ if $G_m=\expp^{\vartheta\tau}G_{m-1}$ is strictly smaller than the first entry. 
We use $T=10$, $\tau=2^{-9}$, $N=16$ modes in each coordinate direction, $\sigma= 1.1$, $K=9$ and $\vartheta= \frac{\pi^4}{8}$. 
The top panel of Figure~\ref{fig_G} shows $\chi_m$ and $G_m$, and the bottom panel shows $\|u^N_m\|_{H^{\beta}}$, both as functions of $t_m$.
Near the initial time ($t_m < 0.03$), the strong taming causes the norm $\|u^N_m\|_{H^{\beta}}$ to decay rapidly, which quickly drives the first term on the right-hand side of \eqref{eq_G} toward $1$. 
Restricted by the growth factor $\expp^{\vartheta\tau}$, $G_m$ cannot increase too fast and is therefore mainly governed by the second term ($\chi_m = 0$) before reaching $1$. 
Once $G_m$ is sufficiently close to $1$, the numerical solution has stabilized and the taming term takes over ($\chi_m = 1$). 
These observations confirm that our tamed scheme and the history-dependent factor indeed play an effective role in controlling the numerical solution over long time horizons.

\subsection{The sensitivity of the weak error to terminal time  $T$}\label{subsec_exp3}
\begin{figure}[!h]
	\centering
	\includegraphics[width=0.55\linewidth]{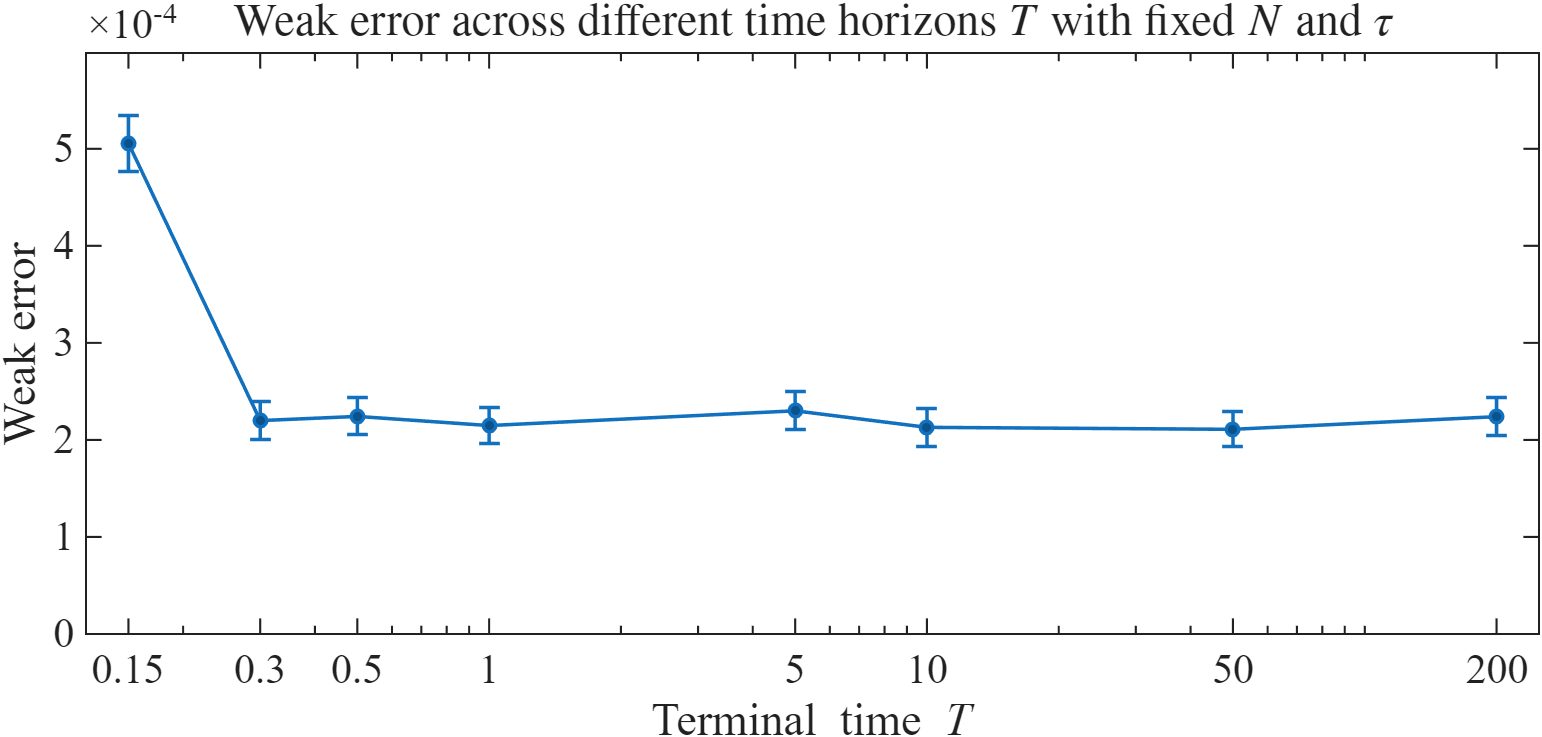}
	\caption{Dependence of the weak error $\text{Error}_{\text{weak}}$ on the time horizon $T$. 
		The error bars indicate approximate pointwise $95\%$ Monte Carlo confidence intervals. 
		}
	\label{fig_5}
\end{figure}

In this experiment, we examine the dependence of the weak error on the terminal time  $T$ to verify whether the numerical scheme maintains its weak accuracy over long time horizons. 
We take $d=3$, $q_0=0$ and $q_k=4\lambda_k^{-1.02}$ for $k\ge1$, so that \eqref{eq_AQ} holds for any $3/2<\beta<1.52$.
The initial value and the test function are
\[
    u_0(x)=\frac{\sqrt{2}}{4}\sum_{j=1}^3\cos(\pi x_j),
    \qquad \Phi(u)=\expp^{-\|u\|^2}.
\]
We set $\beta=1.51$, $\sigma=1.1$, $K=9$ and $\vartheta=\frac{\pi^4}{8}$.
To measure the temporal weak error, we fix $N=N_{\text{ref}}=50$ and use $\tau=1/200$ and $\tau_{\text{ref}}=1/800$.
For all $T\in\{0.15, 0.3, 0.5, 1, 5, 10, 50, 200\}$, we use the same $M_s=1024$ pairs of sample paths, with common noise on the two grids.
Figure~\ref{fig_5} shows that the estimated temporal weak error remains close to $2.2\times10^{-4}$ for $T\ge 0.3$, which is consistent with the long-time bound in Theorem~\ref{thm_weak}. 

\subsection{Long-time averages}\label{subsec_exp4}
We consider $d=3$, $T=10$ with $N=8$, $M=2^7$ and $\tau = 10/128$. 
The noise is of trace class with $\beta = 2$, $q_k=\lambda_k^{-2}$ for $k\ge 1$ and $q_0=0$. 
The parameters $\sigma = 1.1$, $K = 9$ and $\vartheta=\frac{\pi^4}{8}$ satisfy the conditions of Theorem~\ref{thm_iv_approx}. Expectations are approximated with $M_s=200$ samples. 
We conduct three numerical experiments to verify numerical ergodicity and test whether the time average $\frac{1}{m+1}\sum_{j=0}^{m}\EE[\Phi(u^N_j)]$ effectively approximates the ergodic limit $\int_{\mathcal{H}_{\alpha}}\Phi(x) \pi^{N, \tau, \alpha}(\dif x)$ as $m\to \infty$.

\begin{figure}[!h]
	\centering
	\includegraphics[width=0.98\linewidth]{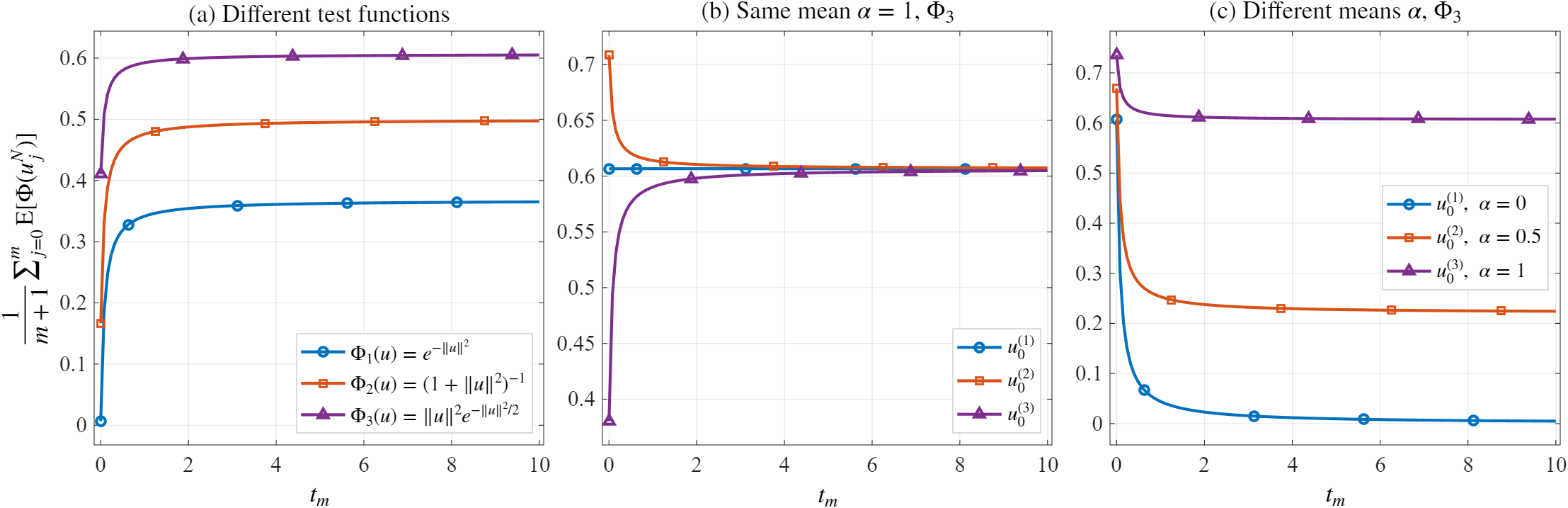}
	\caption{Time averages $\frac{1}{m+1}\sum_{j=0}^{m}\EE[\Phi(u^N_j)]$ for different test functions (left), for initial values with the same mean (middle) and for initial values with different means (right).}
	\label{fig_3}
\end{figure}

These three panels display the time average $\frac{1}{m+1}\sum_{j=0}^{m}\EE[\Phi(u^N_j)]$ as a function of $t=m\tau$, $m=0, 1, \ldots, M$,  for different test functions and initial values.
In the first test, we choose the same initial value
\[
	u_0(x) = 1 + 4\sqrt{2}\cos(\pi x_1)\cos(\pi x_2)\cos(\pi x_3),
\]
and three different test functions
\[
	\Phi_1(u) = \expp^{-\|u\|^2}, \quad \Phi_2(u) = (1+\|u\|^2)^{-1}, \quad \Phi_3(u) = \|u\|^2\expp^{-\frac{\|u\|^2}{2}}.
\]
In the second test, we use the same test function $\Phi_3(u)$ with three different initial values
\begin{align*}
		u_0^{(1)}(x)&=1, \quad 
		u_0^{(2)}(x)=1-\frac{\sqrt{2}}{2}\cos(\pi x_2)+\cos(2\pi x_2)\cos(3\pi x_3),
		\\
		u_0^{(3)}(x)&=1+\frac{\sqrt{2}}{2}\cos(\pi x_3)+4\sqrt{2}\cos(3\pi x_1)\cos(3\pi x_2)\cos(3\pi x_3)
\end{align*}
but have the same mean value $\alpha=1$. 
In the third test, the test function is also $\Phi_3(u) = \|u\|^2\expp^{-\frac{\|u\|^2}{2}}$. We use initial values
\[
	u_0^{(i)}(x) = \frac{1}{2}(i-1) + 2\sqrt{2}\cos(\pi x_1)\cos(\pi x_2)\cos(\pi x_3), \quad i = 1, 2, 3,
\]
with three different mean values $\alpha=0, \frac{1}{2}, 1$.
As shown in Figure~\ref{fig_3}, the time average becomes nearly constant when $t_m$ is sufficiently large. 
Moreover, the second panel of Figure~\ref{fig_3} shows that the time averages converge to nearly the same constant, for initial values with the same mean $\alpha$. 
These observations confirm  \eqref{eq_ergodicity} in Theorem~\ref{thm_numerical_ergodicity}.
In the third panel of Figure~\ref{fig_3}, under the same test function, the averages for different means approach different values.
This agrees with Theorems~\ref{thm_CH_invariant_measure} and \ref{thm_numerical_ergodicity}: there is one invariant measure for each mean value, and the limiting average is independent of the initial state for a fixed mean.

\section{Conclusion}\label{sec_conclusion}
In this work, we have established long-time weak convergence rates and the invariant measure approximation bounds for an explicit fully discrete scheme applied to the stochastic Cahn--Hilliard equation driven by mass-conserving additive noise in $d\le 3$. 
The analysis of spatial semidiscretization not only provides a framework for analyzing the fully discrete scheme but also enables us to prove the existence and uniqueness of the invariant measure of the original problem on each fixed-mass space $\mathcal{H}_{\alpha}$,  
which extends the work in \cite{DengWangCao2025} to some extent and provides a rigorous verification of the discussion in \cite{DaPratoDebussche1996}. 
For the full discretization, rather than relying on implicit solvers to enforce stability, our scheme preserves an explicit time-stepping structure while maintaining stability over long time horizons. 
The key idea in the design is that incorporating history dependence into the strong taming factor guards against instability from the nonlinearity and regulates the growth of the energy $J_m$ over time, avoiding iterative nonlinear solves at every step. 
In particular, under the dissipativity condition $a_1 > -\lambda_1/2$, this long-time stability ensures that the numerical weak error retains its doubled rate relative to the strong convergence rate, without suffering order reduction over long time horizons. 
The numerical ergodicity further shows that the history-dependent taming does not prevent the fully discrete solution from converging to its stationary equilibrium, which confirms the theoretical validity of approximating the invariant measure via the numerical scheme. 
Finally, our numerical experiments confirm the effectiveness of the proposed method and provide clear support for the theoretical analysis. 

Several questions remain open.
In this work, all results ranging from the theoretical existence and uniqueness of the invariant measure to the long-time weak approximation were established under the dissipativity condition $a_1 > -\lambda_1/2$. 
Beyond this regime, the existence and uniqueness of the invariant measure in $H_{\alpha}$ remain unknown in general, and it is also unclear whether explicit long-time weak convergence rates and quantitative approximation bounds can still be obtained. 
Moreover, the present approximation of the invariant measure is derived in expectation, and a natural direction is to obtain pathwise results via the law of large numbers. 
Benchmarking computational efficiency against implicit or splitting schemes and extending the history-dependent taming strategy to other stiff nonlinear stochastic models also merit further investigation.

\section{Appendix}\label{sec_appendix}
\begin{proof}[Proof of \eqref{eq_Auv}]
	Since $\zeta\in(\frac{d}{2}, 2]\backslash\{\frac{3}{2}\}$, by the multiplication theorem for Sobolev spaces \cite[Theorem 4.6.1]{RunstSickel1996}, $W^{\gamma, 2}\times W^{\zeta, 2}\hookrightarrow W^{\gamma, 2}$, and hence
	\begin{align*}
		\|A^{\frac{\gamma}{2}}(uv)\|\le C\|uv\|_{W^{\gamma, 2}}\le C\|u\|_{W^{\zeta, 2}}\|v\|_{W^{\gamma, 2}}
		\le C\|u\|_{H^{\zeta}}\|v\|_{\dot{H}^{\gamma}}
	\end{align*}
	for $u\in H^{\zeta}$ and $v\in\dot{H}^{\gamma}$.
\end{proof}

\begin{proof}[Proof of Theorem~\ref{thm_exist_iv}]
	For $\Phi\in \mathcal{B}_b(\mathbb{H})$ let
	\[
	P_t\Phi(x)=\EE[\Phi(X(t; x))],
	\quad
	P^N_t\Phi(x)=\EE[\Phi(X^N(t; x))].
	\]
	Since $\mathbb V$ is reflexive and continuously embedded in $\mathbb H$, closed balls of $\mathbb V$ are weakly compact in $\mathbb V$ and hence closed in $\mathbb H$. 
	Therefore the function $x \mapsto \|x\|_\mathbb{V}$, set to $+\infty$ on $\mathbb H\setminus\mathbb V$, is lower semi-continuous on $\mathbb{H}$, and the sets $B_R:=\{x\in \mathbb{H} : \|x\|_{\mathbb{V}}\le R\}$ are compact in $\mathbb H$.

	\emph{Invariant measures of $X^N$.}
	Fix $x_0\in \mathbb{V}$ and define the time-averaged probability measures
	\[
		\mu^{N, M}(B):=\frac{1}{M}\int_0^M\mathbb{P}\big(X^N(t; x_0)\in B\big) \dif t, \quad B\in\mathscr{B}(\mathbb{H}),\ N,M\in\mathbb{N}.
	\]
	By \eqref{eq_iv_bound} and Chebyshev's inequality, $\mu^{N,M}(\mathbb H\setminus B_R)\le C(1+\|x_0\|_{\mathbb V}^{q_1})^pR^{-p}$, so $\{\mu^{N, M}\}_{N, M\in\mathbb{N}}$ is tight. 
	For fixed $N$, Prokhorov's theorem \cite[Theorem 2.3]{DaPratoZabczyk1992} gives a subsequence $M_k\to\infty$ and $\mu^{N, \ast}\in \mathscr{P}(\mathbb{H})$ such that $\mu^{N, M_k}\to\mu^{N,\ast}$ weakly. 
	Since $X^N$ is Feller, the Krylov--Bogoliubov theorem \cite[Theorem 11.7]{DaPratoZabczyk1992} shows that $\mu^{N, \ast}$ is invariant for $X^N$. 
	By lower semi-continuity and the Portmanteau theorem \cite[Corollary 8.2.5]{Bogachev2007}, there exists a constant $C$ independent of $N$ such that
	\begin{equation}\label{eq_x_Hbeta_muN}
		\int_\mathbb{H}\|x\|_{\mathbb{V}}^p\mu^{N, \ast}(\dif x)
		\le \liminf_{k\to \infty}
		\frac{1}{M_k}\int_0^{M_k}\EE\big[\|X^{N}(t; x_0)\|_{\mathbb{V}}^p\big]\dif t
		\le C(1+\|x_0\|_{\mathbb{V}}^{q_1})^{p},
	\end{equation}
	which implies $\mu^{N, \ast}(\mathbb{V})=1$.

	\emph{Construction of $\mu^\ast$.}
	By \eqref{eq_x_Hbeta_muN} and Chebyshev's inequality, $\mu^{N,\ast}(\mathbb H\setminus B_R)\le CR^{-p}$ uniformly in $N$, so $\{\mu^{N, \ast}\}_{N\in\mathbb{N}}$ is tight. 
	Hence there exist $N_j\to\infty$ and $\mu^{\ast}\in\mathscr{P}(\mathbb{H})$ with
	\begin{equation}\label{eq_measure_weak}
		\lim_{j\to \infty}\int_\mathbb{H}\Phi\dif\mu^{N_j, \ast}=\int_\mathbb{H} \Phi\dif\mu^{\ast}, \quad \Phi\in \mathcal{C}_b(\mathbb{H}),
	\end{equation}
	and, again by lower semi-continuity,
	\begin{equation}\label{eq_x_Hbeta_mu}
		\int_\mathbb{H}\|x\|_{\mathbb{V}}^p\mu^{\ast}(\dif x)
		\le \liminf_{j\to \infty} \int_\mathbb{H}\|x\|_{\mathbb{V}}^p\mu^{N_j, \ast}(\dif x)
		\le  C(1+\|x_0\|_{\mathbb{V}}^{q_1})^{p}, \quad \mu^{\ast}(\mathbb{V})=1.
	\end{equation}

	\emph{Invariance of $\mu^\ast$.}
	Bounded Lipschitz functions on $\mathbb H$ determine probability measures on $\mathscr B(\mathbb H)$. 
	By the invariance of $\mu^{N_j, \ast}$ and the weak convergence of $\mu^{N_j, \ast}$ to $\mu^{\ast}$, it suffices to prove
	\begin{equation}\label{eq_PtN_mu_Pt_mu}
		\lim_{j\to \infty}\int_\mathbb{H}P_t^{N_j}\Phi\dif\mu^{N_j, \ast}=\int_\mathbb{H} P_t\Phi\dif\mu^{\ast}.
	\end{equation}
	For each $j\in\mathbb{N}$, we decompose the error as follows:
	\begin{align*}
		&\Big|\int_\mathbb{H}P_t^{N_j}\Phi\dif\mu^{N_j, \ast}-\int_\mathbb{H}P_t\Phi\dif\mu^{\ast}\Big|
		\\
		&\quad\le \int_\mathbb{H}\big|P_t^{N_j}\Phi-P_t\Phi\big|\dif\mu^{N_j, \ast}+\Big|\int_\mathbb{H}P_t\Phi\dif\mu^{N_j, \ast}-\int_\mathbb{H}P_t\Phi\dif\mu^{\ast}\Big|
		=:I_1+I_2.
	\end{align*}
	Using the Lipschitz continuity of $\Phi$, the uniform-in-time convergence \eqref{eq_iv_convergence}, and the bound \eqref{eq_x_Hbeta_muN}, we have
	\[
		I_1\le C_{\Phi}\int_\mathbb{H} \EE\|X^{N_j}(t;  x)-X(t; x)\|_{\mathbb H}\,\mu^{N_j, \ast}(\dif x)
		\le C_{\Phi}N_{j}^{-\gamma}\int_\mathbb{H}(\|x\|_{\mathbb{V}}^{q_2}+1)\mu^{N_j, \ast}(\dif x)\to 0 .
	\]
	For $I_2$ we first show that $P_t\Phi$ restricted to $B_R$ is continuous for the topology of $\mathbb H$. Let $x_k,x\in B_R$ with $x_k\to x$ in $\mathbb H$. By \eqref{eq_iv_convergence}, for every $j$,
	\begin{align*}
		|P_t\Phi(x_k)-P_t\Phi(x)|
		\le 2 C_{\Phi}(1+R^{q_2})N_j^{-\gamma}+|P^{N_j}_t\Phi(x_k)-P^{N_j}_t\Phi(x)| .
	\end{align*}
	Taking $k\to\infty$ (Feller property of $P^{N_j}_t$) and then $j\to\infty$ gives the continuity. 
	By the standard Tietze extension theorem, there is $\Phi_R\in \mathcal{C}_b(\mathbb{H})$ with $\Phi_R=P_t\Phi$ on $B_R$ and $\|\Phi_R\|_{\infty}\le \|\Phi\|_{\infty}$. 
	Then
	\begin{align*}
		I_2 &\le \int_\mathbb{H}\big| P_t\Phi-\Phi_R\big|\dif\mu^{N_j, \ast}
		+\int_\mathbb{H}\big|P_t\Phi-\Phi_R\big|\dif\mu^{\ast}
		\\
		&\quad+\Big|\int_\mathbb{H}\Phi_R\dif\mu^{N_j, \ast}-\int_\mathbb{H}\Phi_R\dif\mu^{\ast}\Big|
		=:I_{21}+I_{22}+I_{23}.
	\end{align*}
	By the bounds \eqref{eq_x_Hbeta_muN} and \eqref{eq_x_Hbeta_mu}, $I_{21}+I_{22}\le 2\|\Phi\|_{\infty}\big(\mu^{N_j, \ast}(\mathbb{H}\backslash B_R)+\mu^{\ast}(\mathbb{H}\backslash B_R)\big)\le CR^{-p}$.  By the weak convergence \eqref{eq_measure_weak}, the last term $I_{23}$ tends to zero as $j\to\infty$. 
	Taking $j\to\infty$ and then $R\to\infty$ gives \eqref{eq_PtN_mu_Pt_mu}, which completes the proof. 
\end{proof}

\begin{proof}[Proof of Theorem~\ref{thm_eue_bound}]
	For $s\in[0,t]$, the mild formulation of \eqref{eq_Galerkin} reads
	\[
		u^N(s)=S_N(s)u_0^N-\int_0^s S_N(s-r)A_N\mathcal{P}_NF(u^N(r))\dif r+w^N(s).
	\]
	By the contractivity of $S_N(s)$, $\|S_N(s)u_0^N\|_{H^{\tilde{\beta}}}\le C\|u_0\|_{H^\beta}$. In view of \eqref{eq_Oconvolution2}, it remains to estimate the integral term
	\[
		\tilde{F}(s):=\int_0^s S_N(s-r)A_N\mathcal{P}_NF(u^N(r))\dif r. 
	\] 
	Choose $q'>\max\{p\ell, \frac{4}{2-\tilde{\beta}}\}$ and $\delta\ge 0$ such that $\beta-\delta\in (\tilde{\beta}, \beta)\backslash\{\frac{3}{2}\}$. 
	Since  $\frac{\lambda_1^2}{2}-\frac{\eta}{\ell}>0$, by \eqref{eq_AS} with $\gamma=1+\frac{\tilde{\beta}}{2}$, the algebra property \eqref{eq_algebra} and H\"older's inequality, we have
	\begin{align*}
		\expp^{\frac{\eta}{\ell}s}\|\tilde{F}(s)\|_{H^{\tilde{\beta}}}&\le C\int_0^s(s-r)^{-\frac{2+\tilde{\beta}}{4}}\expp^{-(\frac{\lambda_1^2}{2}-\frac{\eta}{\ell})(s-r)}
		\expp^{\frac{\eta}{\ell}r}\|F(u^N(r))\|\dif r
		\\
		&\le C\Big(\int_0^t\expp^{\frac{q'\eta}{\ell}r}\big(\|u^N(r)\|_{L^6}^{3q'}+1\big)\dif r\Big)^{\frac{1}{q'}}
		.
	\end{align*}
	Take the $p\ell$-th power, the supremum over $s\in[0,t]$ and conditional expectation given $\mathcal{F}_0$ on both sides. 
	Using Jensen's inequality with $p\ell/q'<1$, the bound \eqref{eq_u_H^beta_Galerkin2} and Sobolev embedding into $L^6$, we obtain
	\begin{align*}
		\EE_0\Big[\sup_{s\in[0,t]}\expp^{p\eta s}\|\tilde{F}(s)\|_{H^{\tilde{\beta}}}^{p\ell}\Big]
		&\le C\Big(\int_0^t\expp^{\frac{q'\eta}{\ell}r}\big(\EE_0[\|u^N(r)\|_{L^6}^{3q'}]+1\big)\dif r\Big)^{\frac{p\ell}{q'}}
		\\
		&\le C\Big(\int_0^t\expp^{\frac{q'\eta}{\ell}r}\big(\|u^N_0\|_{H^{\beta}}^{18q'}+1\big)\dif r\Big)^{\frac{p\ell}{q'}}
		\\
		&\le C\big(1+\|u_0\|_{H^{\beta}}^{18p\ell}\big)\expp^{p\eta t}.
	\end{align*}
	Taking the full expectation, using $\tilde{p}\ge p\ell$, the triangle inequality and \eqref{eq_Oconvolution2}, we obtain \eqref{eq_eue_bound}.
\end{proof}

\begin{proof}[Proof of Lemma~\ref{lem_rN_Hbeta}]
	The difference $v^{N, \tau}(t)-v^{N, \tau}(\kappa(t))$ has mean zero. 
	Choose $0<\delta<\min\{\beta-d/2,1/2\}$ with $\beta-\delta\ne3/2$. 
	By \eqref{eq_vN},
	\begin{align*}
		\|v^{N, \tau}(t)-v^{N, \tau}(\kappa(t))\|_{H^{\beta}}
		&\le \|A^{\frac{\beta}{2}}(S_N(t-\kappa(t))-I)S_N(\kappa(t))u^N_0\|
		\\
		&\quad +\int_0^{\kappa(t)}G_{\lfloor s/\tau\rfloor}\|A^{1+\frac{\beta}{2}}(S_N(t-\kappa(t))-I)S_N(\kappa(t)-s)\mathcal{P}_NF\big(u^{N}_{\lfloor s/\tau\rfloor}\big)\|\dif s
		\\
		&\quad +\int_{\kappa(t)}^t G_{\lfloor s/\tau\rfloor}\|A^{1+\frac{\beta}{2}}S_N(t-s)\mathcal{P}_NF\big(u^{N}_{\lfloor s/\tau\rfloor}\big)\|\dif s .
	\end{align*}
	By \eqref{eq_AS}, the first term is bounded by $2\|u_0^N\|_{H^\beta}$. 
	In the second term we use \eqref{eq_ASS} with $\gamma=\frac{3}{4}$ and \eqref{eq_AS} with $\gamma=\frac{7}{4}+\frac{\delta}{2}$. 
	In the third term, using \eqref{eq_AS} with $\gamma=1+\frac\delta2$, by \eqref{eq_G} and the algebra property \eqref{eq_algebra}, we obtain 
	\begin{align*}
		\|v^{N, \tau}(t)-v^{N, \tau}(\kappa(t))\|_{H^{\beta}}
		&\le
		C\tau^{\frac{3}{8}}\int_0^{\kappa(t)}(\kappa(t)-s)^{-\frac{7}{8}-\frac{\delta}{4}}\expp^{-\frac{\lambda_1^2}{2}(\kappa(t)-s)}G_{\lfloor s/\tau\rfloor}\|F(u^{N}_{\lfloor s/\tau\rfloor})\|_{H^{\beta-\delta}}\dif s\\
		&\quad
		+C\int_{\kappa(t)}^t(t-s)^{-\frac{1}{2}-\frac{\delta}{4}}G_{\lfloor s/\tau\rfloor}\|F(u^{N}_{\lfloor s/\tau\rfloor})\|_{H^{\beta-\delta}}\dif s+2\|u^N_0\|_{H^{\beta}} 
		\\
		&\le C\tau^{\frac{3}{8}-\frac{3\sigma}{K}}+C\|u^N_0\|_{H^{\beta}}, 
	\end{align*}
	where the conclusion follows from $\sigma/ K\le \frac{1}{8}$ and $\tau<1$. 
\end{proof}

\begin{proof}[Proof of Lemma~\ref{lem_rN_Hgamma}]
	By \eqref{eq_OOconvolution}, \eqref{eq_u-u_Hgamma} follows from \eqref{eq_v-v_Hgamma}, since $u^{N,\tau}(t)-u^N_m=v^{N,\tau}(t)-v^{N,\tau}(t_m)+w^N(t)-w^N(t_m)$ for $t\in[t_m,t_{m+1})$. For \eqref{eq_v-v_Hgamma}, let $\gamma\in[0, \beta]$. By \eqref{eq_vN}, \eqref{eq_ASS}, \eqref{eq_AintS}, $G_m\le1$ and \eqref{eq_u^Ntau_Hbeta},
	\begin{align*}
		&\|v^{N, \tau}(t)-v^{N, \tau}(\kappa(t))\|_{L^p(\Omega; H^{\gamma})}
		\\
		&\quad\le
		\|(S_N(t-\kappa(t))-I)v^{N, \tau}(\kappa(t))\|_{L^p(\Omega; H^{\gamma})}
		+\Big\|A^{1+\frac{\gamma}{2}}\int_{\kappa(t)}^tS_N(t-s)\mathcal P\mathcal{P}_NF\big(u^{N}_{\lfloor t/\tau\rfloor}\big)\dif s \Big\|_{L^p(\Omega; \dot{H})}
		\\
		&\quad\le
		C\tau^{\frac{\beta-\gamma}{4}}\|v^{N, \tau}(\kappa(t))\|_{L^p(\Omega; H^{\beta})}+C\tau^{\frac{2-\gamma}{4}}\|F\big(u^{N}_{\lfloor t/\tau\rfloor}\big)\|_{L^p(\Omega; H)}
		\le
		C\tau^{\frac{\beta-\gamma}{4}}. 
	\end{align*}
\end{proof}

\bibliographystyle{elsarticle-num}
\biboptions{numbers,sort&compress} %多个引用变破折号
\bibliography{chc}

\end{document}